\documentclass[a4paper,reqno,11pt]{amsart}

\usepackage[a4paper, scale={0.72,0.74}, marginratio={1:1}, footskip=7mm, headsep=10mm]{geometry}
\usepackage{amsmath,amsfonts,amssymb,amsthm,amscd,
bm,mathdots,color,mathtools}
\numberwithin{equation}{section}
\usepackage{enumerate}
\usepackage{comment}
\usepackage{verbatim}
\usepackage[T1]{fontenc}
\usepackage{textgreek}
\usepackage{color,soul}
\usepackage[dvipsnames]{xcolor}
\definecolor{gray1}{gray}{0.9}
\definecolor{gray2}{gray}{0.75}
\definecolor{gray3}{gray}{0.6}
\usepackage{a4wide}
\allowdisplaybreaks

\usepackage{graphicx}
\usepackage[linecolor=white,backgroundcolor=orange,bordercolor=red]{todonotes}

\usepackage[normalem]{ulem}

\usepackage{tikz}
\usepackage{tikz-cd}
\usetikzlibrary{decorations.pathreplacing}
\newcommand{\tikznode}[3][inner sep=0pt]{\tikz[remember
picture,baseline=(#2.base)]{\node(#2)[#1]{$#3$};}}

\usepackage{newtxmath}
\usepackage{newtxtext}
\usepackage{subcaption}

\usepackage{stmaryrd}

\DeclareFontFamily{U}{mathx}{}
\DeclareFontShape{U}{mathx}{m}{n}{<-> mathx10}{}
\DeclareSymbolFont{mathx}{U}{mathx}{m}{n}
\DeclareMathAccent{\widecheck}{0}{mathx}{"71}

\newcommand{\bigastconv}{%
  \mathop{\vcenter{\hbox{\scalebox{1.7}{$\displaystyle\ast$}}}}\displaylimits
}

\usepackage[colorlinks,citecolor=MidnightBlue,urlcolor=MidnightBlue,linkcolor=MidnightBlue]{hyperref}

\usepackage[style=alphabetic, backend=bibtex8, citestyle=alphabetic, firstinits=true, maxnames=99, maxalphanames=5, sorting=nyt]{biblatex}
\DeclareFieldFormat[article, inbook, incollection, inproceedings, patent, thesis, unpublished]{title}{#1} 
\renewbibmacro{in:}{}
\appto{\bibsetup}{\sloppy}

\newenvironment{myenumerate}{%
\renewcommand{\theenumi}{(\roman{enumi})}%
\renewcommand{\labelenumi}{\theenumi}%
\begin{list}{\labelenumi}
	{%
	\setlength{\itemsep}{0.4em}%
	\setlength{\topsep}{0.5em}%
	\setlength\leftmargin{2.45em}%
	\setlength\labelwidth{2.05em}%
	\setlength{\labelsep}{0.4em}%
	\usecounter{enumi}%
	}%
	}%
{\end{list}
}
\renewenvironment{enumerate}{
\begin{myenumerate}}%
{\end{myenumerate}}

\def\C{{\mathbb C}}
\def\N{{\mathbb N}}
\def\Z{{\mathbb Z}}

\newcommand{\tree}{\operatorname{tree}}
\newcommand{\conj}{\operatorname{conj}}
\newcommand{\diag}{\operatorname{diag}}
\newcommand{\strict}{\operatorname{st}}
\newcommand{\leg}{\operatorname{leg}}
\newcommand{\arm}{\operatorname{arm}}
\newcommand{\rank}{\operatorname{rank}}

\def\EE{{\mathbb E}}

\def\Par{{\mathcal P}}

\def\de{ \mathrm{d}}

\def\Tr{\mathrm{Tr}}

\newtheorem{thm}{Theorem}

\numberwithin{thm}{section}
\theoremstyle{plain}
\newtheorem{lem}[thm]{Lemma}
\newtheorem{prop}[thm]{Proposition}
\newtheorem{coro}[thm]{Corollary}
\newtheorem{claim}[thm]{Claim}
\theoremstyle{definition}
\newtheorem{definition}[thm]{Definition}
\newtheorem{rem}[thm]{Remark}

\newtheorem{ex}[thm]{Example}

\newcommand{\be}{\begin{equation}}
\newcommand{\ee}{\end{equation}}

\newcommand{\ben}{\begin{equation*}}
\newcommand{\een}{\end{equation*}}

\def\_#1{\def\next{#1}%
 \ifx\next\risingsign\expandafter\rising\else^{\underline{#1}}\fi}
\def\risingsign{^}
\def\rising#1{^{\overline{#1}}}

\newcommand{\bra}[1]{{\llbracket #1\rrbracket}}
\DeclareMathOperator{\supp}{supp}

\usepackage{tikz}
\usepackage{forest}
\forestset{
  default preamble={
   for tree={circle, draw, 
            minimum size=2.1em, 
            inner sep=1pt} 
  }
}

\usetikzlibrary{positioning}

\newcommand{\staircase}{
\raisebox{0pt}{\setlength{\unitlength}{0.08in}
\!\begin{picture}(1,1)(0,0)
\put(0,0){\line(1,0){0.33}}
\put(0.33,0){\line(0,1){1}}
\put(0.,0.33){\line(1,0){0.66}}
\put(0.66,0.33){\line(0,1){0.66}}
\put(0,0.66){\line(1,0){1}}
\put(1,0.66){\line(0,1){0.33}}
\put(0,0){\line(0,1){1}}
\put(0,1){\line(1,0){1}}
\end{picture}} 
}

\usepackage{ytableau}

\definecolor{diag1}{RGB}{251,180,174} 
\definecolor{diag2}{RGB}{179,205,227} 
\definecolor{diag3}{RGB}{204,235,197} 
\definecolor{diag4}{RGB}{222,203,228} 
\definecolor{diag5}{RGB}{254,217,166} 
\definecolor{diag6}{RGB}{255,255,204} 
\definecolor{diag7}{RGB}{229,216,189} 
\definecolor{diag8}{RGB}{253,218,236} 
\definecolor{diag9}{RGB}{210,230,250} 
\definecolor{diag10}{RGB}{242,242,242} 
\definecolor{diag11}{RGB}{240,225,210} 

\newcommand{\dcell}[2]{*(diag\the\numexpr #1 + #2 - 1\relax)}

\newcommand{\diagr}{\Delta}
\newcommand{\diagrTwo}{\Gamma}
\newcommand{\stair}{q}

\newcommand{\Strict}{\mathcal{S}}

\title{Can one hear the shape of a random matrix?}

\author[E.~Bisi]{Elia Bisi}
\address{Elia Bisi -- Universit\`a degli Studi di Firenze, Dipartimento di Matematica e Informatica, Viale Morgagni 67/A, 50134 Firenze, Italy}
\email{elia.bisi@unifi.it}

\author[F.~D.~Cunden]{Fabio Deelan Cunden}
\address{Fabio Deelan Cunden -- Dipartimento di Matematica, Universit\`a degli Studi di Bari, I-70125 Bari, Italy, and
INFN, Sezione di Bari, I-70126 Bari, Italy}
\email{fabio.cunden@uniba.it}

\author[I.~Hartarsky]{Ivailo Hartarsky}
\address{Ivailo Hartarsky -- Universit\'e Lyon 1, Centrale Lyon, INSA Lyon, Universit\'e Jean Monnet, CNRS, ICJ UMR5208, 69622 Villeurbanne, France}
\email{hartarsky@math.univ-lyon1.fr}

\author[S.~Wagner]{Stephan Wagner}
\address{Stephan Wagner -- Institute of Discrete Mathematics, TU Graz, Steyrergasse 30, 8010 Graz, Austria \and Department of Mathematics, Uppsala University, Box 480, 751 06 Uppsala, Sweden}
\email{stephan.wagner@tugraz.at}

\begin{document}

\begin{abstract}
Consider a random matrix $X$ whose entries are i.i.d.\ in the cells of a Young diagram (its `shape') and zero elsewhere.
When the shape is the dilation by a factor $N$ of a fixed Young diagram $\lambda$, the Gram matrix $XX^*$ (suitably rescaled) has, as $N\to\infty$, a limiting spectral distribution $F^{\lambda}$ characterised by its moments.
These moments  enumerate $\lambda$-plane trees, a class of directed plane trees with vertex labelling compatible with $\lambda$; we derive a scalar equation for their generating function and provide explicit enumerative formulae.
We show that one cannot `hear the shape of a random matrix', in the sense that there exist distinct Young diagrams yielding the same limiting spectral distribution.
We establish that the classes of `isospectral' Young diagrams are those with the same diagonal profile. 
\end{abstract}

\maketitle

\tableofcontents

\section{Introduction}

In this paper we investigate random matrices whose pattern of non-zero entries is prescribed by a fixed Young diagram (i.e.\ integer partition). 
Let $\lambda$ be a Young diagram, which we regard as a \emph{shape} in the quarter plane $\N^2$.
A $\lambda$-shaped random matrix is a matrix $X$ whose entries $X_{i,j}$ are i.i.d.\ complex random variables for $(i,j)\in \lambda$, and zero elsewhere.

For Gaussian entries, $\lambda$-shaped random matrices appeared in free probability~\cite{Dykema04}, asymptotic representation theory~\cite{Feray11}, and they are related to biorthogonal ensembles and last passage percolation~\cite{Adler13,Forrester17,Cheliotis18,Nakashima21,Forrester23}.

Here we are interested in the empirical spectral distribution of random matrices of the form $XX^*$, when the shape of $X$ is large.
The case of dilations of self-conjugate Young diagrams $\lambda$ has been studied in detail in~\cite{Cunden23,BisiCunden24}.
Here we extend the analysis to general Young diagrams.

For dilations by a factor $N$ of a fixed Young diagram $\lambda$, the limiting spectral distribution (as $N\to\infty$, after suitable scaling) exists and its moments admit a clean combinatorial description.
Specifically, these moments count 
\emph{$\lambda$-plane trees}, i.e.\ directed plane trees with vertex labels compatible with $\lambda$, extending the tree description from self-conjugate to arbitrary Young diagrams (see~Theorem~\ref{thm:main_S}).
We also derive a scalar equation for the generating function of these moments, a result that is new even in the self-conjugate case.

We then address the inverse question: can one `hear the shape of a random matrix'?
That is, does the limiting spectral distribution determine the underlying diagram?
We give a complete answer by establishing that two Young diagrams are `isospectral' precisely when they have the same \emph{diagonal profile} (Theorem~\ref{thm:isospectrality}).
Thus the limiting spectral distribution does not, in general, determine the diagram.
The scalar equation for the generating function of the moments yields the full classification.

We also identify isospectrality with \emph{partial conjugation}, a combinatorial equivalence relation on integer partitions that may be of independent interest (Theorem~\ref{thm:eqrels}).
For diagrams $\lambda$ and $\mu$ related by partial conjugation, we construct a bijection between their $\lambda$- and $\mu$-plane trees of each size, giving a direct, moment-by-moment proof of isospectrality.

Finally, the same scalar equation also yields explicit combinatorial formulae for the moments of the limiting distribution as homogeneous polynomials in the multiplicities of $\lambda$ and its conjugate $\lambda'$.
The coefficients of these polynomials are parity-refined enumerations of $r$-plane trees (a class of labelled trees introduced in~\cite{Gu10}) and can be written in closed form as products of binomial coefficients (Theorem~\ref{thm:summationFormula}).

\section{Preliminaries and main results}
\label{sec:RMs}
We start by setting the notation and introducing some terminology.
Throughout, we write $\N:=\{1,2,\ldots\}$, $\Z_{\geq 0}:=\N\cup\{0\}$, $\llbracket a,b \rrbracket :=\{a,\dots,b\}$ for $a,b\in\Z$ with $a\leq b$, and $\llbracket n \rrbracket :=\llbracket 1,n \rrbracket$ for $n\in\N$.

\subsection{Young diagrams}
An integer partition $\lambda$ is any non-increasing sequence $\lambda_1\geq \lambda_2\geq \cdots$ of non-negative integers such that $\lambda_i=0$ for $i$ large enough.
The nonzero $\lambda_i$ are called \textbf{parts} of $\lambda$.
The number of parts of $\lambda$ is called the \textbf{length} and denoted by $\ell(\lambda)$; the sum of the parts of $\lambda$ is its \textbf{size} $|\lambda|$.
Throughout the paper, any partition $\lambda$ is assumed to be nonempty, i.e., such that $\ell(\lambda)\geq 1$.
If $|\lambda|=n$, we say that $\lambda$ is a partition of $n$.
The set of all partitions of $n$ is denoted by $\Par_n$, and the set of all partitions by $\Par$. We say that $\lambda$ is a \textbf{strict} partition if its parts are all distinct, i.e.,  $\lambda_1>\cdots>\lambda_{\ell(\lambda)}>0$.
The set of all strict partitions of $n$ is denoted by $\Strict_n$, and the set of all strict partitions by $\Strict$.

We naturally identify an integer partition $\lambda$ with its \textbf{Young diagram} 
\begin{equation}
    \lambda\equiv \left\{(i,j)\in\N^2\colon i\in\N, j\in\llbracket \lambda_i\rrbracket \right\}\subseteq\N^2,
\end{equation}
and view $\lambda$ as a finite collection of cells, identified with pairs $(i,j)\in\N^2$ of positive integers.
As in the usual matrix notation, we say that $i$ is the row index and $j$ is the column index of the cell $(i,j)$.
With this identification, $\ell(\lambda)$ is the number of rows of the Young diagram $\lambda$ and $|\lambda|$ is the number of its cells.
 
The \textbf{conjugate partition} of $\lambda$, denoted by $\lambda'$, is the integer partition corresponding to the Young diagram $\{(i,j)\in\N^2\colon (j,i)\in \lambda\}$, in which the roles of rows and columns are swapped.

\begin{figure}
\centering
    \begin{minipage}{0.5\textwidth}
        \centering
\ytableausetup{boxsize=1.5em}
\[
\begin{ytableau}
        \tikznode{a1}{~}&&&&&&&&\\
        \tikznode{b10}{~}&&&&&&&\tikznode{b11}{~}&\tikznode{b12}{~}\\
        \tikznode{a2}{~}&&&&&&\\
        &&&&&&\\
        \tikznode{b20}{~}&&\tikznode{b21}{~}&&&&\tikznode{b22}{~}\\
        \tikznode{b31}{~}&\tikznode{b32}{~}
\end{ytableau}\]
\tikz[overlay,remember picture]{%
\draw[decorate,decoration={brace},very thick] ([yshift=-2mm,xshift=2mm]b12.south east) -- 
([yshift=-2mm,xshift=-2mm]b11.south west) node[midway,below]{$a'_3$};
\draw[decorate,decoration={brace},very thick] ([yshift=-2mm,xshift=2mm]b22.south east) -- 
([yshift=-2mm,xshift=-2mm]b21.south west) node[midway,below]{$a'_2$};
\draw[decorate,decoration={brace},very thick] ([yshift=-2mm,xshift=2mm]b32.south east) -- 
([yshift=-2mm,xshift=-2mm]b31.south west) node[midway,below]{$a'_1$};
\draw[decorate,decoration={brace},very thick] ([yshift=-1.2mm,xshift=-2.8mm]b10.south west) -- 
([yshift=3.5mm,xshift=-2.8mm]a1.north west) node[midway,left]{$a_1$};
\draw[decorate,decoration={brace},very thick] ([yshift=-1.2mm,xshift=-2.8mm]b20.south west) -- 
([yshift=3.5mm,xshift=-2.8mm]a2.north west) node[midway,left]{$a_2$};
\draw[decorate,decoration={brace},very thick] ([yshift=-1.2mm,xshift=-2.8mm]b31.south west) -- 
([yshift=3.5mm,xshift=-2.8mm]b31.north west) node[midway,left]{$a_3$};}
\end{minipage}\hfill
    \begin{minipage}{0.5\textwidth}
        \centering
\begin{tikzpicture}[x=0.4cm,y=0.4cm]
    \draw (0,0)--(6,6)--(7,6)--(8,5)--(9,5)--(10,3)--(11,1)--(12,0);
    \draw[->] (0,0)--(0,7) node[left]{$d^\lambda(t)$};
    \draw[->] (0,0)--(13,0) node[below]{$t$};
    \foreach \i in {1,...,6} 
    {\draw (-0.2,\i)--(0.2,\i);}
    \foreach \i in {1,...,12} 
    {\draw (\i,-0.2) 
    --(\i,0.2);}
    \draw (12,0)node[below] {\scriptsize1};
    \draw (0,6)node[left] {\scriptsize$1/2$};
\end{tikzpicture}
\end{minipage}
\caption{On the left, the partition $\lambda=(9^2,7^3,2^1)$, depicted as a Young diagram, of length $\ell(\lambda)=6$ and size $|\lambda|=41$.
Its conjugate partition $\lambda'=(6^2,5^5,2^2)$ is of length $\ell(\lambda')=9$.
The multiplicities $\bm{a}=(a_1,a_2,a_3)=(2,3,1)$ and $\bm{a}'=(a'_1,a'_2,a'_3)=(2,5,2)$ of $\lambda$ and $\lambda'$ completely determine the Young diagram.
The staircase size of $\lambda$ is $q(\lambda)=6$, and its diagonal sequence is $D^\lambda=(1,2,3,4,5,6,6,5,5,3,1)$.
The associated diagonal profile $d^\lambda$ from Definition~\ref{def:diag-profile} is shown on the right.
}
\label{fig:partition}
\end{figure}
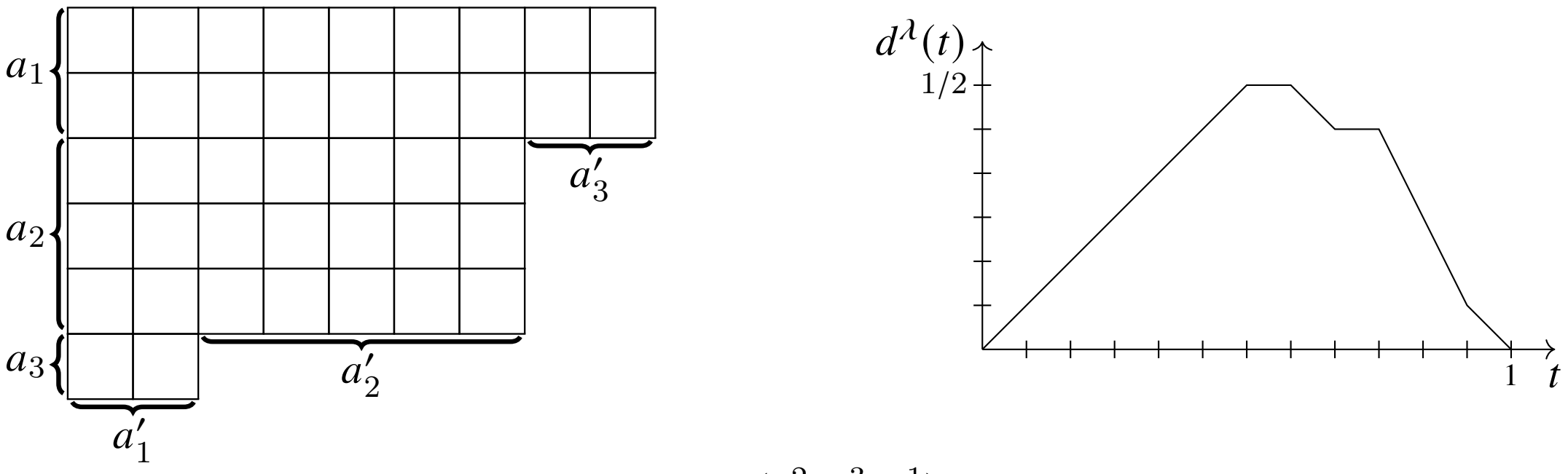

Every nonempty partition can be written uniquely as 
\[
\lambda=(\underbrace{b_1,\ldots,b_1}_{\text{$a_1$ times}},\underbrace{b_2,\ldots,b_2}_{\text{$a_2$ times}},\ldots,\underbrace{b_r,\ldots,b_r}_{\text{$a_r$ times}})=:(b_1^{a_1},b_2^{a_2},\ldots,b_r^{a_r}),
\qquad
b_1> b_2>\cdots> b_r>0.
\]
The vector $\bm{a}=(a_1,\ldots,a_r)$ is its \textbf{multiplicity vector}.
The conjugate partition also has $r$ distinct parts; we denote its multiplicity vector by $\bm{a}'=(a_1',\ldots,a_r')$.
As illustrated in Figure~\ref{fig:partition}, every partition $\lambda$ is completely determined by the multiplicities $\bm{a}$ and $\bm{a}'$ of $\lambda$ and $\lambda'$.
Indeed, consider the vectors $\bm{A}=(A_1,\dots,A_r)$ and $\bm{A}'=(A'_1,\dots,A'_r)$ of partial sums of $\bm{a}$ and $\bm{a}'$, 
\be
\label{eq:A-A'}
A_0=A'_0:=0,
\qquad
A_i:=\sum_{j=1}^i a_j,
\qquad
A'_i:=\sum_{j=1}^i a'_j,
\qquad
i\in\llbracket r\rrbracket.
\ee
Then,
\be
\label{eq:b_i}
b_i=A'_{r-i+1}, \qquad i\in\llbracket r\rrbracket.
\ee
Consequently, each $b_i$ is completely determined by $\bm{A}'$ and, thus, by $\bm{a}'$.

The partition $\staircase_r:=(r,r-1,\ldots,1)$ is called the \textbf{staircase partition} of length $r$.
For any $\lambda\in\Par$, the \textbf{staircase size} of $\lambda$, denoted $\stair(\lambda)$, is the largest $k$ such that the staircase partition $\staircase_k$ is contained in $\lambda$ (this staircase is sometimes called the `Sylvester triangle' of the partition).

We define the \textbf{diagonal sequence} $D^\lambda=(D^{\lambda}_1,D^{\lambda}_2,\ldots)$ of $\lambda\in\Par$ by setting
\begin{equation}
\label{eq:def:diagonal}
D^{\lambda}_k := \left|\{(i,j)\in \lambda\colon i+j-1=k\}\right|
\end{equation}
to be the number of cells of $\lambda$ on its $k$-th diagonal (see Figure~\ref{fig:partition}).
After omitting the trailing zeros, the diagonal sequence has the unique form
        \[
        D^\lambda = (1,2,\dots,q, q^{s_q}, (q-1)^{s_{q-1}}, \dots, 1^{s_1})
        \]
for $q\geq 1$ and $s_1,\dots,s_q\geq 0$, where, as above, $a^b$ denotes a $b$-tuple with all components equal to $a$.
The largest entry $q$ of the diagonal sequence is exactly the staircase size: $q=\max D^{\lambda}=\stair(\lambda)$.        

\subsection{$\lambda$-shaped random matrices}

We fix once and for all a collection $\{X_{i,j}\colon i,j\in\N\}$ of i.i.d.\ complex random variables with mean $\EE X_{i,j}=0$ and variance $\EE |X_{i,j}|^2=1$.

For the remainder of this section, fix  $\lambda\in\Par$ and denote
\[
\ell:=\ell(\lambda),\qquad
\ell':=\ell(\lambda'),\qquad
q:=\stair(\lambda).
\]
A \textbf{$\lambda$-shaped random matrix} (constructed out of the collection of random variables fixed above) is by definition an $\ell \times \ell'$ matrix whose $(i,j)$-entry is $X_{i,j}$ if $(i,j)\in\lambda$ and $0$ otherwise. 

We wish to construct a sequence of random matrices of growing size, produced by dilations of a fixed diagram $\lambda$.
For any $N\in\N$ and $\lambda\in\Par$, the \textbf{dilation} of $\lambda$ by $N$ is the Young diagram
  \begin{equation}
 N\lambda:=\{(N i-m,N j-n)\in\N^2\colon (i,j)\in \lambda, \text{and }m,n=0,\ldots,N-1 \}\subseteq\N^2.
 \end{equation}
Visually, $N\lambda\in\Par$ is the Young diagram obtained by replacing every cell of $\lambda$ with an $N\times N$ grid of cells. Note that $|N\lambda|=N^2|\lambda|$, $\ell(N\lambda)=N\ell(\lambda)$, and $\stair(N\lambda)=N\stair(\lambda)$.

For any $N\in\N$, let $X_N$ be an $(N\lambda)$-shaped random matrix.  It is not difficult to see that the reduced-row echelon form of $X_N$ has at most $Nq$ nonzero pivots. Hence, $X_N$ has rank at most $Nq$.
Consider the $(N\ell)\times (N\ell)$ positive semidefinite Hermitian matrix
\be
\label{eq:defW}
W_N:=\frac{1}{Nq} X_N X_N^*,
\ee
and let $x_1^{(N)}\geq x_2^{(N)}\geq\cdots \geq x_{N\ell}^{(N)}\geq 0$ (with $x_j^{(N)}=0$ for $j>Nq$) be its eigenvalues, i.e.\ the squared singular values of $X_N/\sqrt{N{q}}$.
Let
\begin{equation}
\label{eq:defF}
F_N:=\frac{1}{Nq}\sum_{j=1}^{Nq} \delta_{x_j^{(N)}}
\end{equation}
be the \textbf{empirical spectral distribution} of the largest $Nq$ eigenvalues of $W_N$.

In this paper we consider~\eqref{eq:defF} rather than the empirical distribution of the full spectrum of $W_N$, for reasons that will become clear in Section~\ref{sec:hearing-shape}.
To see why $F_N$ is a natural object to look at, suppose that the law of the $X_{i,j}$ is absolutely continuous with respect to the Lebesgue measure.
In such a case, with probability $1$, the rank of $X_N$ is exactly $Nq$, and the distribution $F_N$ in~\eqref{eq:defF} is the empirical distribution of the positive eigenvalues of $W_N$. 

It turns out that,  as $N\to\infty$,  $F_N$ converges to a nonrandom limit $F^\lambda$ whose  moments are given in terms of enumerations of certain labelled trees, which we introduce next. 

\subsection{$\lambda$-plane trees and limiting spectral distribution}

For a rooted plane tree with vertex set $V$, we say that a vertex $v\in V$ is \textbf{even} if its graph distance from the root is even, and \textbf{odd} otherwise.
We denote by $V_0$ the set of even vertices and by $V_1$ the set of odd vertices.

\begin{figure}
\begin{subfigure}[c]{0.5\textwidth}
\centering
\ytableausetup{boxsize=2.5em}
\begin{ytableau}
$(1,1)$ & $(1,2)$ & $(1,3)$ & $(1,4)$ & $(1,5)$ & $(1,6)$ \\
$(2,1) $& $(2,2)$ &$ (2,3) $& $(2,4)$ &$(2,5)$\\
$(3,1)$ & $(3,2)$ & $( 3,3)$ & $(3,4)$ &$(3,5)$ \\
$(4,1)$
\end{ytableau}
\end{subfigure}%
\begin{subfigure}[c]{0.35\textwidth}
\centering   
 \begin{forest}
 for tree={edge={ thick}}
[$1$
[$3$,edge={->}
[$2$,edge={<-}
]]
[$1$,edge={->}
[$2$,edge={<-}
[$3$,edge={->}
]
[$2$,edge={->}
]]
[$4$,edge={<-}
]]
[$6$,edge={->}
]]
\end{forest}
\end{subfigure}%
\caption{On the left, the Young diagram $\lambda=(6,5,5,1)$ of size $17$, depicted in `English notation' (row indices are read from top to bottom, column indices from left to right); each cell is marked with its coordinates.
On the right, a $\lambda$-plane tree: even vertices have labels in $\llbracket4\rrbracket$, odd vertices have labels in $\llbracket6\rrbracket$, and every directed edge $(u,v)$ from an even vertex $u$ to an odd vertex $v$ satisfies $(c(u),c(v))\in\lambda$.}
\label{fig:lambda-plane-tree}
\end{figure}
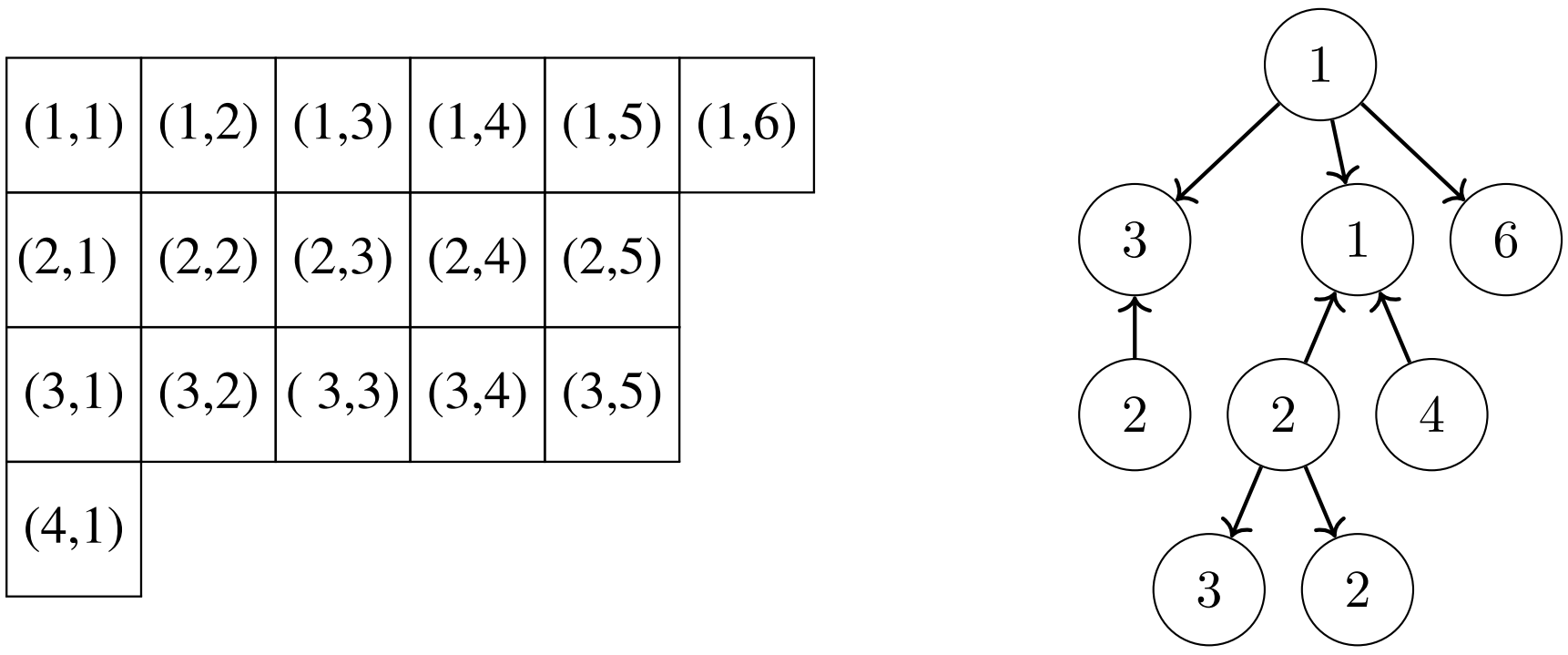

\begin{definition}
\label{def:lambda-plane}
Let $\lambda\in\Par$.
A \textbf{$\lambda$-plane tree} (see Figure~\ref{fig:lambda-plane-tree}) is a pair $(T,c)$, where
\begin{itemize}
    \item $T$ is a directed rooted plane tree with vertex set $V$ and edge set $E$, such that every edge $(v_0,v_1)\in E$ is directed from an even vertex $v_0$ to an odd vertex $v_1$ (i.e.\ $E \subseteq V_0 \times V_1$);
    \item $c\colon V \to \N$ is a labelling such that $c(V_0)\subseteq \llbracket \ell \rrbracket$, $c(V_1)\subseteq \llbracket \ell' \rrbracket$, and $(c(v_0),c(v_1))\in \lambda$ for each $(v_0,v_1)\in E$. 
\end{itemize}
\end{definition}

If $\lambda=\lambda'$ is self-conjugate, then $(c(u),c(v))\in \lambda$ if and only if $(c(v),c(u))\in \lambda$.
Therefore, the direction of the edges of the tree is irrelevant, and Definition~\ref{def:lambda-plane} extends the definition of $\lambda$-plane trees given in~\cite{BisiCunden24}. 
When $\lambda=\lambda'=\staircase_r$ is the staircase partition of length $r\geq 1$, we obtain the so-called $r$-plane trees introduced in~\cite{Gu09,Gu10}.

\begin{definition}
Let $r\in\N$. An \textbf{$r$-plane tree} is a pair $(T,c)$, where $T$ is an (undirected) rooted plane tree with vertex set $V$ and edge set $E$, and $c\colon V \to\llbracket r \rrbracket$ is a labelling such that $c(u)+c(v)\leq r+1$ whenever $\{u,v\}\in E$.
\end{definition}

Define the integer sequence
\be
\label{eq:defClk_S}
  C_{k}^{\lambda}:=\left|\{\text{$\lambda$-plane trees on $k+1$ vertices}\}\right|, \qquad k \geq 0.
\ee

The next theorem, establishing the connection between $\lambda$-shaped random matrices and $\lambda$-plane trees, is the starting point of our study.

\begin{thm}[Limit theorem]
\label{thm:main_S}
Let $\lambda$ be a nonempty partition with $q:=\stair(\lambda)$.
Then, almost surely as $N\to\infty$,  the sequence of empirical spectral distributions $F_N$ converges weakly to the deterministic distribution $F^{\lambda}$ on $[0,\infty)$ whose moments are 
\be\label{eq:limitMoments_S}
m_k^{\lambda}:= \int_0^{\infty} x^k \de F^{\lambda}(x)=\frac{C^{\lambda}_k}{q^{{k+1}}},\quad k\geq1.
\ee
Moreover, $F^\lambda$ is compactly supported and
\[
\operatorname{supp}(F^\lambda)
\subseteq
\left[0,\frac{4L}{q}\right],
\qquad
L:=\max\{\ell(\lambda),\ell(\lambda')\}.
\]
\end{thm}

The staircase case was treated in~\cite{Cunden23} and the general self-conjugate case in~\cite{BisiCunden24}.
A proof in the present setting is given in Appendix~\ref{app:proof-limit-theorem}.

\subsection{Can one hear the shape of a random matrix?}
\label{sec:hearing-shape}

Assume that the limit distributions $F^\lambda$ and $F^\mu$ are equal for two partitions $\lambda$ and $\mu$.
Can one conclude that $\lambda=\mu$?
Or, \`a la Kac~\cite{Kac1966}: ``Can one hear the shape of a random matrix?''
We will see that the answer is negative, even after ruling out some trivial cases.
Furthermore, we will characterise the classes of Young diagrams yielding the same limit measures.

We call two partitions $\lambda$ and $\mu$ \textbf{isospectral} if $F^{\lambda}$ and $F^{\mu}$ are equal.

For a diagonal sequence $D^{\lambda}=(1,2,\ldots, q,q^{s_q},(q-1)^{s_{q-1}},\ldots, 1^{s_1})$, we set
\be\label{eq:kDiagSeq}
K:=\min\{j\geq 1\colon D_{j}^{\lambda}=0\}=q+s_1+\cdots+s_q+1.
\ee
\begin{definition}\label{def:diag-profile}
    Let $\lambda\in\Par$ and $K$ as in~\eqref{eq:kDiagSeq}.
    The (rescaled) \textbf{diagonal profile} (see Figure~\ref{fig:partition}) of $\lambda$ is the function 
    \begin{equation}
d^{\lambda}\colon [0,1]\to [0,1], \qquad
t\mapsto \frac{(\lfloor K t\rfloor-Kt +1)D^{\lambda}_{\lfloor K t\rfloor} + (Kt -\lfloor Kt \rfloor)D^{\lambda}_{\lfloor Kt \rfloor+1}}{K},
    \end{equation}
    with the convention $D_0^{\lambda}:=0$.
\end{definition}

Equivalently, the graph of $d^{\lambda}$ is the linear interpolation of the points
\[
\left(\frac{j}{K},\frac{D^{\lambda}_j}{K}\right), \qquad 0\leq j\leq K.
\]
The diagonal profile satisfies the following properties: $d^{\lambda}(0)=d^{\lambda}(1)=0$ and, if we set $t_0:=q/K\in(0,1)$, then $d^{\lambda}(t)=t$ on $[0,t_0]$ and $d^{\lambda}$ is non-increasing on $[t_0,1]$.

\begin{ex}
\label{ex:iso-dil}
The simplest examples of diagrams isospectral to $\lambda$ are the dilations $M\lambda$, for any $M\in\N$; indeed, we have $C_k^{M\lambda}=M^{k+1}C_k^{\lambda}$ for all $k\geq 1$ and $q(M\lambda)=Mq(\lambda)$.
The definition also gives $d^{M\lambda}=d^{\lambda}$.
\end{ex}
\begin{ex}
\label{ex:iso-conj}
The conjugate partitions $\lambda$ and  $\lambda'$ are also isospectral, as $C_k^{\lambda}=C_k^{\lambda'}$ for all $k\geq 1$ (this can be seen using~\eqref{eq:recC} below, or constructing a rerooting bijection) and $q(\lambda)=q(\lambda')$.
Conjugate partitions also have the same diagonal sequence and, therefore, the same diagonal profile $d^{\lambda}=d^{\lambda'}$.
\end{ex}

We can now state the main result of this article.
\begin{thm}[Isospectrality theorem]
\label{thm:isospectrality} 
Two partitions $\lambda$ and $\mu$ are  isospectral if and only if $d^{\lambda}=d^{\mu}$.
\end{thm}
The equivalence relations developed in Section~\ref{sec:equiv_rels} underpin both the bijective proof of the `if' direction of the theorem in Section~\ref{sec:bijection} and the generating function proof of the full theorem in Section~\ref{sec:proof_enumeration}.

\begin{ex}
\label{ex:iso-MP}
\ytableausetup{boxsize=.5em}
When $\lambda=(1)$ is the Young diagram of size $1$, the limiting spectral distribution $F^\lambda$ is the classical Marchenko-Pastur distribution $F(\de x)=\frac{1}{2\pi}\sqrt{\frac{4-x}{x}}\bm{1}_{(0,4)}(x)\de x$, a result that goes back to~\cite{MP1967}.
By Theorem~\ref{thm:isospectrality}, the following Young diagrams are isospectral with the same limit law:
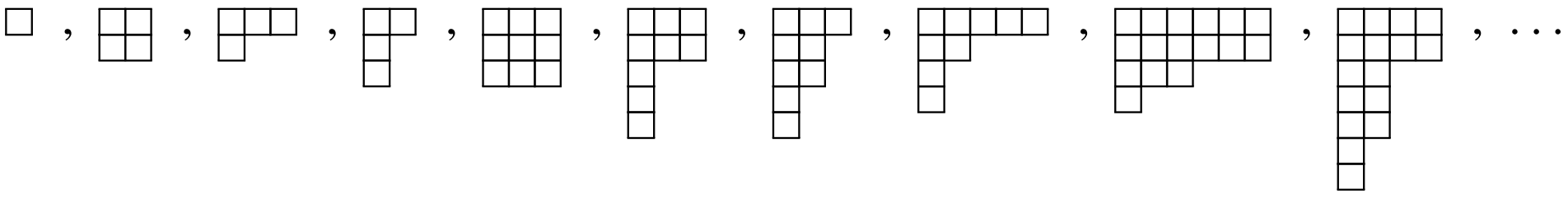
\[
\ydiagram{1}\; \,\, , \,\,
\ydiagram{2,2}\;\,\, , \,\,
\ydiagram{3,1}\;  \,\, , \,\,
\ydiagram{2,1,1}\;  \,\, , \,\,
\ydiagram{3,3,3}\;  \,\, , \,\,
\ydiagram{3,3,1,1,1}\;  \,\, , \,\,
\ydiagram{3,2,2,1,1}\;  \,\, , \,\,
\ydiagram{5,2,1,1}\;  \,\, , \,\,
\ydiagram{6,6,3,1}\;  \,\, , \,\,
\ydiagram{4,4,2,2,2,1,1}\; \,\, , \,\,\ldots 
\]
(there are infinitely many of them).
\end{ex}

\subsection{Enumeration of $\lambda$-plane trees}
The first terms of the sequence $\left(C^{\lambda}_k\right)_{k\geq 0}$ can be readily computed from the definition (or using the recursions in Proposition~\ref{prop:recC_root} and Corollary~\ref{coro:recC}):
\begin{align}
C_0^{\lambda}
&= \ell(\lambda),
&\qquad
C_1^{\lambda}
&= |\lambda|,
\label{eq:mom01} \\
C_2^{\lambda}
&= \sum_i \lambda_i^2 + \sum_j (\lambda_j')^2,
&\qquad
C_3^{\lambda}
&= \sum_i \lambda_i^3
  + \sum_j (\lambda_j')^3
  + 3 \sum_{(i,j)\in\lambda} \lambda_i \lambda_j'.
\label{eq:mom23}
\end{align}

For general $k\geq1$, the number $C_k^{\lambda}$ of $\lambda$-plane trees on $k+1$ vertices can be expressed as a homogeneous polynomial of degree $k+1$ in the multiplicities of $\lambda$ and $\lambda'$; this is reminiscent of the polynomiality appearing in Stanley’s character formula~\cite{Stanley06, Rattan08, Feray10,DolegaFeraySniady10,DolegaFeraySniady14}.
The coefficients of such a polynomial are `parity-refined' enumerations of $r$-plane trees and admit explicit formulae as products of binomial coefficients.

For $\bm{a}=(a_1,\dots,a_r)\in\N^r$ and $\bm{e}=(e_1,\dots,e_r)\in\Z_{\geq 0}^r$, we use the notation
\be
\label{eq:enumeration-notation}
\bm{a}^{\bm{e}} = \prod_{i=1}^r a_i^{e_i}, \qquad
|\bm{e}|:= e_1+\cdots +e_r, \qquad
e_{\leq j}:= e_1+\cdots +e_j, \qquad 
e_{\geq j}:= e_j+\cdots +e_r.
\ee
We also use the convention $\binom{-1}{0}=1$.

\begin{thm}[Enumeration theorem]
\label{thm:summationFormula}
Let $\lambda$ be a partition and $\lambda'$ its conjugate, with multiplicity vectors $\bm{a}=(a_1,\ldots,a_r)$ and $\bm{a}'=(a'_1,\ldots,a'_r)$, respectively.
For every $k\geq 1$, the number of $\lambda$-plane trees on $k+1$ vertices is
\begin{equation}
\label{eq:summationFormula}
C_{k}^{\lambda}=\sum_{\substack{\bm{e},\bm{o}\in \Z_{\geq0}^r\colon \\ |\bm{e}|+|\bm{o}|=k+1}} s(\bm{e},\bm{o}) \, \bm{a}^{\bm{e}}{\bm{a}'}^{\bm{o}},
\end{equation}
where $s(\bm{e},\bm{o})$ is the number of $r$-plane trees with $e_i$ even vertices labelled $i$ and $o_i$ odd vertices labelled $i$, for all $i\in \llbracket r\rrbracket$. 
An explicit formula for these numbers is
\be
\label{eq:s_e_o}
s(\bm e,\bm o)
=
\frac{1}{k}
\prod_{j=1}^r
\binom{e_{\geq j}+o_{\leq r-j+1}-1}{e_j}
\binom{o_{\geq j}+e_{\leq r-j+1}-1}{o_j}
\ee
for all $\bm{e},\bm{o}\in \Z_{\geq0}^r$ such that $|\bm{e}|+|\bm{o}|=k+1$.
\end{thm}

We will prove this enumerative result in Section~\ref{sec:proof_enumeration}.
The coefficients $s(\bm{e},\bm{o})$ can be seen as a multivariate refinement of the Narayana numbers; see Section~\ref{sec:rectangular}.

When $\lambda=\lambda'$ is self-conjugate, we have $a_i=a_i'$ for all $i\in\llbracket r\rrbracket$, and~\eqref{eq:summationFormula} can be simplified by removing the distinction between even and odd vertices.
This leads to the formula presented in~\cite[Theorem 3.5]{BisiCunden24}.

\subsection{Organisation of the paper}
\label{subsec:organisation}

The rest of the paper is organised as follows.

In Section~\ref{sec:equiv_rels}, we introduce three equivalence relations on Young diagrams, defined respectively in terms of combinatorial sequences of $\lambda$-plane trees, diagonal sequences, and partial conjugations.
We state their coincidence in Theorem~\ref{thm:eqrels}, deduce the isospectrality Theorem~\ref{thm:isospectrality}, and prove that equality of diagonal sequences is the same as equivalence by partial conjugation.

In Section~\ref{sec:bijection}, we construct an explicit bijection between the $\lambda$-plane trees associated with partially conjugate partitions, thereby proving that partial conjugation preserves the combinatorial sequence.

Section~\ref{sec:genFun} develops a generating function approach.
Starting from recursions for $\lambda$-plane trees, we derive a scalar functional equation for their generating function.
This gives an alternative proof that the combinatorial sequence is invariant under partial conjugation and proves the converse implication, thus completing the proof of Theorem~\ref{thm:eqrels}.
The same equation also shows that the limiting distribution $F^\lambda$ is algebraic, by providing an explicit algebraic equation for its Cauchy transform.

In Section~\ref{sec:proof_enumeration}, we use the generating function equation to prove the parity-refined enumeration formula of Theorem~\ref{thm:summationFormula}.

Section~\ref{sec:special} is devoted to applications and examples.
We consider rectangular partitions, (elongated) staircase partitions, and fat hooks, obtaining formulae for their combinatorial sequences and explicit descriptions of the corresponding limiting distributions.

Finally, in Section~\ref{sec:future}, we discuss some directions for future research.

\section{Equivalence relations on Young diagrams and isospectrality}
\label{sec:equiv_rels}
In this section, we introduce three equivalence relations on Young diagrams and show how their coincidence (Theorem~\ref{thm:eqrels} below, a key combinatorial result of this work) easily implies the isospectrality theorem (Theorem~\ref{thm:isospectrality}).
We then proceed to prove the easier equality of Theorem~\ref{thm:eqrels}, leaving the other one for the following two sections.

\subsection{Equivalence relations on Young diagrams}
\label{subsec:keyComb}

\begin{definition}
We let $\mathcal{R}_{\tree}\subseteq\Par\times\Par$ be the following equivalence relation on integer partitions:
\begin{equation}
    (\lambda,\mu)\in \mathcal{R}_{\tree} \qquad\iff\qquad \text{$C^{\lambda}_k=C^{\mu}_k$ for all $k\geq1$}.
\end{equation}
\end{definition}

We use the following {partial order} on $\N^2$: 
\begin{equation}
    (s,t)\preceq (u,v) \qquad \text{if and only if} \qquad s\leq u\quad\text{and}\quad t\leq v.
\end{equation} 

Define, for any $(s,t)\in\N^2$, the involution
\be
\label{eq:def:partial:conjugation}
R_{(s,t)}\colon \N^2\to\N^2, \qquad (i,j)\mapsto R_{(s,t)}(i,j)=
\begin{cases}
(j+s-t,i+t-s) &\text{if $(s,t)\preceq (i,j)$,}\\
(i,j)&\text{otherwise.}
\end{cases}
\ee
Restricting $R_{(s,t)}$ to a diagram $\lambda$, the transformation yields another set $R_{(s,t)}\lambda\subseteq \N^2$, defined as
\[
R_{(s,t)}\lambda:=\{R_{(s,t)}(i,j):(i,j)\in\lambda\}.
\]
In general, $R_{(s,t)}$ can be thought of as the transformation that `conjugates' only the subdiagram to the southeast of the cell $(s,t)$.
For this reason, we call $R_{(s,t)}\lambda$ the \textbf{partial conjugation} of $\lambda$ at $(s,t)$.

\begin{figure}
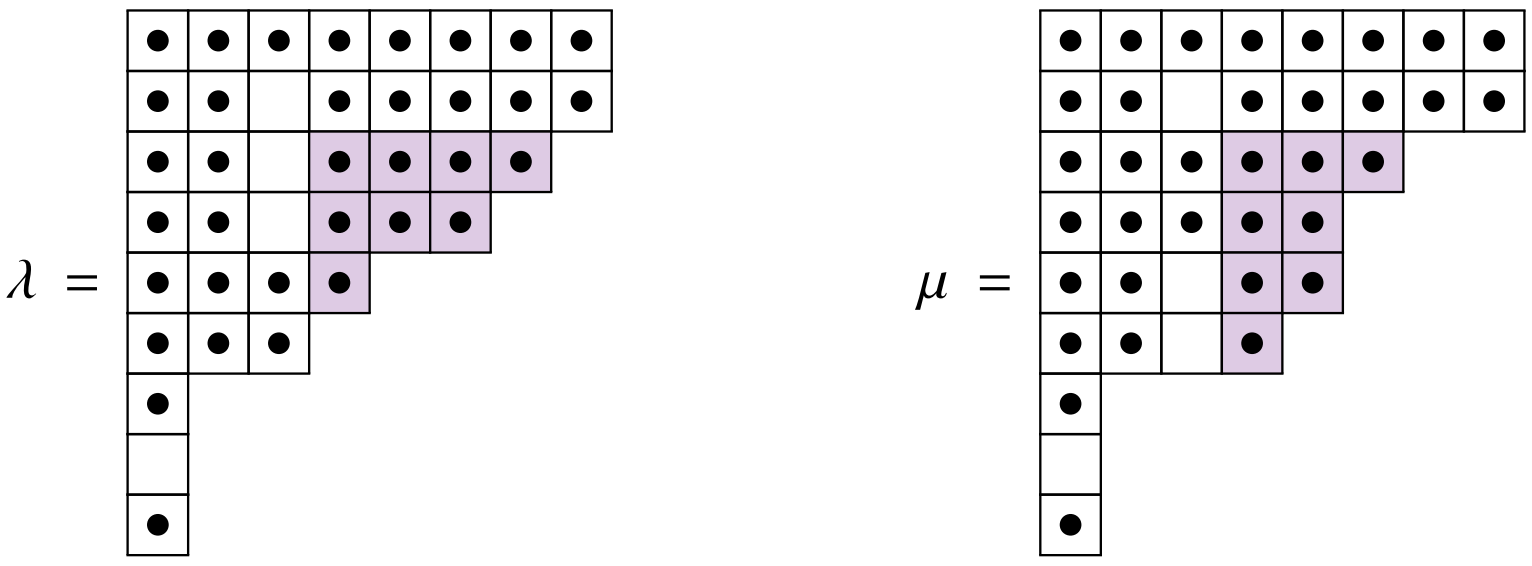

\centering
\ytableausetup{boxsize=1em}
\[
\lambda \,=\, 
\vcenter{\hbox{%
\begin{ytableau}
*(white)\bullet &\bullet &\bullet &\bullet &\bullet &\bullet &\bullet &\bullet\\
\bullet &\bullet & &\bullet &\bullet &\bullet &\bullet &\bullet\\
\bullet &\bullet & &*(diag4)\bullet &*(diag4)\bullet &*(diag4)\bullet &*(diag4)\bullet\\
\bullet &\bullet & &*(diag4)\bullet &*(diag4)\bullet &*(diag4)\bullet\\
\bullet &\bullet &\bullet &*(diag4)\bullet\\
\bullet &\bullet &\bullet\\
\bullet\\
\\
\bullet
\end{ytableau}%
}}
\hspace{2cm} 
\mu \, =\, 
\vcenter{\hbox{%
\begin{ytableau}
*(white)\bullet &\bullet &\bullet &\bullet &\bullet &\bullet &\bullet &\bullet\\
\bullet &\bullet & &\bullet &\bullet &\bullet &\bullet &\bullet\\
\bullet &\bullet &\bullet &*(diag4)\bullet &*(diag4)\bullet &*(diag4)\bullet\\
\bullet &\bullet &\bullet &*(diag4)\bullet &*(diag4)\bullet \\
\bullet &\bullet & &*(diag4)\bullet&*(diag4)\bullet\\
\bullet &\bullet & &*(diag4)\bullet\\
\bullet\\
\\
\bullet
\end{ytableau}
}}
\]
\caption{
The  Young diagram $\lambda=(8,8,7,6,4,3,1,1,1)$ on the left, and the Young diagram $\mu=(8,8,6,5,5,4,1,1,1)$ on the right obtained from $\lambda$ by applying the partial conjugation $R_{(3,4
)}$.
The admissible cells are marked by bullets.}
\label{fig:diagrams_BR}
\end{figure}

For $\lambda\in\Par$ and $(s,t)\in \lambda$, the image $R_{(s,t)}\lambda$ is in general not a Young diagram.
If it is, we say the cell $(s,t)$ is \textbf{admissible} for $\lambda$ (or  that $R_{(s,t)}$ is an admissible partial conjugation for $\lambda$).
See Figure~\ref{fig:diagrams_BR}.

The cell $(1,1)$ is admissible for every Young diagram, and $R_{(1,1)}\lambda=\lambda'$.

\begin{definition}
We define the equivalence relation $\mathcal{R}_{\conj}\subseteq\Par\times\Par$ by declaring that $(\lambda,\mu)\in\mathcal{R}_{\conj}$ if there exist $m\geq 0$ and partitions $\lambda=\lambda^{(0)},\lambda^{(1)},\ldots,\lambda^{(m)}=\mu$ such that, for every $r\in\llbracket m\rrbracket$, $\lambda^{(i)}$ is obtained from $\lambda^{(i-1)}$ by an admissible partial conjugation.
\end{definition}
This is indeed an equivalence relation: the case $m=0$ gives reflexivity, symmetry follows because partial conjugations are involutions, and transitivity follows by concatenating sequences.

\begin{figure}
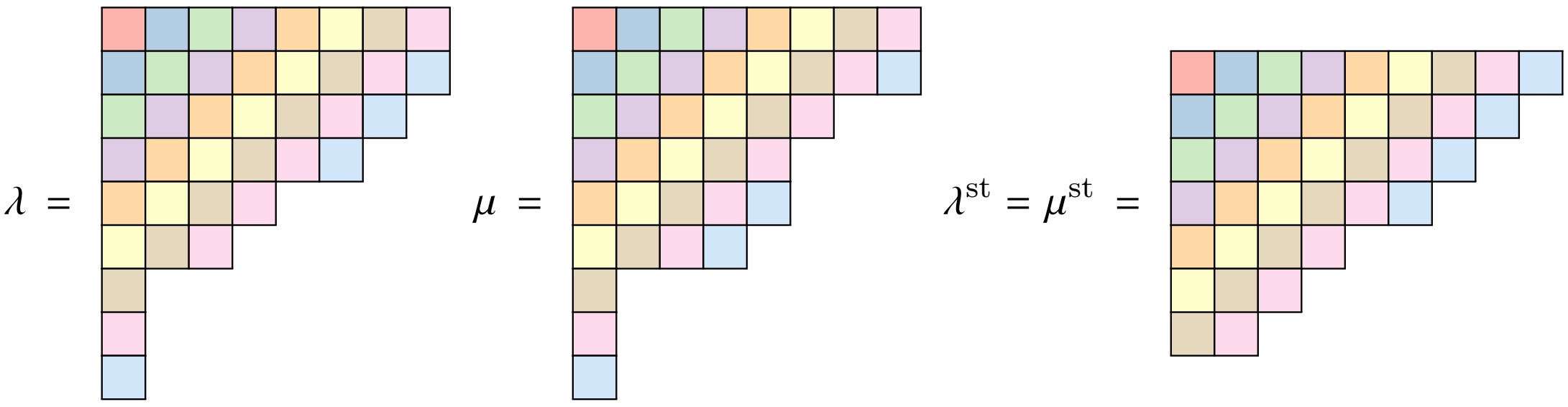

\centering
\[
\lambda \,=\, 
\vcenter{\hbox{
\begin{ytableau}
*(diag1) & *(diag2) & *(diag3) & *(diag4) & *(diag5) & *(diag6) & *(diag7) & *(diag8) \\
*(diag2) & *(diag3) & *(diag4) & *(diag5) & *(diag6) & *(diag7) & *(diag8) & *(diag9) \\
*(diag3) & *(diag4) & *(diag5) & *(diag6)  & *(diag7) & *(diag8) & *(diag9) \\
*(diag4) & *(diag5) & *(diag6) & *(diag7) & *(diag8) & *(diag9) \\
*(diag5) & *(diag6) & *(diag7) & *(diag8) \\
*(diag6) & *(diag7) & *(diag8) \\
*(diag7) \\
*(diag8) \\
*(diag9)
\end{ytableau}}}
\hspace{.2cm}
\mu \,=\, 
\vcenter{\hbox{
\begin{ytableau}
*(diag1)  & *(diag2)  & *(diag3)  & *(diag4)  &
*(diag5)  & *(diag6)  & *(diag7)  & *(diag8)  \\
*(diag2)  & *(diag3)  &   *(diag4)     & *(diag5)  &
*(diag6)  & *(diag7)  & *(diag8)  & *(diag9)  \\
*(diag3)  & *(diag4)  & *(diag5)  & *(diag6)  &
*(diag7)  & *(diag8)  \\
*(diag4)  & *(diag5)  & *(diag6)  & *(diag7)  &
*(diag8)  \\
*(diag5)  & *(diag6)  &     *(diag7)      & *(diag8)  &
*(diag9)  \\
*(diag6)  & *(diag7)  &    *(diag8)        & *(diag9)  \\
*(diag7)  \\
*(diag8)\\
*(diag9)
\end{ytableau}}}
\hspace{.2cm}
\lambda^{\strict}=\mu^{\strict} \,=\, 
\vcenter{\hbox{
\begin{ytableau}
*(diag1) & *(diag2) & *(diag3) & *(diag4) & *(diag5) & *(diag6) & *(diag7) & *(diag8) & *(diag9) \\
*(diag2) & *(diag3) & *(diag4) & *(diag5) & *(diag6) & *(diag7) & *(diag8) & *(diag9) \\
*(diag3) & *(diag4) & *(diag5) & *(diag6) & *(diag7) & *(diag8) & *(diag9) \\
*(diag4) & *(diag5) & *(diag6) & *(diag7) & *(diag8) & *(diag9) \\
*(diag5) & *(diag6) & *(diag7) & *(diag8) \\
*(diag6) & *(diag7) & *(diag8) \\
*(diag7) & *(diag8)
\end{ytableau}}}
\]
\caption{The first two Young diagrams from the left, $\lambda=(8,8,7,6,4,3,1,1,1)$ and  $\mu=(8,8,6,5,5,4,1,1,1)$, are in the same class with respect to $\mathcal{R}_{\conj}$ (see Figure~\ref{fig:diagrams_BR}).
Their diagonal sequence is $D^{\lambda}=D^{\mu}=(1,2,3,4,5,6,7,7,4)$; different diagonals are shown in different colours.
The diagram on the right is the unique strict partition $\lambda^{\strict}=\mu^{\strict}=(9,8,7,6,4,3,2)$ with the same diagonal sequence as $\lambda$ and $\mu$.}
\label{fig:diagrams_BR2}
\end{figure}

\begin{definition}
Let $\mathcal{R}_{\diag}\subseteq\Par\times\Par$ be the equivalence relation defined by
\begin{equation}
    (\lambda,\mu)\in \mathcal{R}_{\diag} \qquad\iff\qquad  D^{\lambda}=D^{\mu}.
\end{equation}
\end{definition}
Various properties of diagonal sequences of Young diagrams have recently been studied in~\cite{Neubauer25}.
The following observation, illustrated in Figure~\ref{fig:diagrams_BR2}, is key for our purposes.

\begin{prop}[\cite{Neubauer25}]
\label{prop:diagonal-sequence}
For any $\lambda\in\Par$, there exists a unique strict partition $\lambda^{\strict}\in\Strict$ such that $(\lambda,\lambda^{\strict})\in\mathcal{R}_{\diag}$. 
\end{prop}

Informally, the strict representative is obtained by moving the cells northeast along their diagonals as far as the Young-diagram condition permits.

\begin{rem}
The size of a Young diagram is invariant under each of the three equivalence relations $\mathcal{R}_{\tree}$, $\mathcal{R}_{\conj}$, and $\mathcal{R}_{\diag}$ (for $\mathcal{R}_{\tree}$, recall from~\eqref{eq:mom01} that $C_1^{\lambda}= |\lambda|$).
Therefore, for all $n\in\N$, the three relations on $\Par$ can be naturally restricted to $\Par_n$, the set of partitions of $n$.
\end{rem}

We can now state our main result on these equivalence relations.

\begin{thm}[$\mathcal{R}_{\tree}=\mathcal{R}_{\conj}=\mathcal{R}_{\diag}$]
\label{thm:eqrels}
The three equivalence relations on $\Par$ defined above coincide.
\end{thm}

An immediate corollary of Theorem~\ref{thm:eqrels} and Proposition~\ref{prop:diagonal-sequence} is the following.
\begin{coro}
\label{coro:eqrels}
Every equivalence class of the common relation $\mathcal{R}_{\tree}=\mathcal{R}_{\conj}=\mathcal{R}_{\diag}$ contains a unique strict partition.
\end{coro}

\begin{ex}
\label{ex:iso0}
It is clear that any $\lambda\in\Par$ is $\mathcal{R}_{\conj}$-equivalent and $\mathcal{R}_{\diag}$-equivalent to its conjugate $\lambda'$.
From Example~\ref{ex:iso-conj} it also follows that $(\lambda,\lambda')\in\mathcal{R}_{\tree}$.
\end{ex}

\begin{ex}
\label{ex:iso1}
A smallest example of Young diagrams that are equivalent in the sense of Theorem~\ref{thm:eqrels} but are not conjugates of each other is the pair
\ytableausetup{boxsize=1em}
\[
\lambda=(3,1)=\ydiagram{3,1}\; , \qquad\qquad \mu=(2,2)=\ydiagram{2,2}\; .
\]
We clearly have $\mu=R_{(1,2)}\lambda$ and $D^{\lambda}=(1,2,1)=D^{\mu}$, so $\lambda$ and $\mu$ are $\mathcal{R}_{\conj}$- and $\mathcal{R}_{\diag}$-equivalent.
The fact that $(\lambda,\mu)\in\mathcal{R}_{\tree}$ is more difficult to prove directly; see Example~\ref{ex:Catalan} for a proof based on generating functions.
\end{ex}

\begin{ex}
\label{ex:non-iso}
The Young diagrams
\[
\lambda=(3,2,1) = \ydiagram{3,2,1}\; , \qquad\qquad \mu=(2,2,2) = \ydiagram{2,2,2}\; ,
\]
have different diagonal sequences $D^{\lambda}=(1,2,3)$ and $D^{\mu}=(1,2,2,1)$, so they are not $\mathcal{R}_{\diag}$-equivalent.
The fact that $(\lambda,\mu)\notin \mathcal{R}_{\conj}$ can be seen by noting that no partial conjugation changes a staircase partition.
Finally, $(\lambda,\mu)\notin \mathcal{R}_{\tree}$ is not hard to check by direct inspection of the first terms of the combinatorial sequence~\eqref{eq:mom01}--\eqref{eq:mom23}: we have $C^{\lambda}_1=|\lambda|=6=|\mu|=C^{\mu}_1$, but
\[
C^{\lambda}_2
=\sum_i\lambda_i^2+\sum_j{\lambda_j'}^2
=28
\neq 30
=\sum_i\mu_i^2+\sum_j{\mu_j'}^2=C^{\mu}_2.
\]
\end{ex}

Corollary~\ref{coro:eqrels}, together with the fact that the three relations preserve partition size, immediately yields the following enumeration of the equivalence classes in $\Par_n$.

\begin{coro}
For every $n\in\N$, the number of equivalence classes in $\Par_n$ under any of the three relations is the number of strict partitions of $n$:
\[
\left|\Par_n/\mathcal R_{\tree}\right|
=
\left|\Par_n/\mathcal R_{\conj}\right|
=
\left|\Par_n/\mathcal R_{\diag}\right|
=
|\Strict_n|.
\]
\end{coro}

\subsection{Isospectrality}

\begin{figure}
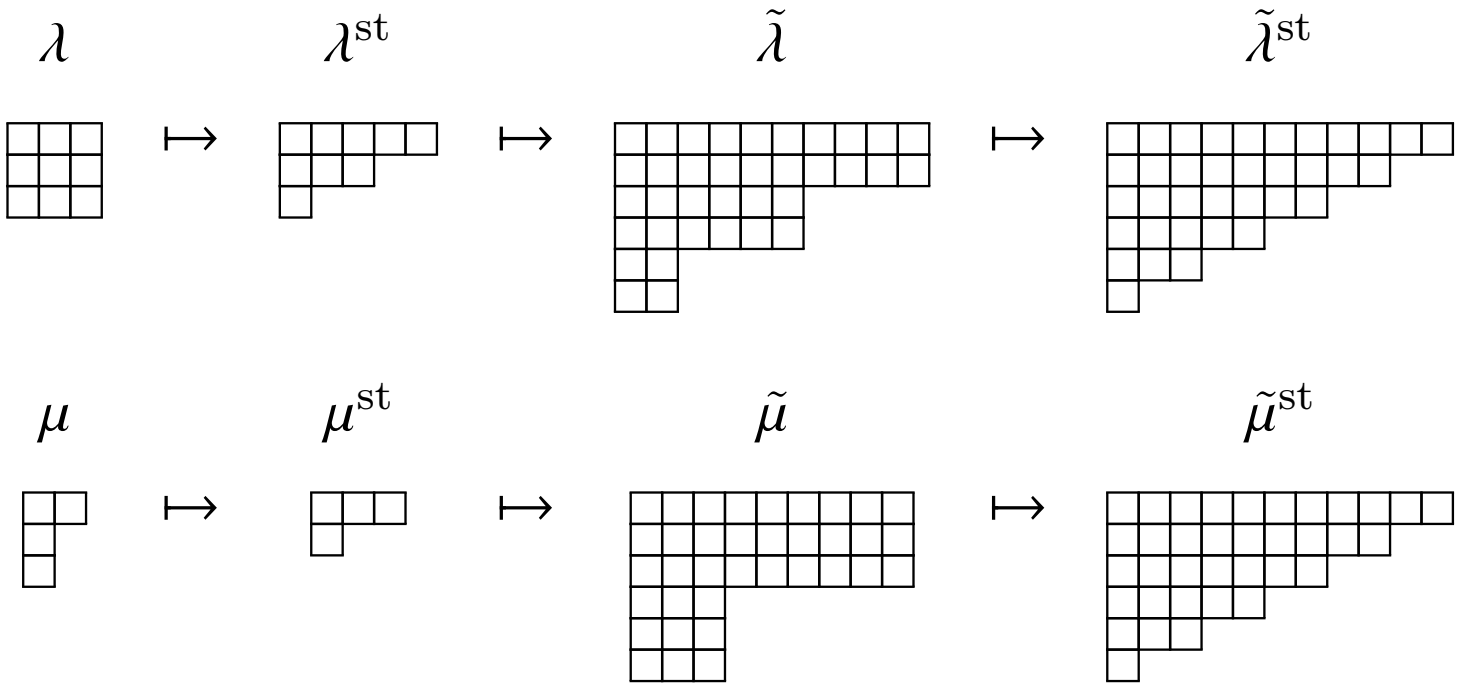

\ytableausetup{boxsize=.5em}
\[
\begin{array}{c@{\quad}c@{\quad}c@{\quad}c@{\quad}c@{\quad}c@{\quad}c}
\lambda
&  & \lambda^{\strict}
&  & \tilde\lambda
&  & \tilde\lambda^{\strict}
\\[0.4em]
\ydiagram{3,3,3}
&\mapsto  & \ydiagram{5,3,1}
& \mapsto & \ydiagram{10,10,6,6,2,2}
& \mapsto & \ydiagram{11,9,7,5,3,1}
\\[1em]\\
\mu
&  & \mu^{\strict}
&  & \tilde\mu
&  & \tilde\mu^{\strict}
\\[0.4em]
\ydiagram{2,1,1}
&\mapsto & \ydiagram{3,1}
&\mapsto & \ydiagram{9,9,9,3,3,3}
&\mapsto & \ydiagram{11,9,7,5,3,1}
\end{array}
\]
\caption{Illustration of the proof of Theorem~\ref{thm:isospectrality} for $\lambda=(3,3,3)$ and $\mu=(2,1,1)$.
The first and third arrows in each row indicate passage to the strict representative, while the middle arrow indicates dilation by $q(\mu)$ in the first row and by $q(\lambda)$ in the second.
The two procedures lead to the same strict partition.}
\label{fig:strict:dilation}
\end{figure}

We now deduce Theorem~\ref{thm:isospectrality} from Theorem~\ref{thm:main_S} and Theorem~\ref{thm:eqrels}.
\begin{proof}[Proof of Theorem~\ref{thm:isospectrality}]
Suppose first that $\lambda$ and $\mu$ belong to the same equivalence class.
By Theorem~\ref{thm:eqrels}, they have the same combinatorial sequence and the same diagonal sequence, and hence the same staircase size.
It then follows from Theorem~\ref{thm:main_S} that $F^\lambda=F^\mu$.
Moreover, their diagonal profiles coincide by Definition~\ref{def:diag-profile}.

Now let $\lambda,\mu\in\Par$ be arbitrary.
Define $\tilde\lambda:=q(\mu)\lambda^{\strict}$.
By Corollary~\ref{coro:eqrels}, the partitions $\lambda$ and $\lambda^{\strict}$ belong to the same equivalence class, as do $\tilde\lambda$ and $\tilde\lambda^{\strict}$.
Moreover, $\tilde\lambda$ is a dilation of $\lambda^{\strict}$.
It therefore follows from the observations above and Example~\ref{ex:iso-dil} that the four partitions
\[
\lambda,\qquad \lambda^{\strict},\qquad \tilde\lambda,\qquad \tilde\lambda^{\strict}
\]
are isospectral and have the same diagonal profile.
Similarly, defining $\tilde\mu:=q(\lambda)\mu^{\strict}$, we find that
\[
\mu,\qquad \mu^{\strict},\qquad \tilde\mu,\qquad \tilde\mu^{\strict}
\]
are isospectral and have the same diagonal profile.
See Figure~\ref{fig:strict:dilation}.
The advantage of defining $\tilde\lambda^{\strict}$ and $\tilde\mu^{\strict}$ is that they have the same staircase size
\[
q(\tilde\lambda^{\strict})
= q(\mu) q(\lambda^{\strict})
= q(\mu) q(\lambda)
= q(\mu^{\strict}) q(\lambda)
= q(\tilde\mu^{\strict}), 
\]
which we simply denote by $q$ in the following.

Assume $\lambda$ and $\mu$ are isospectral, so that $\tilde\lambda^{\strict}$ and $\tilde\mu^{\strict}$ also are.
We then have $(\tilde\lambda^{\strict}, \tilde\mu^{\strict})\in \mathcal{R}_{\tree}$ by Theorem~\ref{thm:main_S}, since the two partitions have the same staircase size.
By Corollary~\ref{coro:eqrels}, we have $\tilde\lambda^{\strict} = \tilde\mu^{\strict}$.
We conclude that $d^\lambda = d^{\tilde\lambda^{\strict}} = d^{\tilde\mu^{\strict}} = d^\mu$.

Conversely, assume $d^\lambda=d^\mu$, so that $d^{\tilde\lambda^{\strict}} = d^{\tilde\mu^{\strict}}$.
This implies $D^{\tilde\lambda^{\strict}} = D^{\tilde\mu^{\strict}}$; indeed, the rescaling factor $K$ in Definition~\ref{def:diag-profile} is the same for both partitions and equals $q/t_0$, where $q$ is their (common) staircase size and $t_0$ is the maximum $t\in [0,1]$ such that $d^{\tilde\lambda^{\strict}}(t)= d^{\tilde\mu^{\strict}}(t) =t$.
Equivalently, we have $(\tilde\lambda^{\strict}, \tilde\mu^{\strict})\in \mathcal{R}_{\diag}$.
Since both partitions are strict, Corollary~\ref{coro:eqrels} implies $\tilde\lambda^{\strict} = \tilde\mu^{\strict}$.
We conclude that $\lambda$ and $\mu$ are isospectral.
\end{proof}

\begin{rem}
Two partitions with the same staircase size have the same limiting distribution if and only if they have the same diagonal sequence.
Indeed, Theorem~\ref{thm:main_S} identifies equality of the limiting distributions with equality of the positive-index combinatorial sequences, and Theorem~\ref{thm:eqrels} identifies the latter with equality of diagonal sequences.
In particular, by Proposition~\ref{prop:diagonal-sequence}, the map $\lambda\mapsto F^\lambda$ is injective on strict partitions of any fixed \emph{staircase size}.
Moreover, the map $\lambda\mapsto F^\lambda$ is injective on strict partitions of any fixed \emph{size}, since the first moment of $F^\lambda$ is $|\lambda|/q(\lambda)^2$ and hence determines $q(\lambda)$ when $|\lambda|$ is fixed.
\end{rem}

\subsection{Partial conjugations and diagonal sequences}
\label{subsec:R_PC=R_DS}
Now we prove the easier equality of Theorem~\ref{thm:eqrels}:
\begin{thm}[$\mathcal{R}_{\conj}=\mathcal{R}_{\diag}$]
\label{thm:R_PC=R_DS}
Two Young diagrams are equivalent by partial conjugation if and only if they have the same diagonal sequence.
\end{thm}

It is convenient to define the \textbf{arm length} $\arm_{\lambda}(i,j):=\lambda_i-j$ of a cell $(i,j)\in\lambda$ as the number of cells to the right of $(i,j)$ in the diagram $\lambda$.
Similarly, the \textbf{leg length} $\leg_{\lambda}(i,j):=\lambda_j'-i$ is the number of cells below $(i,j)$.
We adopt the conventions $\leg_\lambda(i,0)=+\infty$ and $\arm_\lambda(0,j)=+\infty$.
\begin{lem}
\label{lem:admissible}
A cell $(i,j)$ is admissible for $\lambda$ if and only if 
\be
\label{eq:admissible}
\arm_{\lambda}(i,j)\leq \leg_{\lambda}(i,j-1)\qquad \text{and}\qquad \leg_{\lambda}(i,j)\leq \arm_{\lambda}(i-1,j).
\ee
\end{lem}
\begin{proof}
We only prove the first inequality, as the second is proven similarly.
For $j=1$, the first inequality holds automatically by convention, so suppose $j>1$.
After applying $R_{(i,j)}$, column $j$ extends down to row $i+\arm_\lambda(i,j)$, whereas the unchanged column $j-1$ extends down to row $i+\leg_\lambda(i,j-1)$.
The Young-diagram condition along this boundary is therefore equivalent to the first inequality in~\eqref{eq:admissible}.
\end{proof}

\begin{lem}
\label{lem:PC-preserves-diagonals}
Admissible partial conjugations preserve the diagonal sequence.
\end{lem}
\begin{proof}
Under $R_{(s,t)}$, every moved cell $(i,j)$ is sent to $(j+s-t,i+t-s)$, whose coordinate sum is still $i+j$.
All other cells remain fixed, so the number of cells on each diagonal is unchanged.
\end{proof}

\begin{lem}
\label{lem:PC:connected}
Fix  $\lambda\in\Par$.
The unique strict partition $\lambda^{\strict}\in\Strict$ with the same diagonal sequence as $\lambda$ (recall Proposition~\ref{prop:diagonal-sequence}) can be obtained from $\lambda$ by a sequence of at most $\lambda'_1$ admissible partial conjugations.
\end{lem}
\begin{proof}
We proceed by induction on $|\lambda|$.
The claim is immediate for $|\lambda|=1$, so assume that $|\lambda|\geq2$.
Let the diagonal sequence of $\lambda$ be $D^\lambda=(1,2,\dots,q,q^{s_q},(q-1)^{s_{q-1}},\dots,1^{s_1})$, and let $l:=q+\sum_{i=1}^qs_i$ be the number of diagonals in $\lambda$.
By~\eqref{eq:def:diagonal}, we have $l\ge \lambda_1$. 

Let us first consider the case $\lambda_1=l$ and set $\tilde\lambda=(\lambda_2,\dots,\lambda_{\lambda'_1})$.
By the induction hypothesis, we can transform this partition into a strict partition with its diagonal sequence $(1,\dots,q-1,(q-1)^{s_q},\dots,1^{s_2})$ via at most $\lambda_1'-1$ admissible partial conjugations.
The diagram $\tilde\lambda$ has $q-1+\sum_{i=2}^q s_i<l$ nonzero diagonals.
By Lemma~\ref{lem:PC-preserves-diagonals}, every intermediate diagram has first row of length strictly less than $l$.
It therefore fits below the unchanged first row of $\lambda$, and the corresponding partial conjugations, with their row coordinates shifted by one, remain admissible in the full diagram.
Thus, at most $\lambda_1'-1$ admissible partial conjugations yield the strict partition $\lambda^{\strict}$.

Next assume $\lambda_1<l$. Let $j\in \bra{l}$ be such that $(l-j+1,j)\in\lambda$.
We claim that the cell $(1,j)$ is admissible.
Since $l$ is the last nonempty diagonal, $\lambda'_j=l-j+1$.
Therefore, if $j>1$,
\[
\arm_\lambda(1,j)=\lambda_1-j<l-j=\lambda'_j-1\le \lambda'_{j-1}-1=\leg_\lambda(1,j-1),
\]
which proves the first inequality in Lemma~\ref{lem:admissible} (if $j=1$, the inequality still holds by the convention $\leg_{\lambda}(1,0)=+\infty$).
The second inequality is automatic because $i=1$, so Lemma~\ref{lem:admissible} proves the claim.
Applying the admissible partial conjugation $R_{(1,j)}$, we obtain a partition $\tilde\lambda$ with $\tilde\lambda_1=l$, so we are back to the previous case.
Moreover, if $j>1$, the transformation $R_{(1,j)}$ leaves the first column unchanged, so $\tilde\lambda'_1=\lambda'_1$.
If $j=1$, then $R_{(1,1)}$ is ordinary conjugation, and hence $\tilde\lambda'_1=\lambda_1<l=\lambda'_1$.
Thus, in either case, $\tilde\lambda'_1\leq\lambda'_1$.
Since $\tilde\lambda$ needs at most $\tilde\lambda'_1 -1$ admissible partial conjugations to be transformed into a strict partition, we conclude that $\lambda$ needs at most $\lambda'_1$ admissible partial conjugations to be transformed into the (same) strict partition.
\end{proof}

\begin{proof}[Proof of  Theorem~\ref{thm:R_PC=R_DS}]
Lemma~\ref{lem:PC-preserves-diagonals} gives $\mathcal R_{\conj}\subseteq\mathcal R_{\diag}$.
Conversely, suppose that $(\lambda,\mu)\in\mathcal{R}_{\diag}$.
By Proposition~\ref{prop:diagonal-sequence}, $\lambda$ and $\mu$ have the same strict representative $\nu$.
By Lemma~\ref{lem:PC:connected}, $(\lambda,\nu)\in\mathcal{R}_{\conj}$ and $(\mu,\nu)\in\mathcal{R}_{\conj}$.
As $\mathcal{R}_{\conj}$ is an equivalence relation, we conclude that $(\lambda,\mu)\in\mathcal{R}_{\conj}$.
\end{proof}

\section{Bijection for partial conjugations}
\label{sec:bijection}

The goal of this section is to prove the following.
\begin{thm}[$\mathcal{R}_{\conj}\subseteq\mathcal{R}_{\tree}$]
\label{thm:partial1}
Let $\lambda$ and $ \mu$ be two partitions that differ by a single partial conjugation. Then, $C^{\lambda}_k=C^{\mu}_k$ for every integer $k\ge {1}$.
\end{thm}

The proof exhibits an explicit bijection between the corresponding labelled plane trees.
The bijection is illustrated in Figure~\ref{fig:bijection}, which we recommend consulting while reading the rest of the section.  
Before giving the details, let us outline the bijection. 
If the partial conjugation is in fact a full conjugation, we simply re-root the tree at the first child of the root: all vertices keep the same labels but change parity, thus yielding a $\lambda'$-plane tree.
Equivalently, this can be seen as a clockwise rotation of the labelled tree.
Another simple case occurs when the partial conjugation affects only a single cell: the diagram remains unchanged, so one may take the identity map as the bijection.
In the general case, the idea is to rotate around only those subtrees whose edges correspond to cells in the subdiagram affected by the partial conjugation.
These subtrees are at distance at least $2$ (see Figure~\ref{fig:bijection} and Claim~\ref{claim:induced} below), so the corresponding rotations commute.
In each rotation, the components outside the rotated subtree are reattached without changing their internal structure, vertex labels, plane order, or vertex parities, as in Figure~\ref{fig:bijection}.
Finally, in accordance with~\eqref{eq:def:partial:conjugation}, we add $t-s$ (respectively, $s-t$) to the labels of vertices of the rotated subtrees that were even (respectively, odd) before the rotations.

Since it is not immediate that this procedure works, we use the contour-word encoding of labelled plane trees introduced below to justify it.

\begin{figure}
\centering
\begin{subfigure}[c]{0.48\textwidth}
\centering
\ytableausetup{boxsize=1em}
$\lambda=$
\raisebox{3\height}{%
\begin{ytableau}
*(white) & & & & & & &\\
 & & & & & & &\\
 & & &*(diag4) &*(diag4) &*(diag4) &*(diag4)\\
 & & &*(diag4) &*(diag4) &*(diag4)\\
 & & &*(diag4)\\
 & &\\
\\
\\
\\
\end{ytableau}}
\end{subfigure}
\vspace{3mm}
\begin{subfigure}[c]{0.48\textwidth}
\centering
$\mu=$
\raisebox{3\height}{%
\begin{ytableau}
*(white) & & & & & & &\\
 & & & & & & &\\
 & & &*(diag4) &*(diag4) &*(diag4)\\
 & & &*(diag4) &*(diag4) \\
 & & &*(diag4)&*(diag4)\\
 & & &*(diag4)\\
\\
\\
\\
\end{ytableau}}
\vspace{1mm}
\end{subfigure}\\

\begin{subfigure}[c]{0.48\textwidth}
\centering

\scalebox{.7}{
 \begin{forest}
 for tree={edge={thick}}
[{1,3},red,
[{2,4},edge={draw=red},red
[{3,2},edge={draw}]
[{4,1},edge={draw},
[{5,5},edge={draw},blue,
[{6,4},edge={draw=blue},blue,
[{7,1},edge={draw}]
[{8,5},edge={draw=blue},blue]
[{9,4},edge={draw=blue},blue]]
[{10,3},edge={draw=blue},blue,
[{11,1},edge={draw}]]]
[{12,8},edge={draw}]]
[{13,4},edge={draw=red},red]],
[{14,1},edge={draw},
[{15,6},edge={draw}]],
[{16,3},edge={draw},
[{17,5},edge={draw},brown,
[{18,4},edge={draw=brown},brown,
[{19,3},edge={draw=brown},brown,
[{20,2},edge={draw}
]
[{21,7},edge={draw=brown},brown]]
[{22,1},edge={draw},
[{23,5},edge={draw}]]]
[{24,1},edge={draw}]
[{25,4},edge={draw=brown},brown,
[{26,5},edge={draw=brown},brown,
[{27,2},edge={draw}]
[{28,2},edge={draw}]]]]]]
\end{forest}}
\vspace{3mm}
\end{subfigure}
$\stackrel{\Psi}{\mapsto}$
\begin{subfigure}[c]{0.48\textwidth}
\centering
\scalebox{.7}{
 \begin{forest}
 for tree={edge={thick}}
[{2,3},red,
[{13,5},edge={draw=red},red,
[{3,2},edge={draw}],
[{4,1},edge={draw},
[{6,5},edge={draw},blue,
[{8,4},edge={draw=blue},blue,
[{7,1},edge={draw}]],
[{9,3},edge={draw=blue},blue],
[{5,4},edge={draw=blue},blue,
[{10,4},edge={draw=blue},blue],
[{11,1},edge={draw}]]],
[{12,8},edge={draw}]]],
[{1,4},edge={draw=red},red],
[{14,1},edge={draw},
[{15,6},edge={draw}]],
[{16,3},edge={draw},
[{18,3},edge={draw},brown,
[{19,4},edge={draw=brown},brown,
[{21,6},edge={draw=brown},brown,
[{20,2},edge={draw}]]],
[{17,6},edge={draw=brown},brown,
[{22,1},edge={draw},
[{23,5},edge={draw}]],
[{25,3},edge={draw=brown},brown,
[{24,1},edge={draw}],
[{26,6},edge={draw=brown},brown],
[{27,2},edge={draw}],
[{28,2},edge={draw}]]]]]]
\end{forest}}
\vspace{3mm}
\end{subfigure}
{\footnotesize
\setlength{\tabcolsep}{0.5pt}%
\resizebox{\linewidth}{!}{%
\begin{tabular}{ccccccccccccccccccccccccccccccccccccccccccccccccccccccc}
     \color{red}1&\color{red}2&3&\color{red}2&4&\color{blue}5&\color{blue}6&7&\color{blue}6&\color{blue}8&\color{blue}6&\color{blue}9&\color{blue}6&\color{blue}5&{\color{blue}10}&11&{\color{blue}10}&\color{blue}5&4&12&4&\color{red}2&{\color{red}13}&\color{red}2&\color{red}1&14&15&14&\color{red}1&16&{\color{brown}17}&{\color{brown}18}&{\color{brown}19}&20&{\color{brown}19}&{\color{brown}21}&{\color{brown}19}&{\color{brown}18}&22&23&22&{\color{brown}18}&{\color{brown}17}&24&{\color{brown}17}&{\color{brown}25}&{\color{brown}26}&27&{\color{brown}26}&28&{\color{brown}26}&{\color{brown}25}&{\color{brown}17}&16&\color{red}1\\
     \color{red}3&\color{red}4&2&\color{red}4&1&\color{blue}5&\color{blue}4&1&\color{blue}4&\color{blue}5&\color{blue}4&\color{blue}4&\color{blue}4&\color{blue}5&\color{blue}3&1&\color{blue}3&\color{blue}5&1&8&1&\color{red}4&\color{red}4&\color{red}4&\color{red}3&1&6&1&\color{red}3&3&\color{brown}5&\color{brown}4&\color{brown}3&2&\color{brown}3&\color{brown}7&\color{brown}3&\color{brown}4&1&5&1&\color{brown}4&\color{brown}5&1&\color{brown}5&\color{brown}4&\color{brown}5&2&\color{brown}5&2&\color{brown}5&\color{brown}4&\color{brown}5&3&\color{red}3\\\hline
     \color{red}2&{\color{red}13}&3&{\color{red}13}&4&\color{blue}6&\color{blue}8&7&\color{blue}8&\color{blue}6&\color{blue}9&\color{blue}6&\color{blue}5&{\color{blue}10}&{\color{blue}5}&11&{\color{blue}5}&\color{blue}6&4&12&4&{\color{red}13}&{\color{red}2}&\color{red}1&\color{red}2&14&15&14&\color{red}2&16&{\color{brown}18}&{\color{brown}19}&{\color{brown}21}&20&{\color{brown}21}&{\color{brown}19}&{\color{brown}18}&{\color{brown}17}&22&23&22&{\color{brown}17}&{\color{brown}25}&24&{\color{brown}25}&{\color{brown}26}&{\color{brown}25}&27&{\color{brown}25}&28&{\color{brown}25}&{\color{brown}17}&{\color{brown}18}&16&\color{red}2\\
     \color{red}4&\color{red}4&2&\color{red}4&1&\color{blue}4&\color{blue}5&1&\color{blue}5&\color{blue}4&\color{blue}4&\color{blue}4&\color{blue}5&\color{blue}3&\color{blue}5&1&\color{blue}5&\color{blue}4&1&8&1&\color{red}4&\color{red}4&\color{red}3&\color{red}4&1&6&1&\color{red}4&3&\color{brown}4&\color{brown}3&\color{brown}7&2&\color{brown}7&\color{brown}3&\color{brown}4&\color{brown}5&1&5&1&\color{brown}5&\color{brown}4&1&\color{brown}4&\color{brown}5&\color{brown}4&2&\color{brown}4&2&\color{brown}4&\color{brown}5&\color{brown}4&3&\color{red}4\\\hline
     \color{red}2&{\color{red}13}&3&{\color{red}13}&4&\color{blue}6&\color{blue}8&7&\color{blue}8&\color{blue}6&\color{blue}9&\color{blue}6&\color{blue}5&{\color{blue}10}&{\color{blue}5}&11&{\color{blue}5}&\color{blue}6&4&12&4&{\color{red}13}&{\color{red}2}&\color{red}1&\color{red}2&14&15&14&\color{red}2&16&{\color{brown}18}&{\color{brown}19}&{\color{brown}21}&20&{\color{brown}21}&{\color{brown}19}&{\color{brown}18}&{\color{brown}17}&22&23&22&{\color{brown}17}&{\color{brown}25}&24&{\color{brown}25}&{\color{brown}26}&{\color{brown}25}&27&{\color{brown}25}&28&{\color{brown}25}&{\color{brown}17}&{\color{brown}18}&16&\color{red}2\\
     \color{red}3&\color{red}5&2&\color{red}5&1&\color{blue}5&\color{blue}4&1&\color{blue}4&\color{blue}5&\color{blue}3&\color{blue}5&\color{blue}4&\color{blue}4&\color{blue}4&1&\color{blue}4&\color{blue}5&1&8&1&\color{red}5&\color{red}3&\color{red}4&\color{red}3&1&6&1&\color{red}3&3&\color{brown}3&\color{brown}4&\color{brown}6&2&\color{brown}6&\color{brown}4&\color{brown}3&\color{brown}6&1&5&1&\color{brown}6&\color{brown}3&1&\color{brown}3&\color{brown}6&\color{brown}3&2&\color{brown}3&2&\color{brown}3&\color{brown}6&\color{brown}3&3&\color{red}3
  \end{tabular}%
}%
\par}
\caption{Illustration of the bijection $\Psi$ from Section~\ref{subsec:bijection}.
We consider the Young diagrams $\lambda=(8,8,7,6,4,3,1,1,1)$ and $\mu=(8,8,6,5,5,4,1,1,1)$ shown on top, which differ by the partial conjugation at the cell $(s,t)=(3,4)$.
The shaded regions are the subdiagram $\pi$ of $\lambda$ and its image $\tilde\pi$ in $\mu$, respectively.
The starting object is the $\lambda$-plane tree $T$ on the left, where each node contains two coordinates: first the vertex (the vertex set is $V=\bra{28}$), then the label of that vertex.
The first two rows below the trees are respectively the first and second coordinates (vertices above, labels below) of the contour word $W(T)$ from Definition~\ref{def:contour}.
The next two rows similarly give the result $R_{\color{brown}C_3} \circ R_{\color{blue}C_2} \circ R_{\color{red}C_1}(W(T))$ of the rotations of Definition~\ref{def:rotation:Delta} corresponding to the three connected components ${\color{red}C_1},{\color{blue}C_2},{\color{brown}C_3}$ (coloured in red, blue and brown respectively) of the graph $(K,E)$.
Finally, the last two rows show the result of the relabelling operation of Definition~\ref{def:relabeling}, which gives the $\mu$-word corresponding to the $\mu$-plane tree $\Psi(T)$ on the right. } 
\label{fig:bijection}
\end{figure}

\subsection{Contour words}
Throughout this subsection, $V$ denotes a nonempty finite set.
We start by recalling the standard notion of contour words of (rooted) plane trees, specialising it to plane trees with vertex set $V$ and a labelling function $c\colon V\to S$ for some label set $S$.

\begin{definition}[Contour word]
\label{def:contour}
    The \textbf{contour word} of a labelled plane tree $T$ with vertex set $V$ and label function $c\colon V \to S$ is a word $W(T)\in (V\times S)^{2|V|-1}$ defined recursively as follows.
    If $T$ consists only of its root $\rho$, set $W(T)=(\rho,c(\rho))$.
    Otherwise, let $T_1,\ldots,T_l$ be the labelled plane subtrees rooted at the children of $\rho$, ordered from left to right.
    Then
    \[W(T)=(\rho,c(\rho))W(T_1)(\rho,c(\rho))\dots W(T_l)(\rho,c(\rho)).\]
    If $S$ is a singleton, we omit the labels, both in the tree and in its contour word, and refer to the tree simply as a plane tree.
\end{definition}
That is, the contour word records the vertex-label pairs encountered along the `contour walk of the tree', which explores the tree in the anticlockwise direction, starting and ending at the root; see Figure~\ref{fig:bijection}.
As recalled in the next lemma, this is an encoding of the tree.

\begin{lem}
\label{lem:injective:contour}
    For fixed sets $V$ and $S$, the contour word function $W$ is injective on plane trees with vertex set $V$ and label set $S$.
\end{lem}
\begin{proof}
    Assume $W(T)=W(T')$ for two such trees $T,T'$ with common vertex set $V$.
    Each vertex appears in the contour word and always does so with its label.
    Therefore, the label functions of $T$ and $T'$ coincide. 
    
    For distinct $v,w\in V$, $v$ and $w$ appear as first coordinates in consecutive letters of $W(T)$ if and only if $\{v,w\}$ is an edge of $T$.
    Therefore, the graph structures of $T$ and $T'$ coincide.
    The root appears first in the contour word, so it is the same in the two trees.
    Finally, by construction the first occurrences of the children of each vertex follow their left-to-right order, so the plane structures also coincide.
\end{proof}

For words $w\in A^n$ we adopt the notation $w=w^1\ldots w^n$.
If $A=A_1\times A_2$, we write $w^i=(w^i_1,w^i_2)$ for $i\in\bra n$. 
We next define a set of words which will turn out to be the image of the set of plane trees with vertex set $V$ via the contour word map $W$ of Definition~\ref{def:contour}.
\begin{definition}[Word with support $V$]
\label{def:word}
We define words with support $V$ recursively in $|V|$.
If $V=\{\rho\}$, the only word with support $V$ is the one-letter word $\rho$.
If $|V|\ge 2$, a word $w\in V^{2|V|-1}$ with first letter $\rho$ is a \textbf{word with support $V$} if it can be written as
\[
w=\rho w_{(1)}\rho\cdots w_{(l)}\rho
\]
for some $l\ge 1$, where each $w_{(i)}$ is a word with support $V_i$ and the nonempty sets $V_1,\dots,V_{l}$ form a partition of $V\setminus\{\rho\}$.

Let $0$ denote an auxiliary symbol not in $V$.
A \textbf{cyclic word with support $V$} is a word $u=w0$ obtained by appending $0$ to a word $w$ with support $V$.
We read $u$ cyclically, returning to the first letter after the final $0$; thus $u^{i+2|V|}=u^i$ for every integer $i$.
\end{definition}

If $w$ is the contour word of a plane tree with root $\rho$, the words $w_{(1)},\dots,w_{(l)}$ in its decomposition at $\rho$ are the contour words of the subtrees rooted at the children of $\rho$, in order from left to right.
In the cyclic word $u=w0$, the symbol $0$ represents an extra leaf attached to $\rho$: between the end of $w$ and its beginning, the contour walk follows the new edge from $\rho$ to $0$ and back.

\begin{lem}
\label{lem:words}
    The map $W$ is a bijection between plane trees with vertex set $V$ and words with support $V$.
\end{lem}  
\begin{proof}
We first prove by induction on $|V|$ that $W$ maps plane trees with vertex set $V$ to words with support $V$.
The case $|V|=1$ is immediate.
Now let $T$ be a plane tree with $|V|\ge 2$ and root $\rho$, and let $T_1,\dots,T_l$ be the subtrees rooted at its children, in order from left to right.
Their vertex sets $V_1,\dots,V_l$ partition $V\setminus\{\rho\}$, and by induction each $W(T_i)$ is a word with support $V_i$.
Hence $W(T)=\rho W(T_1)\rho\cdots W(T_l)\rho$ is a word with support $V$ by Definition~\ref{def:word}.

Injectivity follows from Lemma~\ref{lem:injective:contour}.
We prove surjectivity by induction on $|V|$.
For $|V|=1$, the only word with support $V$ is the contour word of the one-vertex tree.
Now let $|V|\ge 2$ and let $w$ be a word with support $V$.
By Definition~\ref{def:word}, $w=\rho w_{(1)}\rho\cdots w_{(l)}\rho$, where $\rho=w^1$ and the supports $V_1,\dots,V_l$ of the child subwords partition $V\setminus\{\rho\}$.
By induction, each $w_{(i)}$ is the contour word of a plane tree $T_i$ with vertex set $V_i$.
Taking $\rho$ as the root and attaching the roots of $T_1,\dots,T_l$ as its children in that order gives a plane tree with vertex set $V$ and contour word $w$.
\end{proof}

It is convenient to extend our definition of $\lambda$-plane trees to include the case of not-necessarily-Young diagrams.
For the rest of this section, let $\diagr$ be a nonempty finite subset of $\Z^2$.

\begin{definition}[$\Delta$-plane tree with vertex set $V$]
\label{def:Delta-plane}
A \textbf{$\diagr$-plane tree} with vertex set $V$ is a rooted plane tree with that vertex set, equipped with a labelling of the vertices $c\colon V \to \Z$ such that, if $v_0,v_1$ are adjacent in the tree with $v_0$ even and $v_1$ odd, then $(c(v_0),c(v_1))\in \diagr$.
\end{definition}

We next generalise Definition~\ref{def:word} to words with labels, corresponding to $\Delta$-plane trees.

\begin{definition}[$\Delta$-word with support $V$]
\label{def:delta-word}
    A \textbf{$\Delta$-word with support $V$} is any $w\in (V\times\Z)^{2|V|-1}$ such that the following conditions hold.
    \begin{itemize}
        \item $w^1_1\dots w^{2|V|-1}_1$ is a word with support $V$.
        \item For all $i,j\in\bra{2|V|-1}$, if $w_1^i=w_1^j$, then $w^i_2=w^j_2$.
        \item For all $1\leq i<|V|$, $(w_2^{2i-1},w_2^{2i})\in\Delta$ and $(w_2^{2i+1},w_2^{2i})\in\Delta$.
    \end{itemize}
\end{definition}
Since the contour walk starts at the root and changes parity at each step, the odd positions record even vertices and the even positions record odd vertices.
The next corollary then follows from Lemma~\ref{lem:words} and Definitions~\ref{def:contour}, \ref{def:Delta-plane} and~\ref{def:delta-word}.
\begin{coro}
\label{cor:word-trees}
The function $W$ is a bijection between $\Delta$-plane trees with vertex set $V$ and $\Delta$-words with support $V$.
\end{coro}

\subsection{Connected sets}

Throughout this subsection, $V$ denotes a nonempty finite set.

\begin{definition}[Connected set]
\label{def:connected}
    Let $w$ be a word with support $V$.
    Write $w=\rho w_{(1)}\rho\cdots w_{(l)}\rho$ for its decomposition at $\rho=w^1$, for some $l\geq 1$, where $w_{(i)}$ has support $V_i$ for $i\in\bra{l}$ and $V\setminus \{\rho\}=\bigsqcup_{i=1}^{l} V_i$ (if $w=\rho$, take $l=0$).
    We define connectedness recursively.
    A nonempty set $C\subseteq V$ is \textbf{connected} (for $w$) if one of the following conditions holds:
    \begin{itemize}
        \item $C\subseteq V_i$ for some $i$ and $C$ is connected for $w_{(i)}$.
        \item $\rho\in C$ and, for each $i$ with $C\cap V_i\neq \varnothing$, the set $C\cap V_i$ is connected for $w_{(i)}$ and contains $w_{(i)}^1$.
    \end{itemize}
    For a cyclic word $u=w0$, we say that $C$ is connected for $u$ if it is connected for $w$.
    
    For $C\subseteq V$ and a word $w$ with support $V$, cyclic or not, set $I_C:=\{i\in\bra{|w|}\colon w^i\in C\}$, where $|w|$ denotes the length of $w$.
    If $w$ is cyclic, the indices in $I_C$ are taken modulo $|w|$.
\end{definition}
A nonempty set $C\subseteq V$ is connected for $w$ if and only if it induces a connected subtree of $W^{-1}(w)$.
Indeed, a connected set that avoids the root must lie in a single child subtree, whereas a set containing the root is connected precisely when each nonempty intersection with a child subtree is connected and contains the root of that subtree.
Each of the coloured sets in Figure~\ref{fig:bijection} is a connected set. 

We will require the following properties of connected sets.
The first states that if no two consecutive positions in a segment of the word carry letters from $C$, then all letters from $C$ in that segment are equal.
The second states that, when we read forward from a position $i\in I_C$, the first pair of consecutive letters from $C$ starts at a position of the same parity as $i$.
\begin{lem}
\label{lem:parity:repetition}
Let $u$ be a cyclic word with support $V\not\ni 0$ and let $C\subseteq V$ be connected, with $|C|\geq 2$.
\begin{enumerate}
    \item\label{item:parity:repetition-1}
    Let $i,j\in I_C$ with $i\le j$.
    If $I_C\cap \bra{i,j}$ contains no consecutive integers, then $u^r=u^i$ for every $r\in I_C\cap \bra{i,j}$.
    \item\label{item:parity:repetition-2} For every $i\in I_C$, let $m_{I_C}(i)$ be the smallest integer $j>i$ such that $u^{j-1},u^j\in C$.
    Then $m_{I_C}(i)-1-i$ is even.
\end{enumerate}
\end{lem}
\begin{proof}
To prove~\ref{item:parity:repetition-1}, it suffices to show that $u^i=u^j$ whenever $j>i+1$ and $I_C\cap\bra{i,j}=\{i,j\}$.
Indeed, under the hypothesis of~\ref{item:parity:repetition-1}, we can apply this assertion to each successive pair of positions in $I_C\cap\bra{i,j}$.

We prove the assertion by induction on $|V|$, the base case $|V|=2$ being clear.
If $u^1\notin C$, by Definition~\ref{def:connected}, $C$ lies in the support of a single child subword and is connected for that subword.
Therefore, we can apply the induction hypothesis to this subword with $0$ appended.

Now suppose that $\rho=u^1\in C$.
Since no letter strictly between $i$ and $j$ belongs to $C$, there is no $\rho$ strictly between them.
Thus the segment from $i$ to $j$ lies in a block $\rho b\rho$, where $b$ is either a child subword or the single letter $0$.
If $b$ contains no letter from $C$, then $u^i=u^j=\rho$.
Otherwise, $b$ is a child subword, and its first and last letters belong to $C$ by Definition~\ref{def:connected}, since both are the root of that child subtree.
If $u^i=\rho$, then $u^{i+1}\in C$; similarly, if $u^j=\rho$, then $u^{j-1}\in C$.
Since $j>i+1$, either case contradicts the hypothesis.
Hence both endpoints lie in $b$.
If the intersection of $C$ with the support of $b$ is a singleton, then $u^i=u^j$.
Otherwise, we apply the induction hypothesis to $b0$ and this intersection.

We now prove~\ref{item:parity:repetition-2}. Fix $i\in I_C$.
If $I_C$ contained no consecutive integers, then item~\ref{item:parity:repetition-1} applied on $\bra{i,i+2|V|}$ would imply that every vertex in $C$ equals $u^i$, contrary to $|C|\ge 2$.
Thus $m:=m_{I_C}(i)$ exists.
By minimality of $m$, the set $I_C\cap\bra{i,m-1}$ contains no consecutive integers.
Since $m-1\in I_C$, item~\ref{item:parity:repetition-1} gives $u^i=u^{m-1}$.
It thus remains to show that all occurrences of a given letter have the same position parity.
In the ordinary word $w$, if the letter is not first, all its occurrences lie in a single child subword, since the supports of the child subwords are pairwise disjoint.
We pass to that subword and repeat until the letter is first.
Successive occurrences are then separated by a child subword with support $D$ and length $2|D|-1$, so their positions differ by $(2|D|-1)+1=2|D|$.
Since the cyclic period $2|V|$ is even, the same parity property holds in $u=w0$.
Hence $u^i=u^{m-1}$ implies that $m-1-i$ is even.
\end{proof}

\subsection{Rotation}
For the remainder of this section, we assume that $V$ is a finite set with $|V|\ge 2$.

We now consider the subtrees obtained by removing a connected set from a tree.
We define and examine a rotation operation that moves each of these subtrees by one position around the given connected set.
For example, see how the four subtrees attached to the red connected set by black edges in Figure~\ref{fig:bijection} move counter-clockwise around the red connected set (ignoring the label change of the red vertices, for the moment).
In terms of cyclic words, rotating the trees around the connected set corresponds to rotating the set itself in the opposite direction.
\begin{definition}[Rotation]
\label{def:rotation}
Let $u=w0$ be a cyclic word with support $V\not\ni 0$, and let $C\subseteq V$ be connected with $|C|\ge 2$.
We define $R_C(u)=\tilde u$ by setting
\[
\tilde u^i=
\begin{cases}
u^i & i\notin I_C,\\
u^{m_{I_C}(i)} & i\in I_C,
\end{cases}
\]
where $I_C$ and $m_{I_C}(i)$ are defined in the previous subsection.
Since $0\notin C$, the final $0$ is unchanged, and we define $R_C(w)$ by $R_C(w)0=R_C(u)$.
\end{definition}

\begin{lem}
\label{lem:rotation}
    Let $w$ be a word with support $V$ and $C\subseteq V$ be connected with $|C|\ge 2$.
    Then $R_C(w)$ is a word with support $V$.
\end{lem}
\begin{proof}
Set $\rho:=w^1$ and $\tilde w:=R_C(w)$.
We proceed by induction on $|V|$.

First suppose that $C=V$ (which also covers the base case $|V|=2$).
Write $w=\rho bq$, where $b$ is the first child subword and $q$ is the remaining word starting at the second occurrence of $\rho$.
By Definition~\ref{def:rotation}, $\tilde w=bqb^1$.
This is a word with support $V$: in the recursive decomposition of $b$, we simply append $q$ as the last child subword at $b^1$.

Now suppose that $C\ne V$.
If $\rho\notin C$, then, by Definition~\ref{def:connected}, $C$ lies in the support of a single child subword and is connected for that subword.
All pairs of consecutive letters in $C$ occur within this subword, so rotating it and substituting it back into $w$ gives precisely $\tilde w$.
By induction, the rotated subword has the same support, so $\tilde w$ is a word with support $V$.

It remains to consider $\rho\in C$.
Definition~\ref{def:connected} implies that every subword in the recursive decomposition that meets $C$ starts with a letter in $C$.
Since $C\ne V$ and every letter of $V$ is the first letter of some subword in the recursive decomposition, at least one such subword starts outside $C$ and is therefore disjoint from $C$.
Among the subwords disjoint from $C$, choose one whose support has smallest cardinality.
It must consist of a single letter $a$, since otherwise its own child subwords would have smaller supports still disjoint from $C$.
Let $x$ be the letter on either side of $a$.
Removing $a$ from the list of child subwords of $x$ replaces $xax$ by $x$.
This leaves $C$ connected, so by induction the rotation of the shorter word is a word with support $V\setminus\{a\}$.

Let $i$ be the position of the $x$ left by shortening $xax$ to $x$, and let $y$ be the letter at position $i$ after rotating the shorter word.
Replacing $x$ by $xax$ before rotation leaves the pairs of consecutive letters in $C$ in the same cyclic order, since $a\notin C$.
If $x\in C$, both copies of $x$ therefore select the same next pair as the single occurrence did; if $x\notin C$, both remain unchanged.
Thus $\tilde w$ is obtained from the shorter rotated word by replacing $y$ by $yay$.
In the decomposition at $y$, this adds just one child subword, namely $a$.
Since $a$ did not appear in the shorter word, the new child support $\{a\}$ is disjoint from the others, and $\tilde w$ has support $V$.
\end{proof}

We extend Definition~\ref{def:rotation} to $\Delta$-words by simply transporting the labels along with their vertices.
\begin{definition}[Rotation of $\Delta$-words]
\label{def:rotation:Delta}
Let $w$ be a $\Delta$-word with support $V$ and label function $c\colon V\to\Z$, and let $C\subseteq V$ with $|C|\ge 2$ be connected for $w^1_1\dots w^{2|V|-1}_1$.
We define the rotation of $w$ by $C$ as
\[R_C(w)=(\tilde w^1,c(\tilde w^1))\dots(\tilde w^{2|V|-1},c(\tilde w^{2|V|-1})),\]
where $\tilde w=R_C(w^1_1\dots w^{2|V|-1}_1)$, which is a word with support $V$.    
\end{definition}
Note that the rotated word $R_C(w)$ of a $\Delta$-word $w$ need not be a $\Delta$-word.

\subsection{The bijection}
\label{subsec:bijection}

Since a rotation need not preserve the $\Delta$-word condition, we introduce the following relabelling operation.
\begin{definition}[Relabelling]
\label{def:relabeling}
    Let $w\in (V\times \Z
    )^{2|V|-1}$ for some finite $V$. Let $K\subseteq V$.
    Given $s,t\in\Z$ (kept implicit), we set $L_K(w)=\tilde w$ with
    \begin{equation}
    \label{eq:def:relabeling}\tilde w^l=\begin{cases}
    w^l&w^l_1\not\in K,\\
    (w^l_1,w^l_2+t-s)&w^l_1\in K, l\in 2\Z,\\
    (w^l_1,w^l_2+s-t)&w^l_1\in K,l\not\in2\Z.
    \end{cases}\end{equation}
    We similarly define $L'_K(w)$ by swapping $t$ and $s$ above, so that $L'_K=L^{-1}_K$.
\end{definition}
We are now ready to define the map used to construct the desired bijection; see Figure~\ref{fig:bijection}.
\begin{definition}[Main map]
\label{def:bijection}
    Let $\Delta'\subseteq\Delta\subseteq\Z^2$ be finite.
    Let $w$ be a $\Delta$-word with support $V$.
    Let $s,t\in\Z$.
    For $\varepsilon\in\{-1,1\}$, let 
    \begin{align*}
    I^\varepsilon&=\{2l+\varepsilon\colon l\in\bra{|V|-1},(w_2^{2l+\varepsilon},w_2^{2l})\in\Delta'\}, \\
    E&=\{\{w_1^{i},w_1^{i-\varepsilon}\}\colon\varepsilon\in\{-1,1\},i\in I^\varepsilon\}, \\
    K&=\bigcup_{e\in E}e.
    \end{align*}
    That is, $(K,E)$ is the subgraph of $W^{-1}(w)$ consisting of the edges whose label pairs belong to $\Delta'$ and their endpoints.
    We denote by $\mathfrak C$ the collection of vertex sets of the connected components of $(K,E)$.
    We define the \textbf{main map} by
    \begin{equation}
    \label{eq:def:Phi}
    \Phi_{\Delta',s,t}(w)=\bigl(L_K\circ\bigcirc_{C\in\mathfrak C}R_C\bigr)(w),
    \end{equation}
    where an empty composition is understood as the identity.
    We emphasise that, in this definition, $K$ refers to $w$ rather than the word obtained from it by the rotations.
\end{definition}

The next lemma shows that the main map is well defined and independent of the order of the rotations.
\begin{lem}
\label{lem:well-def}
    For all finite sets $\Delta'\subseteq\Delta\subseteq\Z^2$ and for all $s,t\in\Z$, the main map $\Phi_{\Delta',s,t}$ is well defined on the set of $\Delta$-words with support $V$ and takes values in the set of $\bra{-3M,3M}^2$-words with support $V$, where $M\in\N$ satisfies $\Delta\cup\{(s,t)\}\subseteq\bra{-M,M}^2$.
\end{lem}
\begin{proof}
Fix a $\Delta$-word $w$ with support $V$.
Since $\Delta\subseteq\bra{-M,M}^2$, the word $w$ is a $\bra{-M,M}^2$-word.
By Lemma~\ref{lem:rotation}, the first-coordinate word after rotation is still a word with support $V$.
Since each vertex keeps its label, rotation preserves the $\bra{-M,M}^2$-word condition.

For distinct $C,C'\in\mathfrak C$, the rotation $R_C$ changes only positions whose vertex lies in $C$, and the vertices at those positions remain in $C$.
It therefore leaves both $I_{C'}$ and the letters at those positions unchanged.
In particular, $C'$ remains connected.
Since each rotation depends only on the positions and letters of its own component, the rotations commute.
Consequently, $\bigcirc_{C\in\mathfrak C}R_C$ is well defined and produces a $\bra{-M,M}^2$-word with support $V$.

All occurrences of a vertex in the rotated word have the same position parity, so $L_K$ applies the same shift to every occurrence of that vertex.
The shift has absolute value at most $|t-s|\le 2M$, so the resulting labels lie in $\bra{-3M,3M}$.
Since relabelling leaves the first-coordinate word unchanged, $\Phi_{\Delta',s,t}(w)$ is a $\bra{-3M,3M}^2$-word with support $V$.
\end{proof}

The next lemma provides the final step.
\begin{lem}
    \label{lem:injective}
    Let $\lambda$ be a partition and $(s,t)\in\lambda$ be an admissible cell (recall Lemma~\ref{lem:admissible}).
    Let $\pi:=\{(i,j)\in\lambda:i\ge s,j\ge t\}$, $\tilde\pi:=\{(j+s-t,i+t-s):(i,j)\in\pi\}$ and $\mu:=R_{(s,t)}\lambda=(\lambda\setminus\pi)\cup\tilde\pi$ (see Figure~\ref{fig:diagrams_BR}), so that $\mu$ is also a partition.
    Then the main map $\Phi:=\Phi_{\pi,s,t}$ is an injection from the set of $\lambda$-words with support $V$ to the set of $\mu$-words with support $V$.
\end{lem}

Before proving Lemma~\ref{lem:injective}, let us deduce Theorem~\ref{thm:partial1}.
\begin{proof}[Proof of Theorem~\ref{thm:partial1}]
    By Lemma~\ref{lem:injective} and Corollary~\ref{cor:word-trees}, the map    $\Psi=W^{-1}\circ\Phi\circ W$ is an injection from $\lambda$-plane trees with vertex set $V$ to $\mu$-plane trees with vertex set $V$.
    Since $R_{(s,t)}\mu=\lambda$, the same argument gives an injection in the opposite direction.
    The two sets are finite, so they have the same cardinality and $\Psi$ is a bijection.
    For all $k\ge 1$, the number of $\lambda$-plane trees with vertex set $\bra{k+1}$ is $(k+1)!C_k^\lambda$, and the same holds for $\mu$.
    It follows that $C_k^\lambda=C_k^\mu$ for $k\ge 1$.
\end{proof}

\begin{proof}[Proof of Lemma~\ref{lem:injective}]
Let $M:=\max\{\ell(\lambda),\ell(\lambda')\}$.
By Lemma~\ref{lem:well-def}, $\tilde w=\Phi_{\pi,s,t}(w)$ is a $\bra{-3M,3M}^2$-word.
We need to show that $\tilde w$ is in fact a $\mu$-word and that $w$ can be recovered from $\tilde w$.
To recover $w$, we first show that selecting consecutive letters from $\tilde w$ whose label pair lies in $\tilde\pi$ recovers the graph $(K,E)$; we then use this graph to undo the relabelling and the rotations.

Let $I^\varepsilon$, $E$, and $K$ be the sets associated with $w$ in Definition~\ref{def:bijection}, with $\Delta=\lambda$ and $\Delta'=\pi$.
Let $\tilde I^\varepsilon$, $\tilde E$, and $\tilde K$ be the sets associated with $\tilde w$ by the same definition, with $\Delta=\bra{-3M,3M}^2$ and $\Delta'=\tilde\pi$.
We first show that $(K,E)$ is the subgraph of $W^{-1}(w)$ induced by $K$.
    
\begin{claim}
\label{claim:induced}
If both $w_1^{i-1}$ and $w_1^i$ belong to $K$ for some $i\in\bra{2,2|V|-1}$, then $\{w_1^{i-1},w_1^i\}\in E$.
\end{claim}
\begin{proof}
Every vertex in $K$ appears in $w$ in a consecutive pair whose label pair lies in $\pi$.
In that pair, the label at the odd position is the first coordinate, so it is at least $s$; the label at the even position is the second coordinate, so it is at least $t$.
Since each vertex has a fixed label and appears only at positions of the same parity, these bounds apply to every occurrence in $w$ of a vertex in $K$.
The label pair at positions $i-1,i$, with the odd position first, therefore lies in $\pi$: it belongs to $\lambda$ because $w$ is a $\lambda$-word, and it satisfies both inequalities defining $\pi$.
By Definition~\ref{def:bijection}, this gives $i-1\in I^{-1}$ if $i$ is even and $i\in I^1$ if $i$ is odd.
In either case, $\{w_1^{i-1},w_1^i\}\in E$.
\end{proof}

We next show that, if the labels at two consecutive positions in $w$ form a pair in $\pi$, then the labels at those same positions in $\tilde w$ form a pair in $\tilde\pi$.
The edge at an individual pair of positions may change, but taken together these pairs give exactly the edges in $E$.
\begin{claim}
\label{claim:related}
For each $\varepsilon\in\{-1,1\}$, we have $I^\varepsilon\subseteq\tilde I^\varepsilon$.
Moreover,
\[
E':=\bigl\{\{\tilde w_1^i,\tilde w_1^{i-\varepsilon}\}
:\varepsilon\in\{-1,1\},\ i\in I^\varepsilon\bigr\}=E.
\]
\end{claim}
\begin{proof}
Consider the cyclic words $u=w0$ and $\tilde u=\tilde w0$.
For each $C\in\mathfrak C$, let $J_C:=I_C\cap(I_C+1)$.
By Claim~\ref{claim:induced}, $j\in J_C$ if and only if the vertices at positions $j-1$ and $j$ form an edge in $E$ with both endpoints in $C$.

Fix $j\in J_C$ and let $m:=m_{I_C}(j)$.
Lemma~\ref{lem:parity:repetition}-\ref{item:parity:repetition-1} gives $u_1^j=u_1^{m-1}$.
Thus $u^j=u^{m-1}$, since each vertex has a fixed label.
Write $v:=R_C(w)0$.
Using Definition~\ref{def:rotation}, $j\in J_C$ and $u^j=u^{m-1}$, we obtain
\[
(v^{j-1},v^j)
=(u^{m_{I_C}(j-1)},u^{m_{I_C}(j)})
=(u^j,u^m)
=(u^{m-1},u^m).
\]

The other rotations leave positions $j-1,j$ unchanged, and relabelling does not change the vertices.
As $j\mapsto m_{I_C}(j)$ is a cyclic permutation of $J_C$, the preceding identity gives
\[
E'
=\bigcup_{C\in\mathfrak C}
  \bigl\{\{\tilde u_1^{j-1},\tilde u_1^j\}:j\in J_C\bigr\}
=\bigcup_{C\in\mathfrak C}
  \bigl\{\{u_1^{m-1},u_1^m\}:m\in J_C\bigr\}
=E.
\]

Finally, let $l\in\bra{|V|-1}$ and suppose that $2l+\varepsilon\in I^\varepsilon$.
We need to show that $2l+\varepsilon\in\tilde I^\varepsilon$.
Set $j:=\max\{2l+\varepsilon,2l\}$, so that $j-1,j$ are the positions $2l+\varepsilon,2l$ in increasing order.
Since $\{w_1^{2l+\varepsilon},w_1^{2l}\}\in E$, we have $j\in J_C$ for the component $C$ containing these vertices.
As above, let $m:=m_{I_C}(j)$ and $v:=R_C(w)0$.
Let $(a,b)$ be the labels at positions $m-1,m$ in $u$, with the odd position first.
Since $m\in J_C$, the edge $\{u_1^{m-1},u_1^m\}$ belongs to $E$, so $(a,b)\in\pi$ by the definition of $E$.
By Lemma~\ref{lem:parity:repetition}-\ref{item:parity:repetition-2}, $m-1-j$ is even, so $j$ and $m$ have opposite parity.
Thus the identity $(v^{j-1},v^j)=(u^{m-1},u^m)$ places the label $b$ at the odd position $2l+\varepsilon$ and the label $a$ at the even position $2l$.
The other rotations leave these positions unchanged, so after relabelling we obtain
\[
(\tilde w_2^{2l+\varepsilon},\tilde w_2^{2l})
=(b+s-t,a+t-s)\in\tilde\pi.
\]
Therefore $2l+\varepsilon\in\tilde I^\varepsilon$.
\end{proof}

We now consider the consecutive pairs of positions whose label pair in $w$ does not lie in $\pi$.

\begin{claim}
\label{claim:non-related}
We have $\tilde I^\varepsilon\subseteq I^\varepsilon$ for each $\varepsilon\in\{-1,1\}$, and $\tilde w$ is a $\mu$-word.
\end{claim}
\begin{proof}
By Claim~\ref{claim:related}, $(\tilde w_2^{2l+\varepsilon},\tilde w_2^{2l})$ lies in $\tilde\pi\subseteq\mu$ whenever $2l+\varepsilon\in I^\varepsilon$.
It therefore suffices to show that, for $l\in\bra{|V|-1}$ and $2l+\varepsilon\notin I^\varepsilon$, $(\tilde w_2^{2l+\varepsilon},\tilde w_2^{2l})$ lies in $\mu\setminus\tilde\pi=\lambda\setminus\pi$.

Since $2l+\varepsilon\notin I^\varepsilon$, we have $(w_2^{2l+\varepsilon},w_2^{2l})\in\lambda\setminus\pi$.
If neither $w_1^{2l+\varepsilon}$ nor $w_1^{2l}$ belongs to $K$, both letters are unchanged by $\Phi_{\pi,s,t}$, and the conclusion is clear.
If both belong to $K$, Claim~\ref{claim:induced} gives $2l+\varepsilon\in I^\varepsilon$, a contradiction.
It remains to consider the two cases in which exactly one vertex belongs to $K$.

Every vertex in $K$ occurs in a consecutive pair whose labels, read with the odd position first, form a cell of $\pi\subseteq\bra{s,\lambda'_t}\times\bra{t,\lambda_s}$.
Moreover, for each $C\in\mathfrak C$, rotation copies to each position in $I_C$ a letter from another position in $I_C$ of the opposite parity, by Lemma~\ref{lem:parity:repetition}-\ref{item:parity:repetition-2}.

Suppose first that $w_1^{2l}\in K$ and $w_1^{2l+\varepsilon}\notin K$.
Since $w_2^{2l}\ge t$ and $(w_2^{2l+\varepsilon},w_2^{2l})\notin\pi$, we have $\tilde w_2^{2l+\varepsilon}=w_2^{2l+\varepsilon}<s$.
The label copied to position $2l$ therefore comes from an odd position and lies in $\bra{s,\lambda'_t}$, and relabelling adds $t-s$, so
\[
t\le\tilde w_2^{2l}\le\lambda'_t+t-s
\le\lambda_{s-1}\le\lambda_{w_2^{2l+\varepsilon}},
\]
where the penultimate inequality follows from~\eqref{eq:admissible}, as $(s,t)$ is admissible.
Hence $(\tilde w_2^{2l+\varepsilon},\tilde w_2^{2l})\in\lambda\setminus\pi$.

Similarly, if $w_1^{2l+\varepsilon}\in K$ and $w_1^{2l}\notin K$, then $w_2^{2l+\varepsilon}\ge s$, so $\tilde w_2^{2l}=w_2^{2l}<t$.
The label copied to position $2l+\varepsilon$ therefore comes from an even position and lies in $\bra{t,\lambda_s}$, and relabelling adds $s-t$, so
\[
s\le\tilde w_2^{2l+\varepsilon}\le\lambda_s+s-t
\le\lambda'_{t-1}\le\lambda'_{w_2^{2l}},
\]
again by~\eqref{eq:admissible}.
Hence $(\tilde w_2^{2l+\varepsilon},\tilde w_2^{2l})\in\lambda\setminus\pi$.
\end{proof}

By Claim~\ref{claim:non-related}, $\tilde w$ is a $\mu$-word.
Moreover, Claims~\ref{claim:related} and~\ref{claim:non-related} give $\tilde I^\varepsilon=I^\varepsilon$ for $\varepsilon\in\{1,-1\}$.
Hence $\tilde E=E'=E$, so $\tilde K=K$.
Thus $(K,E)$ and its connected components can be recovered from $\tilde w$.

To prove injectivity, we now recover $w$.
First apply $L'_K$ (recall Definition~\ref{def:relabeling}) to $\tilde w$ to undo the relabelling, and write $u:=w0$ and $v:=L'_K(\tilde w)0$.
For each $C\in\mathfrak C$, the rotations preserve the set $I_C$ of positions carrying vertices in $C$, so both $I_C$ and $J_C=I_C\cap(I_C+1)$ can be read from $v$.

Fix $i\in I_C$.
Starting at $i$ and reading backwards in cyclic order, let $p$ be the first position in $J_C$ encountered; thus $p=i$ if $i\in J_C$.
Since $p\in J_C$, we have $m_{I_C}(p-1)=p$, so rotation copies $u^p$ to position $p-1$ and hence $v^{p-1}=u^p$.
By the choice of $p$, the set $I_C\cap\bra{p,i}$ contains no consecutive integers; hence Lemma~\ref{lem:parity:repetition}-\ref{item:parity:repetition-1} gives $u_1^p=u_1^i$.
Since each vertex has a fixed label, $u^i=u^p=v^{p-1}$.
This recovers every letter at a position in $I_C$, for each $C\in\mathfrak C$.
All remaining positions are unchanged by the rotations, so $w$ is determined by $\tilde w$.
\end{proof}

\section{Generating functions and algebraic equations}
\label{sec:genFun}

In this section, we derive recursions for the numbers of $\lambda$-plane trees with prescribed root label and translate them into a coupled system of functional equations.
We then reduce this system to a single scalar equation for the generating function.
This equation provides an alternative proof that the combinatorial sequence depends only on the diagonal sequence.
It also shows that distinct strict partitions have distinct combinatorial sequences, thereby completing the proof of Theorem~\ref{thm:eqrels}.
Finally, we prove that the Cauchy transform of $F^\lambda$ is algebraic and exhibit an explicit polynomial equation that it satisfies.

\subsection{Recursions}
\label{subsec:recursions}

We first derive a system of coupled recursions for the numbers of $\lambda$- and $\lambda'$-plane trees with prescribed root label.

Every $\lambda$-plane tree on $k+1$ vertices, with $k\geq1$, admits a natural decomposition.
Removing the edge joining the root $\rho$ to its leftmost child $v$ produces a plane tree rooted at $\rho$ and a plane tree rooted at $v$.
The former is a $\lambda$-plane tree whose root has the same label $i\in\llbracket\ell\rrbracket$ as the original root.
The latter is a $\lambda'$-plane tree, since each of its vertices changes parity, and its root is labelled $j$ for some $j$ such that $(i,j)\in\lambda$.
The two resulting trees have a total of $k-1$ edges.

Conversely, let $(i,j)\in\lambda$ and consider a $\lambda$-plane tree whose root is labelled $i$ and a $\lambda'$-plane tree whose root is labelled $j$.
Attaching the root of the second tree as the leftmost child of the root of the first produces a unique $\lambda$-plane tree.
Thus the decomposition is bijective.

Denote by $C_k^{\lambda,i}$ the number of $\lambda$-plane trees on $k+1$ vertices whose root is labelled $i$, and define $C_k^{\lambda',j}$ analogously.
We then obtain the following coupled recursions.

\begin{prop}
\label{prop:recC_root}
Let $\lambda\in\Par$.
For all $i\in\llbracket\ell\rrbracket$ and $j\in\llbracket\ell'\rrbracket$, we have $C_0^{\lambda,i}=C_0^{\lambda',j}=1$ and, for $k\geq1$,
\begin{align}
C_k^{\lambda,i}
&=
\sum_{j=1}^{\lambda_i}
\sum_{n=0}^{k-1}
C_n^{\lambda,i}C_{k-1-n}^{\lambda',j},
\label{eq:recC_root}
\\
C_k^{\lambda',j}
&=
\sum_{i=1}^{\lambda'_j}
\sum_{n=0}^{k-1}
C_n^{\lambda',j}C_{k-1-n}^{\lambda,i}.
\label{eq:recC_root'}
\end{align}
\end{prop}

Summing~\eqref{eq:recC_root} over $i$ and~\eqref{eq:recC_root'} over $j$ gives the following.

\begin{coro}
\label{coro:recC}
Let $\lambda\in\Par$.
Then
$C^{\lambda}_0=\ell(\lambda)$, $C^{\lambda'}_0=\ell(\lambda')$, and, for $k\geq 1$,
\begin{equation}
C_k^{\lambda} =C_{k}^{\lambda'}= \sum_{(i,j)\in\lambda} \, \sum_{n=0}^{k-1} C_n^{\lambda,i} C_{k-1-n}^{\lambda',j}.
\label{eq:recC}
\end{equation}
\end{coro}

The recursions above readily recover the initial terms~\eqref{eq:mom01}--\eqref{eq:mom23} of the combinatorial sequence.

\subsection{Coupled functional equations}
\label{subsec:coupled-eqns}

We now introduce the generating function of $\lambda$-plane trees:
\begin{equation}
\label{eq:M-lambda}
M^\lambda(z)
:=
\sum_{k\geq0}C_k^\lambda z^{k+1}
=
\ell(\lambda)z+|\lambda|z^2+\cdots.
\end{equation}
For each possible root label, define the root-refined generating function
\begin{equation*}
M^{\lambda,i}(z)
:=
\sum_{k\geq0}C_k^{\lambda,i}z^{k+1}
=
z+\lambda_i z^2+\cdots,
\qquad
i\in\llbracket\ell\rrbracket.
\end{equation*}
We define $M^{\lambda'}(z)$ and $M^{\lambda',j}(z)$ analogously for $j\in\llbracket\ell'\rrbracket$.

Suppressing the argument $z$ in the generating functions, the recursions of Proposition~\ref{prop:recC_root} translate into the system of functional equations
\begin{equation}
\label{eq:gf}
\begin{aligned}
M^{\lambda,i}
&=
z+M^{\lambda,i}\sum_{j=1}^{\lambda_i}M^{\lambda',j},
&
i\in\llbracket\ell\rrbracket,
\qquad\quad
M^\lambda
&=
\sum_{i=1}^{\ell}M^{\lambda,i}, 
\\
 M^{\lambda',j}
&=
z+M^{\lambda',j}\sum_{i=1}^{\lambda'_j}M^{\lambda,i},
&
j\in\llbracket\ell'\rrbracket,
\qquad
\quad 
M^{\lambda'}
&=
\sum_{j=1}^{\ell'}M^{\lambda',j}.
&
\end{aligned}
\end{equation}

We next reduce the above system by grouping the root-refined generating functions associated with equal parts.
Let $\bm{a}=(a_1,\ldots,a_r)$ and $\bm{a}'=(a'_1,\ldots,a'_r)$ be the multiplicity vectors of $\lambda$ and $\lambda'$, and $A_0,\dots,A_r$ and $A'_0,\dots,A'_r$ their partial sums, as in~\eqref{eq:A-A'}.
The recursions in Proposition~\ref{prop:recC_root} show inductively that the root-refined generating functions are all equal within each block of equal parts.
We may therefore set, for $i\in\llbracket r\rrbracket$,
\begin{align*}
H_i
&:=
M^{\lambda,j}
&&
\text{for any }A_{i-1}<j\leq A_i,
\\
H'_i
&:=
M^{\lambda',j}
&&
\text{for any }A'_{i-1}<j\leq A'_i.
\end{align*}
The system of functional equations~\eqref{eq:gf} thus reduces to
\begin{align}
\label{eq:gf_reduced-H}
H_i
&=
z+H_i\sum_{j=1}^{r-i+1}a'_jH'_j,
&&
i\in\llbracket r\rrbracket,
\\
\label{eq:gf_reduced-H'}
H'_j
&=
z+H'_j\sum_{i=1}^{r-j+1}a_iH_i,
&&
j\in\llbracket r\rrbracket,
\\
\label{eq:gf_reduced-M}
M^\lambda
&=
\sum_{i=1}^r a_iH_i,
\\
\label{eq:gf_reduced-M'}
M^{\lambda'}
&=
\sum_{j=1}^r a'_jH'_j.
\end{align}

In particular, 
\begin{equation}
\label{eq:general_M_H_1'}
    M^\lambda=1-\frac{z}{H'_1}.
\end{equation}

\begin{rem}
For particular pairs of partitions, one may eliminate the root-refined generating functions directly from the coupled system~\eqref{eq:gf_reduced-H}--\eqref{eq:gf_reduced-M'}.
The following example illustrates this procedure.
The scalar equation derived in the next subsection systematises the computation for arbitrary partitions and yields a uniform proof of the class-invariance of the combinatorial sequence.
\end{rem}

\begin{ex}
\label{ex:Catalan}
Consider the pair of Young diagrams $\lambda=(3,1)$ and $\mu=(2,2)$ in Example~\ref{ex:iso1}.
Let us show that the generating functions $M^\lambda$ and $M^\mu$ coincide.

The partition $\lambda$ has $r=2$ blocks, with $a_1=1$, $a_2=1$, $a'_1=1$, and $a_2'=2$.
The coupled equations for the reduced generating functions of $\lambda$ become
\begin{align*}
H_1&=z+H_1\left(H_1'+2H'_{2}\right),
&H_2&=z+H_2\left(H_1'\right),\\
H_1'&=z+H_1'\left(H_1+H_2\right), 
&H_2'&=z+H_2'\left(H_1\right).
\end{align*}
Eliminating $H_1$, $H_2$, and $H'_2$ from these equations gives
\[
(1-H'_1)\big(2(H'_1)^2-H'_1+z\big)=0.
\]
Since $1-H'_1$ is invertible as a formal power series, $H'_1$ satisfies
\begin{equation}
2(H'_1)^2-H'_1+z=0.
\label{eq:example1}
\end{equation}

Consider now the partition $\mu$ with $r=1$ block, $a_1=a'_1=2$.
The reduced generating functions of $\mu$ satisfy
\begin{align*}
H_1&=z+H_1\left(2H_1'\right), &
H_1'&=z+H_1'\left(2H_1\right).
\end{align*}
Subtracting the two equations gives $H_1=H'_1$.
Consequently, $H'_1$ satisfies the same equation~\eqref{eq:example1}.

Together with~\eqref{eq:general_M_H_1'}, equation~\eqref{eq:example1} implies that both $M^\lambda$ and $M^\mu$ satisfy $M^2-M+2z=0$.
This equation has a unique formal power series solution with zero constant term, namely
\[
M^\lambda(z)
=
M^\mu(z)
=
\frac{1-\sqrt{1-8z}}{2}
=
\sum_{k\geq0}2^{k+1}C_kz^{k+1},
\qquad
C_k:=\frac{1}{k+1}\binom{2k}{k}.
\]
The equality $C^{\mu}_k= 2^{k+1}C_k$ can also be deduced from the fact that $\mu$ is the dilation by a factor $2$ of the single cell partition $(1)$, whose combinatorial sequence is given by the Catalan numbers $C_k$.
\end{ex}

\subsection{A scalar equation}
\label{subsec:scalar-equation}

Let $\lambda\in\Par$ have diagonal sequence
\[
D^\lambda
=
(1,2,\ldots,q,q^{s_q},(q-1)^{s_{q-1}},\ldots,1^{s_1}).
\]
We associate with $\lambda$ the non-decreasing sequence of non-negative integers
\begin{equation}
\label{eq:def-c}
c_i
:=
\sum_{h=q-i+1}^q s_h,
\qquad
i\in\llbracket q\rrbracket.
\end{equation}

\begin{lem}
\label{lem:c-row-endpoints}
Let $\lambda\in\Par$ have staircase size $q$ and length $\ell$.
Then, as multisets,
\be
\label{eq:c-row-endpoints}
\{c_1,\ldots,c_q\}
\uplus
\{0,\ldots,\ell-q-1\}
=
\{\lambda_j+j-1-q:j\in\llbracket\ell\rrbracket\},
\ee
where the second multiset on the left-hand side is empty when $\ell=q$.
In particular, if $\lambda$ is strict, then
\begin{equation}
\label{eq:c-strict}
c_i=\lambda_{q-i+1}-i,
\qquad
i\in\llbracket q\rrbracket.
\end{equation}
\end{lem}

\begin{proof}
Notice first that the numbers
\[
t_j:=\lambda_j+j-1-q,
\qquad
j\in\llbracket\ell\rrbracket,
\]
are non-negative.
Indeed, if $j\leq q$, then $\lambda_j\geq q-j+1$, while if $j>q$, then $\lambda_j+j-1\geq j>q$.
Thus, the multiset identity~\eqref{eq:c-row-endpoints} is equivalent to requiring that, for all $m\geq 0$, its two sides contain the same number of elements greater than or equal to $m$, i.e.,
\be
\label{eq:elements-multisets}
\left|\{i\in\llbracket q\rrbracket:c_i\geq m\}\right|
+
\left|
\left\{
i\in\{0,\ldots,\ell-q-1\}:i\geq m
\right\}
\right|
=\left|\{j\in\llbracket\ell\rrbracket:t_j\geq m\}\right|.
\ee
For $m=0$, the identity holds because both sides equal $\ell$.
Fix now $m\geq1$.
By~\eqref{eq:def-c}, we have
\[
c_i
=
\left|
\left\{
n\geq1:
D^\lambda_{q+n}\geq q-i+1
\right\}
\right|.
\]
Since the diagonal lengths are non-increasing after the $q$-th diagonal, it follows that
\[
c_i\geq m
\quad\Longleftrightarrow\quad
D^\lambda_{q+m}\geq q-i+1.
\]
If $D^\lambda_{q+m}=d$, the last inequality holds for exactly $d$ indices $i\in\llbracket q\rrbracket$.
Therefore,
\begin{equation}
\label{eq:c-tail-count}
\left|\{i\in\llbracket q\rrbracket:c_i\geq m\}\right|
=
D^\lambda_{q+m}.
\end{equation}
Moreover,
\be
\label{eq:c-extra-count}
\left|
\left\{
i\in\{0,\ldots,\ell-q-1\}:i\geq m
\right\}
\right|
=
(\ell-q-m)_+.
\ee
Next, notice that the inequality $t_j\geq m$ is equivalent to $\lambda_j+j-1\geq q+m$.
For $1\leq j\leq q+m$, this condition is satisfied if and only if the $(q+m)$-th diagonal meets row $j$: there are $D^\lambda_{q+m}$ such indices $j$.
For $q+m<j\leq \ell$, this condition is automatically satisfied: there are $(\ell-q-m)_+$ such indices $j$.
Consequently,
\begin{equation}
\label{eq:row-endpoint-tail-count}
\left|\{j\in\llbracket\ell\rrbracket:t_j\geq m\}\right|
=
D^\lambda_{q+m}+(\ell-q-m)_+.
\end{equation}
Combining~\eqref{eq:c-tail-count}, \eqref{eq:c-extra-count} and~\eqref{eq:row-endpoint-tail-count} yields~\eqref{eq:elements-multisets} for all $m\geq 1$.
This proves~\eqref{eq:c-row-endpoints}.

Finally, if $\lambda$ is strict, then $\ell=q$ and the second multiset on the left-hand side of~\eqref{eq:c-row-endpoints} is empty.
Moreover, the sequence $(t_j)_{j=1}^q$ is non-increasing, since $t_j-t_{j+1}=\lambda_j-\lambda_{j+1}-1\geq 0$.
On the other hand, the $c_i$ are non-decreasing by definition, so that $c_i=t_{q-i+1}$.
This proves~\eqref{eq:c-strict}.
\end{proof}

We now use the coupled functional equations of Section~\ref{subsec:coupled-eqns} to derive a single algebraic equation for $M^\lambda$.

\begin{prop}
\label{prop:scalar-equation}
Let $\lambda\in\Par$ have $r$ rectangular blocks, staircase size $q$, and length $\ell$, and set $\delta:=\ell-q$.
Recalling the definition of $\bm{A}$ and $\bm{A}'$ in~\eqref{eq:A-A'}, define
\begin{equation}
\label{eq:Theta-lambda}
\Theta^\lambda(h)
:=h\prod_{i=1}^r
\frac{1-(A_{r-i+1}+A'_i-\ell)h}
{1-(A_{r-i}+A'_i-\ell)h}
=\frac{h}{1+\delta h}
\prod_{i=1}^q
\frac{1-(c_i+1-\delta)h}
{1-(c_i-\delta)h}.
\end{equation}
Then $\Theta^\lambda$ is the compositional inverse of $z/(1-M^\lambda(z))$.
More explicitly, $M^\lambda$ is the unique formal power series with zero constant term satisfying $\Theta^\lambda\left(z/(1-M^\lambda(z)\right)=z$, namely,
\begin{equation}
\label{eq:block-scalar-equation}
\prod_{i=1}^r
\left(1-M^\lambda-(A_{r-i+1}+A'_i-\ell)z\right)
=(1-M^\lambda)
\prod_{i=1}^r
\left(1-M^\lambda-(A_{r-i}+A'_i-\ell)z\right)
\end{equation}
or, equivalently,
\begin{equation}
\label{eq:general-scalar-equation}
\prod_{i=1}^q
\left(1-M^\lambda+(\delta-c_i-1)z\right)
=
\left(1-M^\lambda+\delta z\right)
\prod_{i=1}^q
\left(1-M^\lambda+(\delta-c_i)z\right).
\end{equation}
\end{prop}

\begin{proof}
We first prove the second identity in~\eqref{eq:Theta-lambda}.
Set
\[
f_h(t):=\frac{1-(t+1)h}{1-th}.
\]
Subtracting $\delta=\ell-q$ from every element of the multiset identity~\eqref{eq:c-row-endpoints} gives
\[
\{c_1-\delta,\ldots,c_q-\delta\}
\uplus
\{-\delta,\ldots,-1\}
=
\{\lambda_j+j-1-\ell:j\in\llbracket\ell\rrbracket\}.
\]
Since
\[
\prod_{t=-\delta}^{-1}f_h(t)=\frac{1}{1+\delta h},
\]
with the usual convention for empty products, we obtain
\be
\label{eq:Theta-lambda-1}
\prod_{j=1}^{\ell}f_h(\lambda_j+j-1-\ell)
=
\frac{1}{1+\delta h}
\prod_{i=1}^q
\frac{1-(c_i+1-\delta)h}{1-(c_i-\delta)h}.
\ee
On the other hand, we have $\lambda_j=A'_{r-i+1}$ for $A_{i-1}<j\leq A_i$, and hence
\[
\prod_{j=A_{i-1}+1}^{A_i}
f_h(\lambda_j+j-1-\ell)
=
\frac{1-(A_i+A'_{r-i+1}-\ell)h}
{1-(A_{i-1}+A'_{r-i+1}-\ell)h}.
\]
Multiplying over the $r$ blocks and reindexing them gives
\be
\label{eq:Theta-lambda-2}
\prod_{j=1}^{\ell}f_h(\lambda_j+j-1-\ell)
=
\prod_{i=1}^r
\frac{1-(A_{r-i+1}+A'_i-\ell)h}
{1-(A_{r-i}+A'_i-\ell)h}.
\ee
Combining~\eqref{eq:Theta-lambda-1} with~\eqref{eq:Theta-lambda-2} proves the equality of the two product formulae in~\eqref{eq:Theta-lambda}.

We now derive the inverse relation from the coupled functional equations.
Set $h:=H'_1$ and
\[
E_i:=1-\sum_{j=1}^i a'_jH'_j,
\qquad
i\in\llbracket r\rrbracket.
\]
Equations~\eqref{eq:gf_reduced-H} and~\eqref{eq:gf_reduced-H'} give
\be
\label{eq:recurrence-H'i}
H_i=\frac{z}{E_{r-i+1}},
\qquad
\frac{1}{H'_{i+1}}
=
\frac{1}{H'_i}
+
\frac{a_{r-i+1}}{E_i}.
\ee
We claim that, for every $i\in\llbracket r\rrbracket$,
\begin{align}
\label{eq:claim-H'}
H'_i
&=
h\prod_{j=1}^{i-1}
\frac{1-(A_{r-j+1}+A'_j-\ell)h}
{1-(A_{r-j}+A'_j-\ell)h}, \\
\label{eq:claim-E}
E_i
&=
\left(1-(A_{r-i+1}+A'_i-\ell)h\right)
\prod_{j=1}^{i-1}
\frac{1-(A_{r-j+1}+A'_j-\ell)h}
{1-(A_{r-j}+A'_j-\ell)h}.
\end{align}
For $i=1$, these identities follow from $A_r=\ell$, $A'_1=a'_1$, and the definitions of $h$ and $E_1$.
If they hold for some $i<r$, then
\begin{align*}
\frac{1}{H'_{i+1}}
&=
\frac{1}{h}
\prod_{j=1}^{i-1}
\frac{1-(A_{r-j}+A'_j-\ell)h}
{1-(A_{r-j+1}+A'_j-\ell)h}
\left(
1+
\frac{a_{r-i+1}h}
{1-(A_{r-i+1}+A'_i-\ell)h}
\right)
\\
&=
\frac{1}{h}
\prod_{j=1}^{i}
\frac{1-(A_{r-j}+A'_j-\ell)h}
{1-(A_{r-j+1}+A'_j-\ell)h}.
\end{align*}
This proves the first identity with $i$ replaced by $i+1$.
Moreover,
\begin{align*}
E_{i+1}
&=
E_i-a'_{i+1}H'_{i+1}
\\
&=
\left(
1-(A_{r-i}+A'_i-\ell)h-a'_{i+1}h
\right)
\prod_{j=1}^{i}
\frac{1-(A_{r-j+1}+A'_j-\ell)h}
{1-(A_{r-j}+A'_j-\ell)h}
\\
&=
\left(1-(A_{r-i}+A'_{i+1}-\ell)h\right)
\prod_{j=1}^{i}
\frac{1-(A_{r-j+1}+A'_j-\ell)h}
{1-(A_{r-j}+A'_j-\ell)h}.
\end{align*}
This proves~\eqref{eq:claim-H'}--\eqref{eq:claim-E} by induction.

Summing the recurrence for the $H'_i$ in~\eqref{eq:recurrence-H'i} gives
\[
\sum_{i=1}^r\frac{a_{r-i+1}}{E_i}
=
\frac{1}{H'_r}-\frac{1}{h}+\frac{a_1}{E_r}.
\]
Since $A_1=a_1$, $A'_r=\ell$, and $A_0=0$, identities~\eqref{eq:claim-H'}--\eqref{eq:claim-E} yield
\be
\sum_{i=1}^r\frac{a_{r-i+1}}{E_i}
=
\frac{1}{h}
\prod_{i=1}^r
\frac{1-(A_{r-i}+A'_i-\ell)h}
{1-(A_{r-i+1}+A'_i-\ell)h}
-\frac{1}{h}
=
\frac{1}{\Theta^\lambda(h)}-\frac{1}{h}.
\ee
Therefore, by~\eqref{eq:gf_reduced-M} and~\eqref{eq:recurrence-H'i},
\[
M^\lambda
=\sum_{i=1}^r a_iH_i
=z\sum_{i=1}^r \frac{a_{r-i+1}}{E_i}
=z\left(\frac{1}{\Theta^\lambda(h)}-\frac{1}{h}\right).
\]
Combining this with~\eqref{eq:general_M_H_1'} yields $\Theta^\lambda(h)=z$, with $h=z/(1-M^\lambda)$, and proves that $\Theta^\lambda$ is the compositional inverse of $z/(1-M^\lambda)$.

Since $\Theta^\lambda(0)=0$ and its derivative at $0$ is $1$, the formal inverse function theorem uniquely determines $h$ from $\Theta^\lambda(h)=z$.
Identity~\eqref{eq:general_M_H_1'} then uniquely determines $M^\lambda$.
Finally, substituting $h=z/(1-M^\lambda)$ into the first and second expressions in~\eqref{eq:Theta-lambda}, and clearing the denominators, gives~\eqref{eq:block-scalar-equation} and~\eqref{eq:general-scalar-equation}, respectively.
\end{proof}

\subsection{Class-invariance and injectivity of the combinatorial sequence}
\label{subsec:injectivity}

We now use the scalar equation to prove that $\mathcal{R}_{\diag}=\mathcal{R}_{\tree}$.
In view of Theorem~\ref{thm:R_PC=R_DS}, the inclusion $\mathcal{R}_{\diag}\subseteq\mathcal{R}_{\tree}$ provides an alternative proof of Theorem~\ref{thm:partial1}, independent of the bijection in Section~\ref{sec:bijection}.
For the reverse inclusion, we prove injectivity of the combinatorial sequence on strict partitions and then pass to the unique strict representatives of the diagonal sequence classes.

\begin{coro}[$\mathcal{R}_{\diag}\subseteq\mathcal{R}_{\tree}$]
\label{coro:class-invariance}
Let $\lambda,\mu\in\Par$ have the same diagonal sequence.
Then $C_k^\lambda=C_k^\mu$ for all $k\geq1$.
\end{coro}

\begin{proof}
The common diagonal sequence determines $q$ and $c_1,\ldots,c_q$.
By Proposition~\ref{prop:scalar-equation}, for each $\nu\in\{\lambda,\mu\}$, the series
\[
M^\nu(z)-(\ell(\nu)-q)z
\]
is the unique formal power series $M$ with zero constant term satisfying
\[
\prod_{i=1}^q
\left(1-M-(c_i+1)z\right)
=
(1-M)
\prod_{i=1}^q
\left(1-M-c_iz\right).
\]
It is therefore independent of $\nu$.
For every $k\geq1$, its coefficient of $z^{k+1}$ is $C_k^\nu$, proving the claim.
\end{proof}

We now prove that the positive-index part of the combinatorial sequence determines a strict partition uniquely.

\begin{thm}
\label{thm:partial2}
Let $\lambda,\mu\in\Strict$.
If $C_k^\lambda=C_k^\mu$ for every $k\geq1$, then $\lambda=\mu$.
\end{thm}

\begin{proof}
The assumption gives
\be
\label{eq:M-difference}
M^\lambda(z)-M^\mu(z)=dz,
\qquad
d:=\ell(\lambda)-\ell(\mu).
\ee
Set
\[
h^{\lambda}(z):=\frac{z}{1-M^\lambda(z)},
\qquad
h^{\mu}(z):=\frac{z}{1-M^\mu(z)}.
\]
Then
\[
h^{\mu}(z)=\frac{h^{\lambda}(z)}{1+dh^{\lambda}(z)}.
\]
By Proposition~\ref{prop:scalar-equation},
\[
\Theta^\lambda\bigl(h^{\lambda}(z)\bigr)
=
\Theta^\mu\bigl(h^{\mu}(z)\bigr)
=
z.
\]
Since $h^{\lambda}(z)=z+O(z^2)$ has a compositional inverse, it follows that
\begin{equation}
\label{eq:Theta-lambda-mu}
\Theta^\lambda(h)
=
\Theta^\mu\left(\frac{h}{1+dh}\right).
\end{equation}
This identity holds first as an identity of formal power series at the origin and hence, since both sides are rational, as an identity of rational functions.

We now show that $d=0$.
Suppose, by contradiction, that $d>0$.
Since $\lambda$ is strict, formula~\eqref{eq:Theta-lambda} has $\delta=0$ and shows that $\Theta^\lambda$ has no negative poles.
The same expression shows that $\Theta^\mu$ has a pole at infinity.
Therefore, the right-hand side of~\eqref{eq:Theta-lambda-mu} has a pole at $h=-1/d$, whereas the left-hand side does not, a contradiction.
Thus $d\leq0$.
Interchanging $\lambda$ and $\mu$ gives $d\geq0$, and hence $d=0$.

Thus $\lambda$ and $\mu$ have the same length $q:=\ell(\lambda)=\ell(\mu)$.
By~\eqref{eq:M-difference}, we have $M^\lambda=M^\mu$ and hence $h^{\lambda}=h^{\mu}$.
Setting $d=0$ in~\eqref{eq:Theta-lambda-mu} gives $\Theta^\lambda=\Theta^\mu$ as rational functions.
It remains to recover the parameters $c_1,\ldots,c_q$ from this rational function.
For $i\geq0$, let $m_i$ be the multiplicity of $i$ among $c_1,\ldots,c_q$.
Formula~\eqref{eq:Theta-lambda} then gives
\[
\Theta^\lambda(h)
=
h\prod_{i\geq0}
\left(
\frac{1-(i+1)h}{1-ih}
\right)^{m_i},
\]
where the product is finite.
The order of the pole of $\Theta^\lambda$ at infinity is $m_0+1$, so the rational function determines $m_0$.
For $i\geq1$, let $\eta_i$ be the order of $1/i$ as a pole of $\Theta^\lambda$, with a negative value when $1/i$ is a zero.
The preceding factorisation gives
\[
\eta_i=m_i-m_{i-1}.
\]
Thus $m_i=m_{i-1}+\eta_i$, so the rational function recursively determines every $m_i$ and hence the non-decreasing sequence $c_1,\ldots,c_q$.
Therefore, $\lambda$ and $\mu$ have the same parameters $c_1,\ldots,c_q$.
Finally,~\eqref{eq:c-strict} gives
\[
\lambda_i
=
c_{q-i+1}+q-i+1
=
\mu_i,
\qquad
i\in\llbracket q\rrbracket,
\]
hence $\lambda=\mu$.
\end{proof}

\begin{coro}[$\mathcal{R}_{\tree}\subseteq\mathcal{R}_{\diag}$]
\label{coro:partial2}
If $\lambda,\mu\in\Par$ satisfy $C_k^\lambda=C_k^\mu$ for every $k\geq1$, then $\lambda$ and $\mu$ have the same diagonal sequence.
\end{coro}

\begin{proof}
Let $\lambda^{\strict}$ and $\mu^{\strict}$ be the unique strict representatives of the diagonal sequence classes of $\lambda$ and $\mu$, respectively.
By Corollary~\ref{coro:class-invariance},
\[
C_k^{\lambda^{\strict}}
=
C_k^\lambda
=
C_k^\mu
=
C_k^{\mu^{\strict}},
\qquad
k\geq1.
\]
Theorem~\ref{thm:partial2} therefore gives $\lambda^{\strict}=\mu^{\strict}$.
Thus $\lambda$ and $\mu$ have the same diagonal sequence.
\end{proof}

Corollaries~\ref{coro:class-invariance} and~\ref{coro:partial2}, together with Theorem~\ref{thm:R_PC=R_DS}, complete the proof of Theorem~\ref{thm:eqrels}.

\subsection{Algebraicity of the limit distribution}
\label{subsec:algebraicity}

The scalar equation in Proposition~\ref{prop:scalar-equation} implies that the limiting distribution $F^\lambda$ is algebraic in the sense of Rao and Edelman~\cite{Edelman08}.
More precisely, its Cauchy transform
\begin{equation}
\label{eq:Cauchy}
G^\lambda(w)
:=
\int_{[0,\infty)}
\frac{1}{w-x}\,F^\lambda(\de x),
\qquad
w\in\C\setminus\supp(F^\lambda),
\end{equation}
satisfies an explicit polynomial equation.

In terms of the quantities introduced in~\eqref{eq:A-A'}, the staircase size can be written as
\begin{equation}
\label{eq:q-multiplicities}
q
=
\min_{0\leq i\leq r}
\bigl(A_i+A'_{r-i}\bigr).
\end{equation}
Indeed, $q$ is the minimum of $\ell$ and the indices $\lambda_j+j-1$ of the last diagonals meeting the rows of $\lambda$.
Within the $(i+1)$-th block of equal parts  ($0\leq i\leq r-1$), these indices increase with $j$, so the minimum within the block occurs in the first row $A_i+1$ and equals $A_i+A'_{r-i}$.
The remaining term $A_r+A'_0=\ell$ gives~\eqref{eq:q-multiplicities}.

Define
\begin{equation}
\label{eq:corner-polynomials}
\Phi^\lambda(z)
:=
\prod_{i=1}^r
\left(
z-\bigl(A_i+A'_{r-i+1}-q\bigr)
\right),
\qquad
\Psi^\lambda(z)
:=
\frac{1}{z}
\prod_{i=0}^r
\left(
z-\bigl(A_i+A'_{r-i}-q\bigr)
\right).
\end{equation}
By~\eqref{eq:q-multiplicities}, at least one of the factors in the product defining $\Psi^\lambda$ is $z$.
Thus, $\Psi^\lambda$ is a monic polynomial of degree $r$, as is $\Phi^\lambda$.

\begin{thm}
\label{thm:algebraicity}
Fix $\lambda\in\Par$.
For every $w\in\C\setminus\supp(F^\lambda)$, we have $P^\lambda\bigl(w,G^\lambda(w)\bigr)=0$, where
\begin{equation}
\label{eq:Cauchy-polynomial}
P^\lambda(w,y)
:=
\Phi^\lambda\bigl(qw(1-y)\bigr)
-
(1-y)\Psi^\lambda\bigl(qw(1-y)\bigr)
\end{equation}
is a polynomial of degree $r$ in $w$ and $r+1$ in $y$.
In particular, $G^\lambda$ is algebraic.
\end{thm}

\begin{proof}
By Theorem~\ref{thm:main_S}, the probability measure $F^\lambda$ is compactly supported.
Consequently, for $|w|$ sufficiently large,
\begin{equation}
\label{eq:G-M}
G^\lambda(w)
=
\frac{1}{w}
+
\sum_{k\geq1}
\frac{C_k^\lambda}{q^{k+1}w^{k+1}}
=
M^\lambda\left(\frac{1}{qw}\right)
-
\frac{\delta}{qw}.
\end{equation}
where $\delta:=\ell-q$.
Substituting $z=(qw)^{-1}$ and $M^\lambda(z)=G^\lambda(w)+\delta/(qw)$ into~\eqref{eq:block-scalar-equation}, setting $x:=qw\bigl(1-G^\lambda(w)\bigr)$, and reindexing the factors on the left-hand side gives
\[
\Phi^\lambda(x)
=
\frac{x-\delta}{qw}
\prod_{i=1}^r
\left(x-\bigl(A_{r-i}+A'_i-q\bigr)\right).
\]
Since $\delta=A_r+A'_0-q$, we have
\[
(x-\delta)
\prod_{i=1}^r
\left(x-\bigl(A_{r-i}+A'_i-q\bigr)\right)
=
\prod_{i=0}^r
\left(x-\bigl(A_i+A'_{r-i}-q\bigr)\right)
=
x\Psi^\lambda(x).
\]
Consequently,
\[
\Phi^\lambda(x)
=
\frac{x}{qw}\Psi^\lambda(x)
=
\bigl(1-G^\lambda(w)\bigr)\Psi^\lambda(x),
\]
which proves $P^\lambda\bigl(w,G^\lambda(w)\bigr)=0$ for $|w|$ sufficiently large.

The function $w\mapsto P^\lambda\bigl(w,G^\lambda(w)\bigr)$ is analytic on $\C\setminus\supp(F^\lambda)$.
Since $\supp(F^\lambda)$ is a compact subset of $[0,\infty)$, this domain is connected.
The identity theorem therefore extends the polynomial equation to every $w\in\C\setminus\supp(F^\lambda)$.

Finally, $\Phi^\lambda$ and $\Psi^\lambda$ are monic of degree $r$.
It follows from~\eqref{eq:Cauchy-polynomial} that
\[
\bigl[w^r\bigr]P^\lambda(w,y)
=
q^r y(1-y)^r,
\qquad
\bigl[y^{r+1}\bigr]P^\lambda(w,y)
=
(-1)^r q^r w^r,
\]
which proves the assertion concerning the degrees.
\end{proof}

\begin{rem}
Although $G^\lambda$ depends only on the diagonal sequence of $\lambda$, the polynomial $P^\lambda$ in~\eqref{eq:Cauchy-polynomial} may depend on the chosen representative.
Indeed, the rational function $\Phi^\lambda/\Psi^\lambda$ is class-invariant, but its numerator and denominator may have common factors.
After cancelling these common factors, one obtains a class-invariant equation, possibly of lower degree.
Thus, $P^\lambda$ need not be the minimal polynomial of $G^\lambda$.
This representative dependence is also reflected in the fact that the number $r$ of rectangular blocks, and hence the bidegree of $P^\lambda$, may vary within the same class.

For example, the partitions $\lambda=(3,1)$ and $\mu=(2,2)$ satisfy $D^\lambda=D^\mu=(1,2,1)$, but have respectively two and one rectangular blocks.
We have
\[
P^\lambda(w,y)=(2w(1-y)-1)(2wy(1-y)-2), \qquad
P^\mu(w,y)=2wy(1-y)-2.
\]
\end{rem}

\section{The parity-refined enumeration formula}
\label{sec:proof_enumeration}

In this section, we derive two complementary enumeration formulae for $\lambda$-plane trees.
The scalar equation of Proposition~\ref{prop:scalar-equation} first yields a compact coefficient formula for $C_k^\lambda$ itself.
We then refine this formula by regarding $C_k^\lambda$ as a polynomial in the multiplicities of $\lambda$ and $\lambda'$.
The coefficients of this polynomial enumerate $r$-plane trees with prescribed label and parity profiles, and their explicit evaluation proves Theorem~\ref{thm:summationFormula}.

Across this section we fix $\lambda\in\Par$, which we also denote by $\lambda(\bm{a},\bm{a}')$, where $\bm a=(a_1,\ldots,a_r)$ and $\bm a'=(a'_1,\ldots,a'_r)$ are the multiplicity vectors of $\lambda$ and $\lambda'$, respectively.
We let $\ell:=\ell(\lambda)$, $\ell':=\ell(\lambda')$ and $\delta:=\ell(\lambda)-q(\lambda)$.
Finally, we retain the notation $A_i,A'_i$ from~\eqref{eq:A-A'} and $c_i$ from~\eqref{eq:def-c}.

\subsection{A coefficient formula}
\label{subsec:direct-enumeration}

To obtain a coefficient formula for $C_k^\lambda$, we use the Lagrange--B\"urmann formula~\cite[Corollary 5.4.3]{Stanley99}.
This states that, for any formal power series $\phi(z)$, $h(z)$ and $\Omega(z)$ such that $h(z) = z \Omega(h(z))$,
\begin{equation}\label{eq:lag-bur}
[z^{k+1}] \phi(h(z)) = \frac{1}{k+1} [h^{k}] \phi'(h) \Omega(h)^{k+1}, \qquad k\geq 0.
\end{equation}

\begin{thm}
\label{thm:direct-enumeration}
With $\Theta^\lambda$ defined as in~\eqref{eq:Theta-lambda}, set
\be
\label{eq:Omega-lambda}
\Omega^{\lambda}(h)
:= \frac{h}{\Theta^\lambda(h)}
= \prod_{i=1}^r
\frac{1-(A_{r-i}+A'_{i}-\ell)h}
{1-(A_{r-i+1}+A'_i-\ell)h}
= (1+\delta h) \prod_{i=1}^q \frac{1-(c_i-\delta)h}{1-(c_i+1-\delta)h}.
\ee
Then,
\begin{equation}
\label{eq:direct-enumeration}
C_k^\lambda
=
\frac{1}{k}[h^{k+1}]
\Omega^{\lambda}(h)^k,
\qquad k\geq 1.
\end{equation}
\end{thm}

\begin{proof}
Let $M^{\lambda}$ be the generating function of the sequence $C_k^\lambda$, as in~\eqref{eq:M-lambda}, and set
\[
h(z):=\frac{z}{1-M^\lambda(z)}.
\]
By Proposition~\ref{prop:scalar-equation}, we have $\Theta^\lambda(h(z))=z$, or equivalently
\[
h(z)=z\Omega^\lambda(h(z)).
\]
Notice that $\Omega^{\lambda}(0)=1\neq 0$ and define $\phi:=1-1/\Omega^{\lambda}$.
Then, we have
\[
M^\lambda(z)
=
1-\frac{z}{h(z)}
=
1-\frac{1}{\Omega^\lambda(h(z))}
= \phi(h(z)).
\]
The Lagrange--B\"urmann formula~\eqref{eq:lag-bur} then gives
\[
C_k^\lambda
= [z^{k+1}]\phi(h(z))
=\frac{1}{k+1}[h^k]
\frac{(\Omega^\lambda)'(h)}{\Omega^\lambda(h)^2}
\Omega^\lambda(h)^{k+1}
=\frac{1}{k+1}[h^k]
(\Omega^\lambda)'(h)
\Omega^\lambda(h)^{k-1}.
\]
Notice now that $k(\Omega^\lambda)'(h)\Omega^\lambda(h)^{k-1} = (\Omega^\lambda(h)^k)'$, so that
\[
C_k^\lambda
=\frac{1}{k}[h^k]
\frac{(\Omega^\lambda(h)^k)'}{k+1}
=\frac{1}{k}[h^{k+1}]\Omega^\lambda(h)^k.
\qedhere
\]
\end{proof}

\begin{coro}
\label{cor:semiexplicit-formula_diag}
We have
\begin{equation}
\label{eq:direct-diagonal-enumeration}
C_k^\lambda
=
\frac{1}{k}[h^{k+1}]
\prod_{i=1}^q
\left(
\frac{1-c_i h}{1-(c_i+1)h}
\right)^k, \qquad k\geq 1.
\end{equation}
\end{coro}
\begin{proof}
Let $\lambda^{\strict}$ be the unique strict representative of the diagonal-sequence class of $\lambda$; see Proposition~\ref{prop:diagonal-sequence}.
By Theorem~\ref{thm:eqrels}, we have $C_k^\lambda=C_k^{\lambda^{\strict}}$ for every $k\geq1$.
The partition $\lambda^{\strict}$ has $\delta=\ell-q=0$ and the same parameters $c_1,\ldots,c_q$ as $\lambda$.
The claim then follows from Theorem~\ref{thm:direct-enumeration}.
\end{proof}
\begin{rem}
    The combinatorial Theorem~\ref{thm:eqrels} asserts that  $\mathcal{R}_{\tree}=\mathcal{R}_{\diag}$. As a consequence, the sequence $(C_k^{\lambda})_{k\in\N}$ enumerating $\lambda$-plane trees is completely determined by the (finite) diagonal sequence $D^{\lambda}$.
For $k=1$, 
\begin{equation}
C^{\lambda}_1=|\lambda|=  \sum_{k\geq 1}  D^\lambda_k.   
\end{equation}
For $k=2$, by a result of Neubauer and Vargas~\cite[Proposition~4]{Neubauer25}, 
\begin{equation}
 C^{\lambda}_2=\sum_{i\geq 1} \lambda_i^2 + \sum_{j\geq 1} {\lambda'_j}^2
= 2 \sum_{k\geq 1} k D^\lambda_k.   
\end{equation}
Corollary~\ref{cor:semiexplicit-formula_diag} provides an explicit formula (in terms of coefficient extractions) of this type for $C^{\lambda}_{k}$, for all $k\geq1$.
\end{rem}

\subsection{Block projection}
\label{subsec:block-projection}

Define the block maps
\begin{align*}
f_\lambda\colon\llbracket\ell\rrbracket&\longrightarrow\llbracket r\rrbracket,
& f_\lambda(i)=m
\quad&\Longleftrightarrow\quad
A_{m-1}<i\leq A_m, \\
f_{\lambda'}\colon\llbracket\ell'\rrbracket&\longrightarrow\llbracket r\rrbracket,
& f_{\lambda'}(j)=n
\quad&\Longleftrightarrow\quad
A'_{n-1}<j\leq A'_n.
\end{align*}
Thus, $f_\lambda$ and $f_{\lambda'}$ record the rectangular blocks containing the corresponding rows and columns of $\lambda$, respectively.

\begin{lem}
\label{lem:block-map}
For all $i\in \llbracket \ell \rrbracket$ and $j\in \llbracket \ell' \rrbracket$, we have
\[
(i,j)\in \lambda \qquad\Longleftrightarrow \qquad
f_{\lambda}(i)+f_{\lambda'}(j)\leq r+1.
\]
\end{lem}
\begin{proof}
Set $m:=f_{\lambda}(i)$ and $n:=f_{\lambda'}(j)$.
By~\eqref{eq:b_i} we have $\lambda_i=A'_{r-m+1}$.

Suppose $(i,j)\in \lambda$, i.e., $j\leq \lambda_i=A'_{r-m+1}$.
Applying the non-decreasing function $f_{\lambda'}$ to this inequality, we obtain $n\leq r-m+1$.

Conversely, suppose $n\leq r-m+1$.
Then,
\[
j\leq \max\{h\in \llbracket \ell' \rrbracket \colon f_{\lambda'}(h)\leq r-m+1\}
=A'_{r-m+1}
=\lambda_i,
\]
so that $(i,j)\in \lambda$.
\end{proof}

\begin{prop}
\label{prop:block-projection}
Let $(T,c)$ be a $\lambda$-plane tree.
Define a labelling $d\colon V(T)\to\llbracket r\rrbracket$ by
\[
d(v)
:=
\begin{cases}
f_\lambda(c(v)),&v\text{ even},\\
f_{\lambda'}(c(v)),&v\text{ odd}.
\end{cases}
\]
Then, after forgetting the orientations of the edges, $(T,d)$ is an $r$-plane tree.
Moreover, the projection 
\[
P^\lambda\colon \{\lambda\text{-plane trees}\} \to \{r\text{-plane trees}\}, \qquad
P^\lambda(T,c) := (T,d),
\]
is surjective, and the preimage of any $r$-plane tree $(T,d)$ has cardinality
\[
\bm a^{\bm e}{(\bm a')}^{\bm o}:= \prod_{i=1}^r a_i^{e_i} (a'_i)^{o_i},
\]
where $e_i$ (respectively, $o_i$) counts the number of even (respectively, odd) vertices labelled $i$ in $(T,d)$.
\end{prop}

\begin{proof}
By the definition of $\lambda$-plane trees, for every directed edge $(u,v)$ of $T$ we have $(c(u),c(v))\in \lambda$.
Lemma~\ref{lem:block-map} then implies that $d(u)+d(v)\leq r+1$.
Thus, after forgetting the orientations of the edges, $(T,d)$ is an $r$-plane tree.

Conversely, let $(T,d)$ be an $r$-plane tree.
Every even vertex labelled $m$ can be lifted independently to any of the $a_m$ row labels in the $m$-th block of $\lambda$, and every odd vertex labelled $n$ can be lifted independently to any of the $a'_n$ column labels in the $n$-th block.
Lemma~\ref{lem:block-map} shows that every such choice produces a $\lambda$-plane tree.
Hence the block projection is surjective, and a tree with parity-refined label counts $(\bm e,\bm o)$ has exactly the claimed number of preimages.
\end{proof}

\subsection{Weighted generating polynomial}
\label{subsec:weighted-polynomial}

For formal variables $\bm x=(x_1,\ldots,x_r)$ and $\bm y=(y_1,\ldots,y_r)$, define the weighted generating polynomial
\begin{equation}
\label{eq:weighted-r-plane-polynomial}
S_k(\bm x,\bm y)
:=
\sum_{\substack{\bm e,\bm o\in\Z_{\geq0}^r\colon\\|\bm e|+|\bm o|=k+1}}
s(\bm e,\bm o)\bm x^{\bm e}\bm y^{\bm o},
\end{equation}
where $s(\bm{e},\bm{o})$ is the number of $r$-plane trees with $e_i$ even vertices labelled $i$ and $o_i$ odd vertices labelled $i$, for all $i\in \llbracket r\rrbracket$.
Notice that $S_k(\bm x,\bm y)$ also depends on $r$ through the length of its two arguments.
Then, Proposition~\ref{prop:block-projection} implies that
\be
\label{eq:summationFormula-2}
C_k^{\lambda(\bm{a},\bm{a}')} = S_k(\bm{a},\bm{a}'),
\ee
thus proving~\eqref{eq:summationFormula}.

To conclude the proof of Theorem~\ref{thm:summationFormula} it remains to establish~\eqref{eq:s_e_o}.
To do this, we first deduce from Theorem~\ref{thm:direct-enumeration} a coefficient formula for $S_k(\bm x,\bm y)$.

Leaving the dependence on $\bm{x}$ and $\bm{y}$ implicit, set
\[
U_i(h)
:=
1+
\left(
\sum_{j=i}^r x_j
-
\sum_{j=1}^{r-i+1}y_j
\right)h,
\qquad
V_i(h)
:=
1+
\left(
\sum_{j=i+1}^r x_j
-
\sum_{j=1}^{r-i+1}y_j
\right)h
\]
for $i\in\llbracket r\rrbracket$.
As usual, a sum over an empty index set is understood to be zero. More explicitly,
\begin{align*}
U_1(h)&=1+\left(x_1+\cdots+x_r\right)h-\left(y_1+\cdots+y_r\right)h \\     V_1(h)&=1+\left(x_2+\cdots+x_r\right)h-\left(y_1+\cdots+y_r\right)h\\
U_2(h)&=1+\left(x_2+\cdots+x_r\right)h-\left(y_1+\cdots+y_{r-1}\right)h \\    V_2(h)&=1+\left(x_3+\cdots+x_r\right)h-\left(y_1+\cdots+y_{r-1}\right)h\\
&\vdots\\
U_r(h)&=1+x_rh-y_1h \\     
V_r(h)&=1-y_1h.
\end{align*}
Note that $U_i,V_i$ satisfy
\begin{equation}
\label{eq:UV-relations}
U_i(h)=V_i(h)+x_i h,
\qquad
V_i(h)=U_{i+1}(h)-y_{r-i+1} h
\end{equation}
for all $i\in\llbracket r\rrbracket$, with the convention $U_{r+1}:=1$.
\begin{prop}
\label{prop:weighted-r-plane}
For every $r\geq1$ and $k\geq1$,
\begin{equation}
\label{eq:weighted-r-plane-coefficient}
S_k(\bm x,\bm y)
=
\frac{1}{k}[h^{k+1}]
\prod_{i=1}^r
\left(\frac{U_i(h)}{V_i(h)}\right)^k.
\end{equation}
\end{prop}

\begin{proof}
Using~\eqref{eq:summationFormula-2} and Theorem~\ref{thm:direct-enumeration}, we have
\[
S_k(\bm{a},\bm{a}')
= \frac{1}{k} [h^{k+1}] \prod_{i=1}^r
\left(\frac{1-(A_{r-i}+A'_{i}-\ell)h}
{1-(A_{r-i+1}+A'_i-\ell)h}\right)^k
= \frac{1}{k} [h^{k+1}] \prod_{i=1}^r
\left(\frac{1+(\ell-A_{i-1}-A'_{r-i+1})h}
{1+(\ell-A_{i}-A'_{r-i+1})h}\right)^k
\]
Since $\ell=A_r$,
\[
\ell-A_{i-1}-A'_{r-i+1} = \sum_{j=i}^r a_j - \sum_{j=1}^{r-i+1} a'_j, \qquad
\ell-A_{i}-A'_{r-i+1} = \sum_{j=i+1}^r a_j - \sum_{j=1}^{r-i+1} a'_j.
\]
Therefore, the definitions of $U_i$ and $V_i$ give
\[
S_k(\bm a,\bm a')
=
\frac{1}{k}[h^{k+1}]
\prod_{i=1}^r
\left(\frac{U_i(h)}{V_i(h)}\right)^k
\bigg|_{\bm x=\bm a,\,\bm y=\bm a'}.
\]
Thus,~\eqref{eq:weighted-r-plane-coefficient} holds whenever all the variables $x_i,y_i$ are positive integers.
Both sides of~\eqref{eq:weighted-r-plane-coefficient} are polynomials in $\bm x,\bm y$.
Since they agree on $\N^{2r}$, they agree identically.
\end{proof}

In the next section we use the preceding proposition to extract the coefficients of $S_k$, i.e., the $s(\bm e,\bm o)$.

\subsection{Extraction of the refined coefficients}
\label{subsec:parity-coefficient-extraction}

The relations~\eqref{eq:UV-relations} suggest that it is natural to extract the variables in the order
\[
x_1,y_r,x_2,y_{r-1},\ldots,x_r,y_1.
\]
The reason for this order is that, once the preceding variables have been extracted, $x_i$ occurs only in $U_i$ among the remaining factors.
After $x_i$ has also been extracted, $y_{r-i+1}$ occurs only in $V_i$. 

We shall repeatedly use the elementary identities
\begin{align}
[x^e](w+xh)^N=
\binom{N}{e}h^ew^{N-e},
\label{eq:binomial-extraction}
\qquad 
[y^o](w-yh)^{-m}
=
\binom{m+o-1}{o}h^ow^{-m-o},
\end{align}
where $w$ is independent of the variable being extracted.
The first identity follows from the binomial theorem, while the second identity follows by writing
\[
(w-yh)^{-m}
=
w^{-m}\left(1-\frac{yh}{w}\right)^{-m}
=
\sum_{o\geq0}
\binom{m+o-1}{o}y^oh^ow^{-m-o}.
\]

We set up an induction procedure.
Fix $\bm e,\bm o\in\Z_{\geq0}^r$ such that $|\bm e|+|\bm o|=k+1$, and set
\[
\alpha_0:=0,
\qquad
\alpha_i
:=
\sum_{j=1}^i\bigl(e_j+o_{r-j+1}\bigr),
\qquad
i\in\llbracket r\rrbracket.
\]
Suppose by induction that, for some $i\in\llbracket r\rrbracket$, extracting (the appropriate powers of) the variables $x_1,y_r,\ldots,x_{i-1},y_{r-i+2}$ yields
\be
\label{eq:coefficient-extraction-induction}
\left[ \prod_{j=1}^{i-1}x_j^{e_j} y_{r-j+1}^{o_{r-j+1}}\right]
\prod_{i=1}^r
\left(\frac{U_i(h)}{V_i(h)}\right)^k
= h^{\alpha_{i-1}}
\left(\prod_{j=1}^{i-1}
\binom{k-\alpha_{j-1}}{e_j}
\binom{\alpha_j-1}{o_{r-j+1}}\right)
\frac{U_i(h)^{k-\alpha_{i-1}}}{V_i(h)^{k}}
\prod_{j=i+1}^r \frac{U_j(h)^k}{V_j(h)^{k}}.
\ee
The base case $i=1$, corresponding to no extraction at all, is true since $\alpha_0=0$ and empty products equal $1$.

We now extract $x_i$ and $y_{r-i+1}$.
In doing so we can ignore $U_j$ and $V_j$ for any $j>i$, which do not depend on these two variables by definition.
Start from $x_i$.
Since $U_i=V_i+x_ih$ and $V_i$ is independent of $x_i$,~\eqref{eq:binomial-extraction} gives
\begin{align*}
[x_i^{e_i}]
\frac{U_i(h)^{k-\alpha_{i-1}}}{V_i(h)^{k}}
=
\binom{k-\alpha_{i-1}}{e_i}
\frac{h^{e_i}
V_i(h)^{k-\alpha_{i-1}-e_i}}{V_i(h)^{k}}
=
\binom{k-\alpha_{i-1}}{e_i}
h^{e_i}
V_i(h)^{-\alpha_{i-1}-e_i}.
\end{align*}
We next extract $y_{r-i+1}$.
The identity $V_i=U_{i+1}-y_{r-i+1}h$ and~\eqref{eq:binomial-extraction} yield
\begin{align*}
&[y_{r-i+1}^{o_{r-i+1}}]
V_i(h)^{-\alpha_{i-1}-e_i}
=
\binom{\alpha_{i-1}+e_i+o_{r-i+1}-1}
{o_{r-i+1}}
h^{o_{r-i+1}}
U_{i+1}(h)^{-\alpha_{i-1}-e_i-o_{r-i+1}}.
\end{align*}
Using $\alpha_{i-1}+e_i+o_{r-i+1}=\alpha_i$, we see that, after $x_i$ and $y_{r-i+1}$ have been extracted, the remaining expression is exactly~\eqref{eq:coefficient-extraction-induction} with $i$ replaced by $i+1$.
By induction, \eqref{eq:coefficient-extraction-induction} is true for each $i\in\llbracket r\rrbracket$.
After extracting the very last pair $(x_r,y_1)$, we finally obtain
\[
[ \bm{x}^{\bm{e}} \bm{y}^{\bm{o}}]
\prod_{i=1}^r
\left(\frac{U_i(h)}{V_i(h)}\right)^k
= h^{\alpha_{r}}
\prod_{j=1}^{r}
\binom{k-\alpha_{j-1}}{e_j}
\binom{\alpha_j-1}{o_{r-j+1}}.
\]
Since $\alpha_{r}=k+1$, \eqref{eq:weighted-r-plane-polynomial} and~\eqref{eq:weighted-r-plane-coefficient} give
\begin{equation}
\label{eq:s-e-o-compact}
s(\bm e,\bm o)
= [ \bm{x}^{\bm{e}} \bm{y}^{\bm{o}}] S_k(\bm{x},\bm{y})
=
\frac{1}{k}
\prod_{j=1}^r
\binom{k-\alpha_{j-1}}{e_j}
\binom{\alpha_j-1}{o_{r-j+1}}.
\end{equation}

Notice that, strictly speaking, the extraction above is valid when $\alpha_{j-1}\leq k$ and $\alpha_j\geq 1$ for all $j\in\llbracket r\rrbracket$.
If $\alpha_{i-1}= k+1$ for some $i\in\llbracket r\rrbracket$, then $\alpha_j= k+1$ and $e_j=o_{r-j+1}=0$ for all $j\geq i$, so no further extractions are needed after the first $i-1$ steps.
On the other hand, by convention, $\binom{-1}{0}=1$ and $\binom{k}{0}=1$; thus, \eqref{eq:s-e-o-compact} remains valid in this case.
Similarly, the formula remains valid if $\alpha_j=0$ for some $j\in\llbracket r\rrbracket$.

With the notation in~\eqref{eq:enumeration-notation}, we have $\alpha_i=e_{\leq i} +o_{\geq r-i+1}$.
Thus, the condition $|\bm e|+|\bm o|=k+1$ gives
\[
k-\alpha_{j-1}
=
e_{\geq j}+o_{\leq r-j+1}-1,
\qquad
\alpha_{r-j+1}-1
=
o_{\geq j}+e_{\leq r-j+1}-1.
\]
Consequently,~\eqref{eq:s-e-o-compact} is equivalent to~\eqref{eq:s_e_o}.
This completes the proof of Theorem~\ref{thm:summationFormula}.

\section{Explicit limiting laws for special shapes}
\label{sec:special}

We now consider a few special cases, some known and some new, for which the enumeration of $\lambda$-plane trees simplifies, the limiting distribution $F^{\lambda}$ can be described in terms of simpler measures, or both.

We denote the \textbf{Bernoulli distribution} with parameter $p\in[0,1]$ by
\begin{equation}
\label{eq:Bernoulli}
\mathrm{Ber}(p) := (1-p)\delta_0 + p\delta_1,
\end{equation}
where $\delta_x$ is the Dirac measure at $x$, and the \textbf{Beta distribution} with parameters $a,b>0$ by
\begin{equation}
\label{eq:Beta}
\mathrm{Beta}(a,b) := \frac{\Gamma(a+b)}{\Gamma(a)\Gamma(b)}x^{a-1}(1-x)^{b-1}\bm{1}_{(0,1)}(x) \de x.
\end{equation}

The \textbf{Marchenko--Pastur distribution} with shape parameter $\alpha>0$ and scale parameter $\beta>0$ is the measure
\begin{equation}
\label{eq:MP}
\mathrm{MP}(\alpha,\beta) := \max\left(1-\frac{1}{\alpha},0\right) \delta_0 + \frac{\sqrt{(\gamma_+-x)(x-\gamma_-)}}{2\pi \alpha \beta x} \bm{1}_{(\gamma_-,\gamma_+)}(x) \de x,
\end{equation}
where $\gamma_{\pm}:=\beta(1\pm\sqrt{\alpha})^2$.
When $\alpha=\beta=1$, this is the Marchenko--Pastur distribution appearing in Example~\ref{ex:iso-MP}.

\subsection{Rectangular partitions}
\label{sec:rectangular}
Let $\lambda=(a_1')^{a_1}$ be a rectangular partition, so that $r=1$.
Up to conjugation, we may assume that $a_1\leq a_1'$.
The limiting distribution $F^{\lambda}$ is the Marchenko--Pastur distribution $\mathrm{MP}(a_1/a_1',a_1'/a_1)$ (see~\cite{MP1967} or~\cite[Ch.~3]{Bai10}).
For $k\geq1$, the $k$-th moment of $\mathrm{MP}(\alpha,\beta)$ is
\be
\label{eq:moments_MP}
m^{\mathrm{MP}(\alpha,\beta)}_k = \beta^k \sum_{m=1}^k N(k,m) \alpha^{m-1},
\ee
where
\be
\label{eq:Narayana}
N(k,m) := \frac{1}{k} \binom{k}{m} \binom{k}{m-1}
= \frac{1}{m} \binom{k}{m-1} \binom{k-1}{m-1},
\qquad 1\leq m\leq k,
\ee
are the Narayana numbers (see, e.g.,~\cite[\S~3.1.1]{Bai10}).

For $\alpha=a_1/a_1'$ and $\beta=a_1'/a_1$, formulae~\eqref{eq:moments_MP}--\eqref{eq:Narayana} agree with~\eqref{eq:summationFormula}--\eqref{eq:s_e_o} in the case $r=1$.
Indeed, for $k\geq1$, only terms with $e_1,o_1\geq1$ contribute, and
\be
s(e_1,o_1)=N(e_1+o_1-1,e_1).
\ee
Setting $e_1=m$ and $o_1=k+1-m$ in~\eqref{eq:summationFormula}, and recalling that $q(\lambda)=a_1$, we obtain
\be
m_k^\lambda
=\frac{C_k^\lambda}{a_1^{k+1}}
=\sum_{m=1}^k N(k,m)a_1^{m-1-k}(a_1')^{k+1-m}.
\ee
On the other hand,
\be
\beta^k\alpha^{m-1}
=\left(\frac{a_1'}{a_1}\right)^k
\left(\frac{a_1}{a_1'}\right)^{m-1}
=a_1^{m-1-k}(a_1')^{k+1-m},
\ee
which proves the claimed agreement.

\subsection{Elongated staircase partitions}
\label{sec:staircase}
For positive integers $r$ and $s$, consider the elongated staircase partition
\begin{equation*}
\staircase_{r,s}:=(rs,(r-1)s,\ldots,s).
\end{equation*}
Thus, $\staircase_{r,1}=\staircase_r$ is the usual staircase partition of length $r$.
Let $\mathcal{T}_{r,k}$ denote the set of $r$-plane trees on $k+1$ vertices, and, for $T\in\mathcal{T}_{r,k}$, let $o(T)$ be the number of odd vertices.
For $\lambda=\staircase_{r,s}$, we have $a_i=1$ and $a_i'=s$ for all $i\in\llbracket r\rrbracket$.
Therefore, Theorem~\ref{thm:summationFormula} immediately yields
\begin{equation}
\label{eq:elongated_staircase_combi}
C_k^{\staircase_{r,s}}
=\sum_{T\in\mathcal{T}_{r,k}}s^{o(T)}, \qquad
k\geq 0.
\end{equation}
Thus, for fixed $r$ and $k$, the map $s\mapsto C_k^{\staircase_{r,s}}$ is the generating polynomial of $r$-plane trees on $k+1$ vertices with respect to the number of odd vertices.
Since $q(\staircase_{r,s})=r$, the moments of the limiting distribution are therefore
\begin{equation*}
m_k^{\staircase_{r,s}}
=\frac{1}{r^{k+1}}\sum_{T\in\mathcal{T}_{r,k}}s^{o(T)},
\qquad k\geq0.
\end{equation*}

Since $A_i=i$ and $A'_i=is$ for all $i\in\llbracket r\rrbracket$, Theorem~\ref{thm:direct-enumeration} yields
\begin{equation}
\label{eq:Omega_elongated_staircase}
C_k^{\staircase_{r,s}}
=
\frac{1}{k}[h^{k+1}]
(\Omega^{\staircase_{r,s}})^k,
\qquad
\Omega^{\staircase_{r,s}}(h)
=
\prod_{i=1}^r
\frac{1-(s-1)ih}
{1-\bigl((s-1)i+1\bigr)h},
\end{equation}
for $k\geq 1$.
We now use~\eqref{eq:Omega_elongated_staircase} to evaluate~\eqref{eq:elongated_staircase_combi} in the two cases in which $\Omega^{\staircase_{r,s}}$ simplifies.

The limit distribution for staircase partitions was studied in detail in~\cite{Cunden23}.
When $s=1$, all the factors in~\eqref{eq:Omega_elongated_staircase} coincide, and $\Omega^{\staircase_r}(h)=(1-h)^{-r}$.
It follows that
\begin{equation*}
C_k^{\staircase_r}
=\frac{1}{k}[h^{k+1}](1-h)^{-rk}
=\frac{1}{k}\binom{(r+1)k}{k+1}
=\frac{r}{k+1}\binom{(r+1)k}{k},
\qquad k\geq 1,
\end{equation*}
recovering the enumeration of $r$-plane trees established by~\cite{Gu10}, with the case $r=1$ corresponding to the Catalan numbers.
Consequently,
\begin{equation*}
m_k^{\staircase_r}
=\frac{1}{r^k(k+1)}\binom{(r+1)k}{k},
\qquad k\geq0.
\end{equation*}
Using the latter formula, \cite[Proposition~2]{Cunden23} proved that $F^{\staircase_r}$ equals the distribution of a constant times a product of independent Beta random variables:
\begin{equation*}
F^{\staircase_r}
=\delta_{L(r)}*
\mathrm{Beta}(1,1)*\bigastconv_{j=1}^r
\mathrm{Beta}\left(\frac{j}{r+1},\frac{j}{r(r+1)}\right),
\end{equation*}
where $L(r):=((r+1)/r)^{r+1}$ and $*$ denotes classical multiplicative convolution.

When $s=2$, the product in~\eqref{eq:Omega_elongated_staircase} telescopes, giving
\[
\Omega^{\staircase_{r,2}}(h)
= \frac{1-h}{1-(r+1)h}
= 1+\frac{rh}{1-(r+1)h}.
\]
Therefore, using~\eqref{eq:binomial-extraction}, we obtain
\begin{equation*}
C_k^{\staircase_{r,2}}
=\frac{1}{k}[h^{k+1}]
\left(1+\frac{rh}{1-(r+1)h}\right)^k
=\sum_{m=1}^k
\frac{1}{k}\binom{k}{m}\binom{k}{m-1}
r^m(r+1)^{k+1-m}, \qquad k\geq 1.
\end{equation*}
Recalling~\eqref{eq:Narayana} and dividing by $r^{k+1}$, we find
\begin{equation*}
m_k^{\staircase_{r,2}}
=
\left(\frac{r+1}{r}\right)^k
\sum_{m=1}^k
N(k,m)\left(\frac{r}{r+1}\right)^{m-1},
\qquad k\geq1.
\end{equation*}
Comparing this formula with~\eqref{eq:moments_MP}, we obtain
\begin{equation*}
F^{\staircase_{r,2}}
=
\mathrm{MP}\left(\frac{r}{r+1},\frac{r+1}{r}\right),
\end{equation*}
the same distribution obtained in Section~\ref{sec:rectangular} for the rectangle $((r+1)^r)$.
This is in agreement with the fact that $\staircase_{r,2}$ is the strict representative of the equivalence class containing the rectangle $((r+1)^r)$ and determined by the diagonal sequence $(1,2,\dots,r,r,\dots,2,1)$.

Finally, combining the combinatorial formula~\eqref{eq:elongated_staircase_combi} with the preceding analytic evaluation gives the nontrivial identity
\begin{equation*}
\sum_{T\in\mathcal{T}_{r,k}}2^{o(T)}
=
\sum_{m=1}^kN(k,m)r^m(r+1)^{k+1-m},
\qquad k\geq1.
\end{equation*}

\subsection{Fat hooks}
\label{sec:fat-hooks}

A partition $\lambda=((a_1'+a_2')^{a_1},(a_1')^{a_2})$ having exactly $r=2$ rectangular blocks is commonly called a \textbf{fat hook}.
Set $\ell:=a_1+a_2$ and $\ell':=a_1'+a_2'$.
Since conjugation preserves the limit distribution, by replacing $\lambda$ with $\lambda'$ if necessary, we may first assume that $\ell\leq\ell'$.
If $a_2>a_1'$, partial conjugation with respect to the cell $(a_1+1,1)$ is admissible and transforms $\lambda$ into the fat hook
\begin{equation*}
\tilde{\lambda}
=
\left((\ell')^{a_1},a_2^{a_1'}\right),
\end{equation*}
whose block parameters are
\begin{equation*}
\tilde a_1=a_1,
\qquad
\tilde a_2=a_1',
\qquad
\tilde a_1'=a_2,
\qquad
\tilde a_2'=\ell'-a_2.
\end{equation*}
Indeed, the condition $\ell\leq\ell'$ implies that $a_2<\ell'$, so that $\tilde a_2'>0$, and
\begin{equation*}
\tilde\ell=a_1+a_1'<\ell\leq\ell'=\tilde\ell',
\qquad
\tilde a_2=a_1'<a_2=\tilde a_1'.
\end{equation*}
Since partial conjugation preserves the limit distribution, after relabelling the resulting fat hook and its block parameters, we may therefore assume without loss of generality that
\begin{equation}
\label{eq:fat_hook_reduction}
\ell\leq\ell'
\qquad\text{and}\qquad
a_2\leq a_1'.
\end{equation}
Under these assumptions, the staircase size of $\lambda$ is $q=\ell$.

Denote by $\boxplus$ and $\boxtimes$ the additive and multiplicative free convolutions, respectively.
We shall use the following consequences of standard results on atoms and regularity of free convolutions.
They follow by specialising~\cite[Thm.~7.4]{BercoviciVoiculescu98}, \cite[Thm.~4.1]{Belinschi03}, and~\cite[Thm.~4.1]{Belinschi08} to measures supported on the non-negative half-line.
\begin{thm}
\label{thm:free-convolution}
Let $\mu$ and $\nu$ be Borel probability measures supported on $[0,\infty)$.
Then $\mu\boxplus\nu$ and $\mu\boxtimes\nu$ are also supported on $[0,\infty)$.
Moreover, the following statements hold.
\begin{enumerate}
\item\label{item:free-convolution-atoms-additive}
If neither $\mu$ nor $\nu$ has nonzero atoms, then neither does $\mu\boxplus\nu$.
Moreover,
\be
\label{eq:zero-atom-additive}
(\mu\boxplus\nu)(\{0\})
=
\bigl(\mu(\{0\})+\nu(\{0\})-1\bigr)_+.
\ee
\item\label{item:free-convolution-atoms-multiplicative}
If either $\mu$ or $\nu$ has no nonzero atoms, then neither does $\mu\boxtimes\nu$.
Moreover,
\be
\label{eq:zero-atom-multiplicative}
(\mu\boxtimes\nu)(\{0\})
=
\max\bigl\{\mu(\{0\}),\nu(\{0\})\bigr\}.
\ee
\item\label{item:free-convolution-singular}
If neither $\mu$ nor $\nu$ is a point mass, then $\mu\boxplus\nu$ has no singular continuous part.
\end{enumerate}
\end{thm}

We use the conventions for the $R$- and $S$-transforms of~\cite[Section~5]{BisiCunden24}; see also~\cite{Mingo17}.
We need the explicit form (see ~\cite{BisiCunden24}) of the following $R$- and $S$-transforms of the measures $\mathrm{MP}(\alpha,\beta)$ and $\mathrm{Ber}(p)$:
\begin{align}
\label{eq:RS-transforms}
R_{\mathrm{MP}(\alpha,\beta)}(z)= \frac{\beta}{1-\alpha\beta z}, \qquad
S_{\mathrm{MP}(\alpha,\beta)}(z)= \frac{1}{\beta(1+\alpha z)}, \qquad
S_{\mathrm{Ber}(p)}(z)= \frac{1+z}{p+z}.
\end{align}
The next result extends a free-convolution representation for self-conjugate fat hooks~\cite[Theorem 5.5]{BisiCunden24}, proved by a similar argument; see also~\cite{Mlotkowski13}.
\begin{prop}
\label{prop:fat_hook}
Let $\lambda=((a_1'+a_2')^{a_1},(a_1')^{a_2})$ be a fat hook satisfying~\eqref{eq:fat_hook_reduction}.
Then
\begin{equation}
\label{eq:free_conv_fat_hook}
F^\lambda
=
\operatorname{MP}\left(\frac{\ell}{a_1'},\frac{a_1'}{\ell}\right)
\boxplus
\left(
\operatorname{MP}\left(\frac{\ell}{a_2'},\frac{a_2'}{\ell}\right)
\boxtimes
\operatorname{Ber}\left(\frac{a_1}{\ell}\right)
\right).
\end{equation}
Moreover, $F^\lambda$ is absolutely continuous.
\end{prop}

\begin{proof}
Under the assumptions~\eqref{eq:fat_hook_reduction} we have $q=\ell$.
Thus, the polynomial equation for the Cauchy transform $G^{\lambda}$ of $F^{\lambda}$ established in Theorem~\ref{thm:algebraicity} becomes
\be
\label{eq:fat-hook-equation}
\bigl(x-(\ell'-a_2)\bigr)(x-a_1')
=
(1-G^\lambda(w))
\bigl(x-(\ell'-\ell)\bigr)
\bigl(x-(a_1'-a_2)\bigr),
\ee
where $x:=\ell w(1-G^{\lambda}(w))$.
Set
\[
c:=\frac{a_1'}{\ell},
\qquad
d:=\frac{a_2'}{\ell},
\qquad
p:=\frac{a_1}{\ell}.
\]
Dividing~\eqref{eq:fat-hook-equation} by $\ell^2$ and setting $X:=x/\ell=w(1-G^{\lambda}(w))$, we obtain
\be
\label{eq:fat-hook-equation2}
\bigl(X-c-d-p+1\bigr)(X-c)
=
(1-G^{\lambda}(w))\bigl(X-c-d+1\bigr)\bigl(X-c-p+1\bigr).
\ee
Let $R^\lambda(z)$ be the $R$-transform of $F^{\lambda}$.
By definition of the $R$-transform, $G^{\lambda}(w)$ and $z^{-1}+R^\lambda(z)$ are compositional inverses near infinity and zero, respectively.
Therefore, we may substitute $G^{\lambda}(w)=z$ and $w=z^{-1}+R^\lambda(z)$ in the preceding equation.
Setting $R(z):=R^\lambda(z)-c/(1-z)$, we obtain
\[
X-c
=(1-z)\left(\frac1z+R^\lambda(z)\right)-c
=
(1-z)\left(\frac1z+R(z)\right).
\]
Substituting in~\eqref{eq:fat-hook-equation2} and simplifying, we obtain
\[
z(1-z)R(z)^2 + \bigl(1-(d+p)z\bigr)R(z) - dp = 0.
\]
Setting $z=0$ in the preceding quadratic equation gives $R(0)=dp\neq0$.
Hence, there is a unique formal power series $S$, with $S(0)=(dp)^{-1}$, satisfying $S(u)R\bigl(uS(u)\bigr)=1$.
Thus, substituting $z=uS(u)$ and $R(z)=S(u)^{-1}$ in the preceding equation yields
\[
uS(u) (1-uS(u))\frac{1}{S(u)^2} + (1-(d+p)uS(u))\frac{1}{S(u)} -dp=0.
\]
Multiplying by $S(u)$ and simplifying gives
\[
S(u)=\frac{1+u}{(u+d)(u+p)}.
\]
By~\eqref{eq:RS-transforms} and the multiplicativity of the $S$-transform, this is the $S$-transform of the measure
\[
\sigma:=
\operatorname{MP}\left(\frac1d,d\right)
\boxtimes\operatorname{Ber}(p),
\qquad
d:=\frac{a'_2}{\ell}\in (0,\infty), \qquad p:=\frac{a_1}{\ell} \in (0,1).
\]
Since the correspondence between $R$ and $S$ is one-to-one at the level of formal power series and characterised by the identity $S(u)R\bigl(uS(u)\bigr)=1$, it follows that $R=R_\sigma$.
By~\eqref{eq:RS-transforms}, we then have
\[
R^{\lambda}(z)
=\frac{c}{1-z} +R(z)
=R_{\tau}(z)+R_{\sigma}(z),
\]
where
\[
\tau:=
\operatorname{MP}\left(\frac1c,c\right), \qquad
c:=\frac{a'_1}{\ell}\in (0,\infty).
\]
The additivity of the $R$-transform yields~\eqref{eq:free_conv_fat_hook}.

It remains to establish the absolute continuity.
The definitions~\eqref{eq:Bernoulli} and~\eqref{eq:MP}, together with~\eqref{eq:zero-atom-multiplicative}, give
\[
\tau(\{0\})=(1-c)_+,
\qquad
\sigma(\{0\})=\max\{(1-d)_+,1-p\}.
\]
By~\eqref{eq:zero-atom-additive}, we then obtain
\[
F^\lambda(\{0\})
=(\tau\boxplus \sigma)(\{0\})
=
\left(
(1-c)_+
+
\max\{(1-d)_+,1-p\}
-1
\right)_+.
\]
If $c\geq1$, this quantity is zero.
If $c<1$, the inequalities
\[
c+d=\frac{\ell'}{\ell}\geq1,
\qquad
c+p=\frac{a_1'+a_1}{\ell}\geq1
\]
which follow from the assumptions~\eqref{eq:fat_hook_reduction}, imply that $(1-d)_+\leq c$ and $1-p\leq c$, so the quantity is again zero.
Marchenko--Pastur distributions have no nonzero atoms, hence part~\ref{item:free-convolution-atoms-multiplicative} of Theorem~\ref{thm:free-convolution} shows that $\sigma$ has no nonzero atoms.
Part~\ref{item:free-convolution-atoms-additive} of the same theorem then shows that $F^\lambda$ has no nonzero atoms.
Together with $F^\lambda(\{0\})=0$, this proves that $F^\lambda$ has no atoms.
Moreover, the displayed formulae and the inequalities $c,d,p>0$ show that neither $\tau$ nor $\sigma$ assigns full mass to zero.
Since neither has nonzero atoms, neither is a point mass.
Therefore, part~\ref{item:free-convolution-singular} of Theorem~\ref{thm:free-convolution} shows that $F^\lambda$ has no singular continuous part.
Consequently, $F^\lambda$ is absolutely continuous.
\end{proof}

\section{Future directions}
\label{sec:future}
Let us conclude by discussing two natural open directions for future research.

A first direction concerns random matrix models whose patterns of nonzero entries are prescribed by more general growing sequences of integer partitions
\[
\lambda^{(1)}\subseteq\lambda^{(2)}\subseteq\cdots\subseteq \lambda^{(N)}\subseteq\cdots
\]
converging, after rescaling, to a limit shape in a suitable topology.
The present paper focuses on the special case of dilations of a fixed partition, namely $\lambda^{(N)} = N\lambda$ with $\lambda \in \Par$ fixed.
We expect that appropriately adapted versions of Theorems~\ref{thm:main_S} and~\ref{thm:isospectrality} remain valid in this more general setting.
In particular, it is an open problem to characterise isospectral limit shapes and to derive explicit formulae for the limiting moments in this broader framework.

As a second direction, one may consider dilations of shapes which are \emph{not} Young diagrams, as in Definition~\ref{def:Delta-plane}.
By defining $N\Delta$-shaped random matrices in the obvious way, one can show that Theorem~\ref{thm:main_S} holds true also for general diagrams, with moments enumerating the suitable class of labelled plane trees.
However, Theorem~\ref{thm:isospectrality} does not extend to general diagrams: equal diagonal sequences need not give equal limiting moments.
For instance, the Young diagram $\diagr=\{(1,1),(1,2),(1,3),(1,4),(2,1)\}$, corresponding to the partition $(4,1)$, has the same diagonal sequence as the non-Young diagram $\diagrTwo=\{(1,1),(1,2),(2,1),(2,2),(2,3)\}$.
Using~\eqref{eq:mom23}, we can compute $C^\diagr_{2}=24\neq22=C_{2}^{\diagrTwo}$.
Even if we restrict to skew Young diagrams, the statement of Theorem~\ref{thm:isospectrality} does not hold.
If we take e.g.\ the skew Young diagrams $\diagr=(3,3,1)/(1)$ and $\diagrTwo=(4,2,1)/(1)$, with the same diagonal sequence, we have $C_{2}^{\diagr}=26$ and $C_{2}^{\diagrTwo}=24$.
It would thus be interesting to seek a generalisation of Theorem~\ref{thm:isospectrality}, by establishing a suitable replacement criterion in this setting.

\appendix

\section{Proof of the limit theorem}
\label{app:proof-limit-theorem}

This appendix proves Theorem~\ref{thm:main_S}.
The proof is an adaptation of the closed-walk argument in~\cite[Theorem~1]{Cunden23} for staircase diagrams and~\cite[Theorem~3.4]{BisiCunden24} for self-conjugate diagrams.
This in turn generalises the combinatorial proof in~\cite[Chapter~3]{Bai10} of the Marchenko--Pastur theorem.
We spell out two small changes compared to~\cite[proof of Theorem~3.4]{BisiCunden24}.
First, the definition~\eqref{eq:defF} of the empirical spectral distribution excludes the eigenvalues that, even in the absolutely continuous case, are almost surely zero; ultimately, this amounts to a slightly different expression for the moments in~\eqref{eq:limitMoments_S}, with a normalisation $q^{k+1}$ instead of $\ell^{k+1}$.
Second, even and odd vertices of $\lambda$-plane trees, which are given row and column labels respectively, are kept as distinct types because $\lambda$ need not be self-conjugate; this leads to Definition~\ref{def:lambda-plane}, for general $\lambda$, involving \emph{directed} plane trees.

Throughout this appendix we fix a nonempty partition $\lambda$, and write
\[
    \ell:=\ell(\lambda),\qquad
    \ell':=\ell(\lambda'),\qquad
    q:=\stair(\lambda),\qquad
    L:=\max\{\ell,\ell'\}.
\]

We start with a simple linear-algebraic lemma.
\begin{lem}
\label{lem:rank}
Let $A$ be an $\ell\times\ell'$ matrix such that $A_{i,j}=0$ for all $(i,j)\notin\lambda$.
Then, $\rank(A)\leq q$.
\end{lem}
\begin{proof}
As $q(\lambda)=q$, $\lambda$ has a missing cell on the $(q+1)$-th diagonal, i.e., there exists $s\in \llbracket q+1\rrbracket$ such that $\lambda_s\leq q+1-s$.
Define the $\ell\times\ell'$ matrix $B$ by setting $B_{i,j}=A_{i,j}$ for $i\in \llbracket s-1\rrbracket$ and $B_{i,j}=0$ otherwise.
As $B$ has at most $s-1$ nonzero rows, we have $\rank(B) \leq s-1$.
Moreover, since the parts of $\lambda$ are non-increasing, $A-B$ has at most $\lambda_s$ nonzero columns, so $\rank(A-B)\leq \lambda_s$.
By rank subadditivity, we conclude that
\[
\rank(A)\leq \rank(A-B)+ \rank(B)
\leq \lambda_s+s-1\leq q.
\qedhere
\]
\end{proof}

\begin{proof}[Proof of Theorem~\ref{thm:main_S}]

\noindent\emph{Trace expansion.}
Since $X_N$ has zero entries outside $N\lambda$ and $\stair(N\lambda)=N\stair(\lambda)=Nq$, it follows from Lemma~\ref{lem:rank} that
\begin{equation}
    \rank(X_N)\leq Nq.
    \label{eq:app-rank-bound}
\end{equation}

For $k\geq1$, define the random variable
\[
    M_{k,N}:=\int_0^\infty x^k\,\de F_N(x).
\]
Recall from~\eqref{eq:defF} that $F_N$ is the empirical distribution of the largest $Nq$ eigenvalues of $W_N$.
Since the eigenvalues omitted from $F_N$ are zero by~\eqref{eq:app-rank-bound}, we have
\begin{equation}
    M_{k,N}
    =\frac{1}{Nq}\Tr W_N^k
    =\frac{1}{(Nq)^{k+1}}\Tr(X_NX_N^*)^k.
    \label{eq:app-trace-moment}
\end{equation}
The restriction $k\geq1$ in this identity is important.
The zeroth moment of $F_N$ is $1$, whereas for $k=0$ the above quantity equals $\ell/q$, which need not be $1$.

Put $i(k+1):=i(1)$.
Expanding the trace in~\eqref{eq:app-trace-moment} gives
\begin{equation}
    M_{k,N}
    =\frac{1}{(Nq)^{k+1}}
      \sum_{(i,j)\in\mathcal I_{k,N}}
      \prod_{a=1}^k
      X_{i(a),j(a)}\,
      \overline{X_{i(a+1),j(a)}},
    \label{eq:app-trace-expansion}
\end{equation}
where
\[
 \begin{split}
 \mathcal I_{k,N}:=\bigl\{(i,j)\colon \quad&
 i\colon\llbracket k\rrbracket\longrightarrow
          \llbracket N\ell\rrbracket,\quad
 j\colon\llbracket k\rrbracket\longrightarrow
          \llbracket N\ell'\rrbracket,\\
 & (i(a),j(a)),(i(a+1),j(a))\in N\lambda
       \text{ for every }a\in\llbracket k\rrbracket\bigr\}.
 \end{split}
\]

Associate with $(i,j)\in\mathcal I_{k,N}$ a bipartite graph, with vertices split into even and odd.
Its even vertices are the distinct pairs $(0,i(a))$, its odd vertices are the distinct pairs $(1,j(a))$, and its edges join each consecutive pair of vertices in the alternating closed walk
\begin{equation}
 (0,i(1)),(1,j(1)),(0,i(2)),(1,j(2)),\ldots,
 (0,i(k)),(1,j(k)),(0,i(1)).
 \label{eq:app-alternating-walk}
\end{equation}

\noindent\emph{Moment convergence.}
We may assume that the entries are almost surely bounded, say $|X_{a,b}|\leq B$.
The boundedness assumption can be removed by the same truncation, centring, and rescaling argument as in~\cite[p.~48]{Bai10} and already used in~\cite[proof of Theorem~3.4]{BisiCunden24}.
Indeed, if $\widehat X_N$ is the entrywise-truncated matrix, then $\mathbb E\widehat X_N$ is a scalar multiple of the indicator matrix of $N\lambda$.
This matrix has rank at most $r$, the number of distinct positive parts of $\lambda$, and therefore
\[
    \frac{\rank(\mathbb E\widehat X_N)}{Nq}
    \leq \frac{r}{Nq}\longrightarrow 0 \qquad
    \text{as } N\to\infty.
\]

If an edge in~\eqref{eq:app-alternating-walk} is traversed exactly once, the expectation of the corresponding summand in~\eqref{eq:app-trace-expansion} is zero, by independence and centring.
Thus, in any summand with nonzero expectation, every edge is traversed at least twice.
If $e$ and $v$ are respectively the numbers of edges and vertices of its walk graph, then
\begin{equation}
    e\leq k,\qquad v\leq e+1\leq k+1.
    \label{eq:app-edge-vertex-bound}
\end{equation}
For fixed $k$, there are only finitely many isomorphism types of such typed walks.
A type with $v$ vertices has $O(N^v)$ realisations, with a constant depending only on $k$ and $\lambda$, and every summand is bounded in absolute value by $B^{2k}$.
After the normalisation in~\eqref{eq:app-trace-expansion}, all types with $v\leq k$ therefore contribute $O(N^{-1})$ in total.

It remains to count the terms with $v=k+1$.
Equality then holds throughout~\eqref{eq:app-edge-vertex-bound}: the graph is a tree with $k$ edges, and every edge is traversed exactly twice.
Since the walk is closed, every edge is traversed once in each direction.
The expectation of its summand is consequently
\[
    \prod_{e\in E}\EE|X_e|^2=1.
\]
Moreover, the walk is the contour walk of a rooted plane tree: the initial even vertex is the root, and the order in which the edges are first traversed supplies the plane order.
Conversely, the contour walk of such a tree gives one of the leading terms, and these two constructions are inverse to each other.

Let $C_{k,N}^\lambda$ be the number of rooted plane trees with $k+1$ vertices whose even vertices are labelled in $\llbracket N\ell\rrbracket$, whose odd vertices are labelled in $\llbracket N\ell'\rrbracket$, such that labels are distinct within each parity class and $(c(u),c(v))\in N\lambda$ for every edge directed from an even vertex $u$ to an odd vertex $v$.
The preceding discussion shows that
\begin{equation}
    \EE M_{k,N}
    =\frac{C_{k,N}^\lambda}{(Nq)^{k+1}}+O(N^{-1}).
    \label{eq:app-leading-count}
\end{equation}

Every label $i\in\llbracket N\ell\rrbracket$, and similarly every label $j\in\llbracket N\ell'\rrbracket$, has a unique decomposition
\begin{equation}
    i=N(c-1)+d,\qquad
    c=\left\lceil\frac iN\right\rceil,\qquad
    d\in\llbracket N\rrbracket.
    \label{eq:app-coarse-fine}
\end{equation}
By the definition of dilation,
\begin{equation*}
    (i,j)\in N\lambda
    \quad\Longleftrightarrow\quad
    \left(\left\lceil\frac iN\right\rceil,
          \left\lceil\frac jN\right\rceil\right)\in\lambda.
\end{equation*}
Hence the coarse labels $c$ in~\eqref{eq:app-coarse-fine} turn every object counted by $C_{k,N}^\lambda$ into a $\lambda$-plane tree.
Conversely, fix a $\lambda$-plane tree on $k+1$ vertices.
There are at most $N^{k+1}$ choices for its fine labels $d$.
Choosing pairwise distinct fine labels for all vertices is sufficient for admissibility and, for $N\geq k+1$, there are $(N)_{k+1}:=N(N-1)\cdots(N-k)$ such choices.
It follows that
\begin{equation}
    (N)_{k+1}C_k^\lambda
    \leq C_{k,N}^\lambda
    \leq N^{k+1}C_k^\lambda, \qquad N\geq k+1.
    \label{eq:app-fine-label-squeeze}
\end{equation}
Combining~\eqref{eq:app-leading-count} and~\eqref{eq:app-fine-label-squeeze}, we obtain
\begin{equation}
    \lim_{N\to\infty}\EE M_{k,N}
    =\frac{C_k^\lambda}{q^{k+1}}
    =:m_k^\lambda,
    \qquad k\geq1.
    \label{eq:app-expected-moment-limit}
\end{equation}

By the classical variance argument of~\cite[p.~50]{Bai10} we also have $\operatorname{Var}M_{k,N}=O(N^{-2})$ for every fixed $k\geq1$; the argument was adapted to $(N\lambda)$-shaped random matrices in~\cite[proof of Theorem~3.4]{BisiCunden24}, and does not require $\lambda$ to be self-conjugate.
Chebyshev's inequality, the Borel--Cantelli lemma, and~\eqref{eq:app-expected-moment-limit} now yield
\begin{equation*}
    \lim_{N\to\infty} M_{k,N}=
    m_k^\lambda
    \qquad\text{almost surely.}
\end{equation*}

\noindent\emph{Limit distribution and support.}
We finally verify moment determinacy and establish the support bound in Theorem~\ref{thm:main_S}.
Let
\[
    C_k:=\frac{1}{k+1}\binom{2k}{k}
\]
be the $k$-th Catalan number.
There are $C_k$ rooted plane trees on $k+1$ vertices, and each of their vertices has at most $L$ possible labels.
Consequently, $C_k^\lambda\leq C_kL^{k+1}$.
Since $C_n^{1/n}\to4$ as $n\to\infty$,
\begin{equation}
    \limsup_{k\to\infty}(m_{2k}^\lambda)^{1/(2k)}
    \leq \frac{4L}{q}.
    \label{eq:app-carleman-bound}
\end{equation}
Thus,
\[
    \sum_{k\geq1}(m_{2k}^\lambda)^{-1/(2k)}=\infty,
\]
so Carleman's condition holds, and there is a unique distribution $F^{\lambda}$ whose moments are $m_k^{\lambda}$, $k\geq 1$.
The Moment Convergence Theorem~\cite[Section~B.1]{Bai10} then implies that, almost surely as $N\to\infty$, $F_N$ converges weakly to $F^{\lambda}$.

It remains to show that
\[
    \operatorname{supp}(F^\lambda)
    \subseteq
    \left[0,\frac{4L}{q}\right].
\]
Indeed, if
\[
    F^\lambda\left(\left(\frac{4L}{q}+\varepsilon,\infty\right)\right)>0
\]
for some $\varepsilon>0$, then
\[
    m_{2k}^\lambda
    \geq
    \left(\frac{4L}{q}+\varepsilon\right)^{2k}
    F^\lambda\left(\left(\frac{4L}{q}+\varepsilon,\infty\right)\right),
\]
contradicting~\eqref{eq:app-carleman-bound}.
\end{proof}

\section*{Statements and Acknowledgements}

\subsection*{Funding}

EB acknowledges support from the Italian National Group of Mathematical Analysis, Probability, and Applications (GNAMPA-INdAM).
FDC acknowledges the support from the Italian National Group of Mathematical Physics (GNFM-INdAM), from Istituto Nazionale di Fisica Nucleare (INFN) through the project `QUANTUM',  from PRIN 2022 project 2022TEB52W-PE1 - `The charm of integrability: from nonlinear waves to random matrices', from PNRR MUR project CN00000013 `Italian National Centre on HPC, Big Data and Quantum Computing', and from  Projects PN-RIC Q-SUD (Q-SUD B99H26000380007) and PN-RIC QUANTAS (SYNERGIA B99H26000410007).
IH was partially funded by the French National Research Agency (ANR) under the projects \href{https://doi.org/10.67599/ANR-26-CE40-0499}{ANR-26-CE40-0499 BOOSTER} and \href{https://doi.org/10.67599/ANR-26-CE40-1519}{ANR-26-CE40-1519 ASPIC}. SW was supported by the Swedish research council (VR), grant 2022-04030.

\subsection*{AI use statement}

The main mathematical ideas, results, and proofs in this manuscript were developed by the authors.

During the preparation of the manuscript, ChatGPT (OpenAI; mainly model GPT-5.6 Sol) was used as an exploratory and editorial tool, in particular to discuss and check some generating function arguments, to explore consequences of the resulting algebraic equation, and to assist with the revision of some examples and parts of the exposition.

More specifically, in Section~\ref{sec:genFun}, it assisted in drafting Lemma~\ref{lem:c-row-endpoints}, extending Proposition~\ref{prop:scalar-equation} from an earlier version for strict partitions to general $\lambda$, and completing the proof of Theorem~\ref{thm:partial2}. It was also used to harmonise Section~\ref{sec:proof_enumeration} with the rest of the manuscript, starting from an earlier version developed independently of Section~\ref{sec:genFun}. Finally, it assisted in working out the example in Section~\ref{sec:staircase} and in revising the proof of Proposition~\ref{prop:fat_hook}.
In other parts of the paper, AI tools were  used only for editing and proofreading.

All AI-generated statements and proofs included in the final manuscript were independently verified and revised by the authors, who take full responsibility for the content.

\subsection*{Open access}
 For the purpose of Open Access, a CC-BY public copyright license has been applied by the authors to the present document and will be applied to all subsequent versions up to the Author Accepted Manuscript arising from this submission.

\printbibliography

\end{document}